\documentclass[12pt]{amsart}

\usepackage{mathtools}
\usepackage{enumitem}
\usepackage[T1]{fontenc}
\ifdefined\XeTeXversion
  \catcode"0103=\active
  \defă{\u{a}}
\fi
\usepackage{bm}
\usepackage[
  backend=biber,
  style=ieee,
  sorting=nyt,
  maxbibnames=6, minbibnames=3,
  maxsortnames=6, minsortnames=3,
  maxcitenames=3, mincitenames=3
]{biblatex}
\def\ManuscriptTitle{Fourier-Mukai Realizations of Walls on Twisted Surfaces}
\usepackage[pdftitle={\ManuscriptTitle},pdfauthor={Howard Nuer, Tuomas Tajakka, Sofia Tirabassi}]{hyperref}
\usepackage{amssymb}
\usepackage{graphicx}
\usepackage{url}
\usepackage{xcolor}
\hypersetup{
  colorlinks=true,
  bookmarksdepth=2,
   citecolor=blue!40!black,
   linkcolor=blue!40!black,
   urlcolor=teal}

\usepackage{tikz}
\usetikzlibrary{matrix,arrows}

\usepackage[capitalise]{cleveref}
\usepackage{mathrsfs}
\usepackage[margin=1.0in]{geometry}
\theoremstyle{plain}
\newtheorem{thm}{Theorem}[section]
\newtheorem{theorem}{Theorem}

\newtheorem{prop}[thm]{Proposition}
\newtheorem{lm}[thm]{Lemma}
\newtheorem{cor}[thm]{Corollary}

\theoremstyle{definition}
\newtheorem{defn}[thm]{Definition}
\newtheorem{rmk}[thm]{Remark}
\newtheorem{ex}[thm]{Example}
\crefname{lm}{Lemma}{Lemmas}
\Crefname{lm}{Lemma}{Lemmas}
\crefname{thm}{Theorem}{Theorems}
\Crefname{thm}{Theorem}{Theorems}
\crefname{cor}{Corollary}{Corollaries}
\Crefname{cor}{Corollary}{Corollaries}
\crefname{prop}{Proposition}{Propositions}
\Crefname{prop}{Proposition}{Propositions}
\crefname{defn}{Definition}{Definitions}
\Crefname{defn}{Definition}{Definitions}
\crefname{rmk}{Remark}{Remarks}
\crefname{ex}{Example}{Examples}
\Crefname{ex}{Example}{Examples}
\Crefname{rmk}{Remark}{Remarks}

\AddToHook{env/lm/begin}{\crefalias{thm}{lm}}
\AddToHook{env/prop/begin}{\crefalias{thm}{prop}}
\AddToHook{env/cor/begin}{\crefalias{thm}{cor}}
\AddToHook{env/defn/begin}{\crefalias{thm}{defn}}
\AddToHook{env/rmk/begin}{\crefalias{thm}{rmk}}
\AddToHook{env/ex/begin}{\crefalias{thm}{ex}}

\newcommand{\bC}{\mathbf{C}}
\newcommand{\bG}{\mathbf{G}}
\newcommand{\bH}{\mathbf{H}}
\newcommand{\bP}{\mathbf{P}}
\newcommand{\bQ}{\mathbf{Q}}
\newcommand{\bR}{\mathbf{R}}
\newcommand{\bZ}{\mathbf{Z}}

\newcommand{\bmu}{\bm{\mu}}

\newcommand{\cC}{\mathcal{C}}
\newcommand{\cD}{\mathcal{D}}
\newcommand{\cE}{\mathcal{E}}
\newcommand{\cF}{\mathcal{F}}
\newcommand{\cH}{\mathcal{H}}
\newcommand{\cM}{\mathcal{M}}
\newcommand{\cO}{\mathcal{O}}
\newcommand{\cP}{\mathcal{P}}
\newcommand{\cU}{\mathcal{U}}

\newcommand{\scX}{\mathscr{X}}

\newcommand{\frA}{\mathfrak{A}}
\newcommand{\frD}{\mathfrak{D}}
\newcommand{\frF}{\mathfrak{F}}
\newcommand{\frT}{\mathfrak{T}}

\newcommand{\rmA}{\mathrm{A}}
\newcommand{\rmB}{\mathrm{B}}
\newcommand{\rmD}{\mathrm{D}}
\newcommand{\rmH}{\mathrm{H}}
\newcommand{\rmK}{\mathrm{K}}
\newcommand{\rmN}{\mathrm{N}}
\newcommand{\rmR}{\mathrm{R}}

\DeclareMathOperator{\Br}{\mathrm{Br}}
\DeclareMathOperator{\Coh}{\mathrm{Coh}}
\DeclareMathOperator{\Ext}{\mathrm{Ext}}
\DeclareMathOperator{\Hom}{\mathrm{Hom}}
\DeclareMathOperator{\Pic}{\mathrm{Pic}}
\DeclareMathOperator{\Stab}{\mathrm{Stab}}
\DeclareMathOperator{\sHom}{\mathcal{H}\hspace*{-1.5pt}\mathit{om}}
\DeclareMathOperator{\sEnd}{\mathcal{E}\hspace*{-1.5pt}\mathit{nd}}

\newcommand{\num}{\mathrm{num}}
\newcommand{\Td}{\mathrm{Td}}
\newcommand{\id}{\mathrm{id}}
\DeclareMathOperator{\ch}{\mathrm{ch}}
\newcommand{\Kn}{\rmK_\num}
\newcommand{\GL}{\mathrm{GL}}
\newcommand{\SL}{\mathrm{SL}}

\newcommand{\pug}{\mathrm{pug}}

\title[Fourier--Mukai Realizations of Walls]{Fourier--Mukai Realizations of Walls\\
      on Twisted Surfaces}
\author{Howard Nuer}
\address[Howard Nuer]{Faculty of Mathematics \\
Technion, Israel Institute of Technology}
\email[Howard Nuer]{\href{mailto:hnuer@technion.ac.il}{\nolinkurl{hnuer@technion.ac.il}}}
\author{Tuomas Tajakka}
\author{Sofia Tirabassi}
\address[Tuomas Tajakka and Sofia Tirabassi]{Department of Mathematics,
Stockholm University, Albano, Stockholm, Sweden}
\email[Tuomas Tajakka]{\href{mailto:tajakka@math.su.se}{\nolinkurl{tajakka@math.su.se}}}
\email[Sofia Tirabassi]{\href{mailto:tirabassi@math.su.se}{\nolinkurl{tirabassi@math.su.se}}}
\DeclareMathOperator{\rk}{\mathrm{rk}}
\numberwithin{equation}{section}
\begin{document}
\begin{abstract}
Let $S$ be a smooth projective minimal complex surface of Kodaira
dimension zero, $\alpha$ a Brauer class on $S$ and $v$ a numerical
class of positive square for the negative Euler pairing. We study
moduli spaces of Bridgeland semistable objects on an actual $v$-wall
in the distinguished component. At a generic point of the wall,
after an arbitrarily small deformation along it, a Fourier--Mukai
equivalence followed by a shift identifies the moduli stack of
fixed phase, whenever nonempty, with one on the vertical wall of
a possibly twisted surface. In Picard number one we assume that the wall
lattice contains a nonzero isotropic class. The closed points of
the good moduli space correspond to Uhlenbeck equivalence classes
of slope-semistable twisted sheaves on the partner.

For Enriques and bielliptic surfaces the partner can be taken to
be $(S,\alpha)$ itself. In the bielliptic case we construct a group
of autoequivalences under which the line of the twisted point class
has a dense orbit in the real quadric of isotropic lines. For untwisted
bielliptic surfaces of non-cyclic type the twisted relative Jacobian
also gives such a realization at certain intersections of walls.
\end{abstract}
\maketitle

\begingroup
\small
\setlength{\parskip}{0pt}
\tableofcontents
\endgroup
\clearpage

\section*{Introduction}
Which walls for Bridgeland stability on a surface become vertical
on a Fourier--Mukai partner? On the vertical wall one can describe
the closed points of the moduli space in terms of slope-semistable
sheaves. We will see that the same description is available on
many other walls. The idea is to deform the stability condition
along the wall, keeping the moduli stack fixed, until a family of
stable objects can play the role of the skyscraper sheaves.

Let $S$ be a smooth projective complex surface and
$\alpha\in\Br(S)=\rmH^2_{\text{\'et}}(S,\bG_m)_{\mathrm{tors}}$,
where $\bG_m$ denotes the multiplicative group. We call $(S,\alpha)$
a \emph{twisted surface} and write $\rmD^b(S,\alpha)$ for the
bounded derived category of $\alpha$-twisted coherent sheaves.
Their gluing maps satisfy the cocycle condition up to a scalar
cocycle representing $\alpha$ (\cref{sub:preBr}). We omit $\alpha$
when it is zero. A \emph{Fourier--Mukai partner} is a twisted
surface $(Y,\beta)$ admitting an equivalence
$\rmD^b(S,\alpha)\simeq\rmD^b(Y,\beta)$ given by an integral
transform with twisted kernel on $S\times Y$.

Write $[E]$ for the class of $E$ in the numerical Grothendieck
group $L=\Kn(S,\alpha)$, the quotient of the Grothendieck group
by the radical of the Euler pairing
\[
  \chi(E,F)=\sum_i(-1)^i\dim_\bC\Hom(E,F[i]),
\]
where $[i]$ denotes the shift by $i$. If $S$ is minimal of Kodaira
dimension zero, $(x,y)=-\chi(x,y)$ is symmetric. We write
$x^2=(x,x)$ and call a nonzero class of square zero \emph{isotropic}.

We consider stability conditions $\sigma$ in the sense of Bridgeland
\cite[Definition~1.1 and Theorem~1.2]{bridgeland2007stability} on
$\rmD^b(S,\alpha)$ with central charge $Z_\sigma\colon L\to\bC$
and the support property with respect to $L$
(\cref{sub:vw}). Thus for some norm on $L\otimes\bR$ and some
$C>0$ we have $\|[E]\|\le C|Z_\sigma([E])|$ for every
$\sigma$-semistable object $E$. For $0\ne v\in L$ and $\phi\in\bR$
let $\cM_\sigma(v,\phi)$ denote the stack of $\sigma$-semistable
objects of class $v$ and phase $\phi$, so that
$Z_\sigma(v)\in\bR_{>0}e^{i\pi\phi}$ whenever the stack is nonempty.

We work in the \emph{distinguished component}, the connected
component containing the stability conditions constructed by
tilting at a slope \cite[Theorem~12.2]{HP24}. For a real ample
class $H$, the slope of a sheaf of positive rank is, up to a positive
factor, its degree with respect to $H$ divided by its rank. A torsion-free sheaf is
slope-semistable if no subsheaf of smaller positive rank has larger
slope, and slope-stable if all such subsheaves have strictly smaller
slope. To tilt at a given slope we take the extension
closure of the semistable sheaves of slope at most the given one
shifted by $[1]$, the semistable sheaves of larger slope and the
torsion sheaves as the new heart (\cref{sub:slope}).

For $w\in L\setminus\bQ v$ the collinearity of $Z_\sigma(w)$
and $Z_\sigma(v)$ defines a \emph{numerical wall}
if the locus is nonempty and proper. The \emph{actual wall} for
$v=w+(v-w)$ consists of the points where there are semistable
objects of classes $w$ and $v-w$ of the same phase. A point of an
actual wall $\mathcal W$ is \emph{generic on $\mathcal W$} if it
lies on no other actual $v$-wall, counting decompositions giving
the same numerical wall only once. The connected components of
this locus are the \emph{open wall strata}. The \emph{wall lattice}
consists of all $x\in L$ for which $Z_\sigma(x)\in\bR Z_\sigma(v)$
at every $\sigma\in\mathcal W$. We call the wall \emph{isotropic}
if its lattice contains an isotropic class, and \emph{anisotropic}
otherwise (\cref{sub:abstract-walls,sub:arbitrary-surface-walls}).
The connected components of the complement of the actual walls are
the \emph{chambers}, and their points are \emph{$v$-generic}.

The simple twisted sheaf supported at a closed point is called
a \emph{twisted skyscraper sheaf}. Its numerical class is the
\emph{twisted point class}. For $v$ of positive rank, the
\emph{vertical wall} in the family of slope tilts is the numerical
wall where the charges of $v$ and the twisted point class are
collinear. We denote by $\mathfrak M_H(v)$ the stack on this wall
for the polarization $H$, shifting the tilted heart by $[-1]$
and taking phase one as in \cref{sub:vertical-setup}.

Our main result is the following. We write $\rho(S)$ for the
Picard number of $S$, the rank of the group of divisors modulo
numerical equivalence.

\begin{theorem}\label{intro:wall}
\label{thm:general-surface-wall}\label{thm:twisted-enriques-isotropic-wall}
Let $S$ be a smooth projective minimal complex surface of Kodaira
dimension zero, $\alpha\in\Br(S)$ and $v\in\Kn(S,\alpha)$ with
$v^2>0$. Let $\sigma_0$ be a generic point of an actual $v$-wall
$\mathcal W$ in the distinguished component and fix a phase $\phi$ with
$\cM_{\sigma_0}(v,\phi)\ne\varnothing$. If $S$ is a K3 or abelian
surface with $\rho(S)=1$, assume in addition that $\mathcal W$ is
isotropic.

There are stability conditions $\tau$ arbitrarily close to
$\sigma_0$ in the same open wall stratum for which a Fourier--Mukai
equivalence $\Phi\colon\rmD^b(S,\alpha)\xrightarrow{\sim}
\rmD^b(Y,\beta)$ followed by a shift $[k]$ induces an isomorphism
\[
  \cM_{\sigma_0}(v,\phi)=\cM_\tau(v,\phi_\tau)
    \xrightarrow{\ \sim\ }\mathfrak M_H(u).
\]
Here $\phi_\tau$ is obtained by continuing the phase $\phi$ of $v$
along the wall, $H$ is a rational ample class on $Y$ and
$u=(-1)^k\Phi_*v$ has positive rank, where $\Phi_*$ is the induced
map on numerical classes.
\end{theorem}

In particular, if $\rho(S)\ge2$ the theorem applies also to
anisotropic walls. The class $v$ may be divisible in $L$.

\subsection*{The vertical wall}
Recall that a quasi-compact morphism
$\pi\colon\cM\to M$ to an algebraic space is a \emph{good moduli
space} if $\pi_*$ is exact on quasi-coherent sheaves and
$\cO_M\to\pi_*\cO_\cM$ is an isomorphism
\cite[Definition~4.1]{Alper2013Good}. We denote the good moduli space
of $\cM_\sigma(v,\phi)$ by $M_\sigma(v,\phi)$.
The semistable objects of a given phase, together with zero,
form an abelian category of finite length. Its simple objects are
the stable objects (\cref{sub:vw}). Two semistable objects of class
$v$ and phase $\phi$ have the same image in $M_\sigma(v,\phi)$
if and only if they are \emph{$S$-equivalent}, i.e., they have the
same stable factors with multiplicities (\cref{lm:closed-and-lifts}).

In particular, \cref{intro:wall} gives a description of the closed
points of $M_{\sigma_0}(v,\phi)$ in terms of sheaves on $Y$.
Indeed, in \cref{sec:vertical-wall} we show that for any twisted
surface $(Y,\beta)$, any real ample class $H$ and any class $u$
of positive rank the closed points
of the good moduli space of $\mathfrak M_H(u)$ correspond to
Uhlenbeck equivalence classes of torsion-free slope-semistable
$\beta$-twisted sheaves of class $u$ (\cref{prop:uhlenbeck-points}).
For such a sheaf, let $F$ be the direct sum of the factors of a
filtration with torsion-free slope-stable quotients of the same
slope. Two sheaves are \emph{Uhlenbeck equivalent} if they give
isomorphic double duals $F^{\vee\vee}$ and the same zero-cycle of
$F^{\vee\vee}/F$, weighted by the lengths at the support points,
as in the classical Uhlenbeck compactification
\cite[Definitions~8.2.7, 8.2.10 and Theorem~8.2.11]{HL2010}.
This description follows from the classification of stable objects
of phase one. These are precisely the slope-stable bundles of the
prescribed slope and the twisted skyscraper sheaves shifted by
$[-1]$ (\cref{prop:vertical-classification}). Moreover, we can
replace $H$ by a nearby rational polarization without changing the
stack or the stable factors (\cref{lemma:vertical-approximation}).

For an untwisted smooth polarized surface and a class of positive
rank, the second author proved ampleness on the vertical wall and
constructed a morphism from the Uhlenbeck compactification to the
good moduli space which is bijective on points
\cite[Theorems~6.9 and~7.1]{taj}. For a rational polarization we
construct a determinant line bundle on the stack which descends
to an ample line bundle on the moduli space (\cref{prop:bm-class}).
Our description of the closed points and of this determinant class
extends \cite[Proposition~2.2(iii) and Proposition/Definition~5.5]{taj}
to twisted sheaves.

\subsection*{Relation to earlier work}
Suppose again that $S$ is minimal of Kodaira dimension zero.
We identify $[E]\in L$ with its Mukai vector
$\ch(E)\sqrt{\Td_S}$ (\cref{sub:normalized-ch}) and call it
\emph{primitive} if it is nonzero and indivisible in $L$.

For primitive $v$ with $v^2>0$ on a K3 surface, Bayer and Macr\`i
identified the coarse moduli space at a generic point of an isotropic
wall with an Uhlenbeck compactification on a possibly twisted K3 surface
\cite[Lemma~8.1, Proposition~8.2 and the discussion following its proof]{BMmmp}.

On Enriques surfaces \cite[\S8.2.1 and Proposition~8.7]{NuerYoshiokaMMP}
and bielliptic surfaces \cite[Proposition~14.3]{Nuer2021bielliptic},
the contraction from an adjacent chamber was identified with the
Li--Gieseker--Uhlenbeck morphism when the wall lattice contains a
primitive isotropic class $u$ of length $\operatorname{ord}(K_S)$.
Here $u$ has \emph{length} $l>0$ if its pullback to the canonical
cover is $l$ times a primitive vector
\cite[Lemma~3.2]{NuerYoshiokaMMP}, \cite[Lemma~2.3]{Nuer2021bielliptic}.
In the Enriques case one also assumes that $v$ is minimal
\cite[Proposition and Definition~6.3]{NuerYoshiokaMMP}, i.e.,
$(v,w)\ge0$ for every $w$ in the wall lattice of square $-2$ or
$-1$ represented by a semistable object of the chosen phase at a
generic point of the wall.

\subsection*{Moving along a wall}
In each of these constructions the isotropic class belongs to the
wall lattice. Why can we dispense with this condition when
$\rho(S)\ge2$? Suppose that a Fourier--Mukai equivalence
$\Phi\colon\rmD^b(S,\alpha)\xrightarrow{\sim}\rmD^b(Y,\beta)$
takes a family of objects of class $w$ to the twisted skyscraper
sheaves on $Y$. Suppose further that for a stability condition
$\tau$ on the wall the members of this family are $\tau$-stable
of the same phase. We have
\[
   w^2=0,\qquad \rk(\Phi_*v)=-(v,w).
\]
By \cref{prop:transfer}, to obtain the isomorphism of
\cref{intro:wall} at $\tau$ it suffices that
\[
   (v,w)\ne0,\qquad Z_\tau(w)\in\bR Z_\tau(v).
\]
The last condition need only hold at \emph{one} point of the wall.

In \cref{sec:isotropic} we show that, as we follow the chosen phase,
the moduli stack is locally constant on the open wall stratum.
Normalize the central charge $Z$ so that $Z(v)=-1$ and extend it
by real linearity to $L\otimes\bR$. The wall lattice has rank two
and is contained in $\ker\Im Z$ (\cref{lemma:wall-lattice}).
If $\rho(S)\ge2$, this kernel has dimension at least three.
By varying $\Im Z$ slightly along the wall we can arrange that
the kernel contain a rational isotropic line outside the span of
the wall lattice (\cref{lemma:wall-auxiliary-alignment}). This is
what allows us to treat anisotropic walls. In Picard number one,
collinearity at a single point already forces $w$ to belong to
the wall lattice (\cref{rmk:k3-rank-one-walls}).

The twist on the partner can be necessary even when $\alpha=0$.
Let $X\subset\bP^5$ be a very general intersection of three quadrics,
i.e., one outside a countable union of proper closed subsets of the
parameter space. In \cref{ex:four-pts} we exhibit a wall on which
a $\bP^3$ in the Hilbert scheme $X^{[4]}$ of length-four subschemes
of $X$ maps to a single point of the moduli space.
The \emph{divisibility} of a nonzero vector $u$ is the positive
generator of the ideal of pairings $(u,x)$ with all $x$ in the
ambient lattice.
Every primitive isotropic vector in the wall lattice has divisibility
two, whereas the class of an ordinary skyscraper sheaf has
divisibility one. The partner we obtain is the degree-two K3 surface
associated to the net of quadrics, with its Brauer class of order two
\cite[Lemmas~12--15]{McKinnieSawonTanimotoVarilly}.

\subsection*{Projectivity and the distinguished component}
The description of the vertical wall applies to arbitrary smooth
projective complex surfaces. The projectivity theorem of our
companion paper \cite[Theorem~A]{NTTProjectivity} applies throughout
each connected component containing a stability condition
constructed by Z.~Li \cite[Theorem~1.1]{Li2026twisted}.

In \cref{sec:geometric-surfaces} we compare Li's construction with
the family of slope tilts. Li starts with the stability
conditions of C.~Li, Zhiyu Liu, Ziqi Liu, Macr\`i, Perry, Stellari
and Zhao \cite[Theorem~6.2]{LLLMPStZ26} and uses the
description of twisted sheaves as modules over an Azumaya algebra.
For untwisted surfaces Cheng and Feyzbakhsh computed the central
charge and identified the heart with a slope tilt
\cite[Lemma~3.2 and the preceding display]{ChengFeyzbakhsh2026}.
For twisted surfaces we show that, after an orientation-preserving
real linear change of central charge and the corresponding change
of phases, Li's stability condition is one of the slope tilts
(\cref{prop:comparison-Li}). The key observation, also used in
\cref{prop:transfer}, is that when all twisted skyscraper sheaves
are stable of phase one and charge $-1$, the imaginary part of the
central charge determines the heart (\cref{lemma:geometric-criterion}).

It follows that all of Li's stability conditions on a fixed twisted
surface lie in the distinguished component.
For every $\sigma$ in this component, every $0\ne v\in L$ and
every $\phi\in\bR$, the stack $\cM_\sigma(v,\phi)$ is open and
of finite type and $M_\sigma(v,\phi)$ is a projective scheme
(\cref{cor:moduli-real}). If the stack is nonempty, the divisor
class $\ell_\sigma(v)$ of Bayer and Macr\`i
\cite[Theorem~1.1 and Lemma~3.3]{BMprojectivity} is ample.
Here $v$ need not be primitive and $\sigma$ may lie at an
intersection of walls. On the vertical wall for a rational
polarization we give a determinant line bundle whose numerical
class is a positive multiple of $\ell_\sigma(v)$
(\cref{prop:bm-class}).

Projectivity for $v$-generic stability conditions in the distinguished
component was known on K3 surfaces
\cite[Theorem~1.3(a)--(b)]{BMprojectivity}, abelian surfaces
\cite[Theorem~1.4]{MYYSomeModuli} and Enriques surfaces
\cite[Theorems~1.1 and~1.2(a)]{Nuer2014Enriques}.
For $v^2\ge0$, see also \cite[Theorem~3.13]{Yoshioka2016Remarks}
for classical Enriques surfaces and
\cite[Theorems~8.6 and~11.2]{Nuer2021bielliptic} for bielliptic surfaces.
The comparison with Gieseker moduli spaces used for abelian
surfaces also applies to K3 surfaces of Picard number one.
For the large volume limit see
\cite[Propositions~3.2.1 and~3.2.7]{MYY2018}.

These results also give ampleness of $\ell_\sigma(v)$ on K3 and
Enriques surfaces and, for fixed determinant, on bielliptic surfaces.
On twisted K3 and abelian surfaces, Debarre and Macr\`i used an
argument of Sacc\`a to prove ampleness in the distinguished component
when every semistable object of class $v$ is stable
\cite[Theorem~4.8 and Proposition~4.9]{DebarreMacriCompleteCurves}.

On a K3 surface, let $M$ be the moduli space of Gieseker-stable
sheaves of primitive Mukai vector $v$ with $v^2>0$ for a generic
polarization. Bayer and Macr\`i showed that varying $\sigma$ gives
every smooth birational model of $M$ with trivial canonical bundle
\cite[Theorem~1.2(c)]{BMmmp}.
At the walls considered in \cref{intro:wall}, strictly semistable
objects occur even for primitive $v$.

\subsection*{Constructing the partners}
We return to the proof of \cref{intro:wall}. In
\cref{sec:generic-kodaira-zero} we construct the required families
of stable objects. For K3 surfaces we choose the primitive
isotropic class to pair positively
with each class of square $-2$ whose charge lies on the same ray
(\cref{lemma:wall-isotropic-root-test}). This ensures that every
semistable object of that class is stable (\cref{lemma:primitive-null-stable}).
For abelian surfaces
we use the density of rational isotropic lines of nonzero rank.
The corresponding families come from moduli of stable twisted
sheaves \cite[Proposition~3.5.2 and proof of Theorem~3.5.3]{LiZou2026}.

For Enriques surfaces we can take the surface itself as partner.
In the untwisted case we use Yoshioka's description of the
moduli spaces for primitive isotropic classes of length two
\cite[Theorem~3.2(1) and its proof]{Yoshioka2016Remarks}.
For an Enriques surface with nontrivial Brauer class,
Addington and Wray showed that any twisted Fourier--Mukai partner
is isomorphic to the original twisted surface
\cite[Theorem in the introduction]{AddingtonWray2020}.
To construct such an equivalence we use the fact that the twisted
point class is twice a primitive characteristic vector $e$ in
$L=\Kn(S,\alpha)$, i.e., $(e,x)\equiv x^2\pmod 2$ for all $x\in L$.
We choose a primitive isotropic vector $u\equiv e\pmod{2L}$ and
construct the family of class $2u$ by descent from
the K3 cover (\cref{lemma:twisted-enriques-lattice,lemma:enriques-aligned-partner}).

Recall that a bielliptic surface is a quotient of a product of two
elliptic curves by a finite abelian group acting faithfully on
each factor, by translations on the first and with rational quotient
on the second \cite[\S2.1, Table~2]{Nuer2021bielliptic}.
On a bielliptic surface we construct a group of
Fourier--Mukai autoequivalences for which the orbit of the line
spanned by the twisted point class is dense in the real projective
quadric of isotropic lines. The images of the twisted skyscraper
sheaves under these autoequivalences are stable throughout the
distinguished component
(\cref{lem:twisted-bielliptic-equivariant-fm,prop:twisted-bielliptic-point-moduli}).

For untwisted bielliptic surfaces the first author used isotropic
classes to construct Fourier--Mukai transforms at a dense set of
points in a chamber \cite[Lemmas~8.3 and~8.4]{Nuer2021bielliptic}.
Potter in the split (cyclic) case and Tochitani in general described the
autoequivalence group in terms of standard equivalences and relative
Fourier--Mukai transforms \cite[Theorem~1.2]{Potter2017},
\cite[Main Theorem~1]{Tochitani2026}. In the twisted case one
cannot in general trivialize the Brauer class on the canonical
cover. Indeed, Ferrari, the third author and Vodrup proved that
pullback to this cover is injective on Brauer groups when the
two elliptic curves are not isogenous
\cite[Theorem~B]{FerrariTirabassiVodrup2022}. We pass to a further
cover by a product of elliptic curves and descend suitable powers
of the transforms on the two factors. It is the density of the
resulting orbit of the point class that allows us to take the
original twisted surface as partner.

Finally, suppose that $S$ is an untwisted bielliptic surface of
non-cyclic type, i.e., the group in the quotient presentation
above is non-cyclic. Let $f$ be the fibre class of its Albanese
fibration, the projection to the quotient of the first elliptic
curve. Its relative Jacobian $J$, parametrizing degree-zero line
bundles on the fibres, is again bielliptic, and the fibration has no section
\cite[Chapter~1, Proposition~1.25 and Corollary~3.5]{Boada2021}.
The obstruction to a universal line bundle gives rise to a nontrivial Brauer class
$\beta$ on $J$. The twisted Poincar\'e sheaf induces an equivalence
$\rmD^b(J,\beta)\simeq\rmD^b(S)$ (cf.~\cite[Chapter~3, \S4]{DonagiPantev2008}).
Write $\ch_S(v)=(\rk(v),c_1(v),\ch_{S,2}(v))$ for the rank, first Chern
class and degree of the second Chern character of $v\in\Kn(S)$.
Suppose that $v$ has nonzero fibre degree $c_1(v)\cdot f$ and that the central
charges of $v$ and $(0,f,0)$ are collinear at a stability
condition in the distinguished component. In
\cref{thm:bielliptic-twisted} we show that the inverse Poincar\'e
transform, followed by a shift, identifies the moduli stack with
one on the vertical wall on $(J,\beta)$ for a class of rank
$|c_1(v)\cdot f|$. This holds for every phase for which the stack
is nonempty, even at an intersection of walls.

\subsection*{Notation}
We work over $\bC$.
All functors on derived
categories are understood to be derived. We denote the cohomology
sheaves of a complex $E$ by $\bH^i(E)$ and write $\rmH^i$ for
sheaf cohomology and $\Ext^i(E,F)=\Hom(E,F[i])$.
\subsection*{Acknowledgments}
Sofia Tirabassi would like to thank J.~Alper and D.~Rydh for interesting
mathematical discussions about moduli stacks and good moduli spaces.
Howard Nuer was partially supported by grant~3175/25 from the
Israel Science Foundation. Sofia Tirabassi was partially supported
by grant~\mbox{VR2023-03837} from the Swedish Research Council and
by grant~2023.0395 from the Knut and Alice Wallenberg Foundation.\par

\subsection*{AI Disclosure}
Howard Nuer used OpenAI's Codex with \mbox{GPT-6 Astra},
\mbox{GPT-6.2 Astra} and \mbox{GPT-6.3 Astra} to help develop and
check proofs and verify references.
He also used these models to draft and edit the text.
Sofia Tirabassi used Anthropic's Claude Opus~5.5 and Fable~5.2 to
check and improve existing arguments and proofs. She also used them
to improve the exposition and edit the text.
We take full responsibility for the proofs, references and conclusions.

\section{Preliminaries}\label{sec:preliminaries}

We first recall the conventions of
\cite[\S1]{NTTProjectivity} concerning twisted sheaves and
stability conditions. We then prove two lemmas on deformations
which will be used in studying walls.

\subsection{Twisted sheaves}\label{sub:preBr}
Let $X$ be a smooth projective surface and $\alpha\in\Br(X)$.
Choose $n>0$ with $n\alpha=0$. By the Kummer sequence we can lift
$\alpha$ to a class in $\rmH^2_{\text{\'et}}(X,\bmu_n)$, where
$\bmu_n$ is the group of $n$-th roots of unity. We fix a gerbe
$\pi\colon\scX\to X$ banded by $\bmu_n$ representing this lift
\cite[Tag~03PL]{stacks-project}, \cite[Theorem~3.11]{BerghSchnurer2021}.
Thus $\scX$ is \'etale locally the classifying stack of
$\bmu_n$-torsors, with the stabilizers identified with $\bmu_n$.

Denote by $\Coh(\scX,j)$ the category of coherent sheaves on
which a stabilizer element $\zeta$ acts by $\zeta^j$, and by
$\rmD^b(\scX,j)$ its bounded derived category. We refer to $j$
as the weight, considered modulo $n$. We have equivalences
\[
 \Coh(\scX,j)\simeq\Coh(X,j\alpha),\qquad
 \rmD^b(\scX,j)\simeq\rmD^b(X,j\alpha)
\]
by \cite[Corollaries~4.11 and~5.8]{BerghSchnurer2021}. Weights
add under tensor product and change sign under duality. In weight
zero the equivalence is given by $\pi_*$ with inverse $\pi^*$.
For a closed point $x\in X$, let $i_x\colon\scX_x\hookrightarrow\scX$
be the inclusion of the fibre and $\mathcal L_x$ the line bundle of
weight one on $\scX_x$. We write $\cO_x=i_{x*}\mathcal L_x$ for the
twisted skyscraper sheaf at $x$.

By \cite[Theorem~1.1]{deJong-Gabber} and
\cite[Corollary~2.2.2.2]{Lie2007}, there exists a locally
free sheaf $\cU$ of weight one and positive rank. Then
$\mathcal A_\cU=(\pi_*\sEnd(\cU))^{\mathrm{op}}$ is an Azumaya
algebra, i.e., \'etale locally a matrix algebra, of class $-\alpha$.
Indeed, the transition maps of $\sEnd(\cU)$ are given by
conjugation by those of $\cU$. The Morita equivalence
\[
 \Coh(\scX,1)\longrightarrow\Coh_{\mathrm{left}}(X,\mathcal A_\cU),
 \qquad E\longmapsto\pi_*\sHom(\cU,E)
\]
commutes with base change \cite[Proposition~2.2.2.3]{Lie2007}.

\subsection{Numerical invariants}\label{sub:normalized-ch}
Write $\rmA^*(X)$ and $\rmN^*(X)$ for the rings of cycles modulo
rational and numerical equivalence, respectively. A subscript
$\bQ$ or $\bR$ denotes extension of scalars. On rational Chow
groups $\pi^*$ is an isomorphism with inverse $n\pi_*$
\cite[Propositions~6.1(i) and~1.17]{Vistoli1989}.

We write $\ch_X\colon\rmK^0(X)\to\rmA^*(X)_\bQ$ for the ordinary
Chern character on $X$ and use the same symbol for the induced map
$\Kn(X)\to\rmN^*(X)_\bQ$. For an object $E$ on the gerbe,
$\ch_\scX(E)$ is its Chern character in $\rmA^*(\scX)_\bQ$ and
$\ch(E)$ its normalized Chern character in $\rmA^*(X)_\bQ$.
We denote the respective components of codimension $i$ by
$\ch_{X,i}$, $\ch_{\scX,i}$ and $\ch_i$.

\begin{defn}\label{def:normalized-ch}
For $E\in\rmD^b(\scX,j)$ we use the normalized Chern character
\[
 \ch(E)=(\pi^*)^{-1}\ch_\scX(E)=n\pi_*\ch_\scX(E)\in\rmA^*(X)_\bQ .
\]
We denote its numerical image by the same symbol, and for
$B\in\rmN^1(X)_\bR$ we put $\ch^B(E)=e^{-B}\ch(E)$.
\end{defn}

This normalization is multiplicative even for different weights.
We have $\ch_0(E)=\rk E$, $\ch_1(E)=c_1(E)$ and $\ch(\cO_x)=[x]$
\cite[\S1.2]{NTTProjectivity}. We denote by $\int_X$ the degree
of the component of codimension two, and put
$c^\vee=c_0-c_1+c_2$ for a graded class $c$.

\subsubsection{The Euler pairing}\label{sub:Knum}
Let $\Td_X$ be the Todd class of $X$. Following
\cite[Definition~2.2.7.6]{Lie2007}, we write
$\chi^g(\scX,E)=\int_X\ch(E)\Td_X$ for the geometric Euler
characteristic.

\begin{lm}\label{lemma:euler-geometric}
For $G\in\rmD^b(X)$ we have
$\chi^g(\scX,\pi^*G)=\chi(\scX,\pi^*G)=\chi(X,G)$.
\end{lm}
Indeed, $\pi_*$ is exact and $\pi_*\pi^*G=G$, while
$\ch(\pi^*G)=\ch_X(G)$, so the assertion follows by Riemann--Roch.
Applying this to $E^\vee\otimes F$, which descends to $X$ if
$E$ and $F$ have the same weight, gives the following.

\begin{lm}\label{lemma:euler-pairing}
For $E,F\in\rmD^b(\scX,j)$ we have
$\chi(E,F)=\int_X\ch(E)^\vee\ch(F)\Td_X$.
\end{lm}

\begin{prop}[{\cite[\S1.3]{NTTProjectivity}}]\label{prop:Knum}
The numerical Grothendieck group $\Kn(\scX,1)=\Kn(X,\alpha)$ is
free of finite rank. The normalized Chern character embeds it in
$\rmN^*(X)_\bQ$ and induces an isomorphism over $\bQ$.
\end{prop}

\subsection{Stability conditions}\label{sub:vw}
Fix a triangulated category $\frD$ and a homomorphism
$v\colon\rmK(\frD)\to\Lambda$ from its Grothendieck group to a
lattice of finite rank whose real span is generated by the image.
We use $v(E)$ for $v([E])$ and, when there is no ambiguity, $v$
also for a fixed class. In the case of $\rmD^b(\scX,1)$ we take
the numerical class in $\Kn(\scX,1)$ unless otherwise specified.

\subsubsection{Slicings}\label{sub:slicings}
We write a Bridgeland stability condition as
$\sigma=(Z,\cP)$, with central charge $Z\colon\Lambda\to\bC$ and
slicing $\cP$, or as $(\frA,Z)$, where $\frA=\cP(0,1]$ is the
heart of the corresponding bounded $t$-structure
\cite[Definitions~3.3 and~5.1, Proposition~5.3]{bridgeland2007stability}.
We also write $\cP_\sigma$ for the slicing of $\sigma$.
Here $\cP(I)$ denotes the extension closure of the slices of phases
in the interval $I$. Each $\cP(\phi)$ is abelian, its nonzero
objects are semistable of phase $\phi$, and
$Z(E)=Z(v(E))\in\bR_{>0}e^{i\pi\phi}$ for such an object.
We have $\cP(\phi+1)=\cP(\phi)[1]$ and
$\Hom(\cP(\phi),\cP(\psi))=0$ for $\phi>\psi$.
The stable objects are the simple objects of the slice.

Every nonzero $E$ has a Harder--Narasimhan (HN) filtration by
triangles with factors $A_i\in\cP(\phi_i)$ of strictly decreasing
phases $\phi_1>\cdots>\phi_m$. We write
\[
  \phi^+_\sigma(E)=\phi_1,\qquad
  \phi^-_\sigma(E)=\phi_m,\qquad m_\sigma(E)=\sum_i|Z(A_i)|
\]
for the extreme phases and the mass, and put $m_\sigma(0)=0$.

Let $\widetilde{\GL}^+(2,\bR)$ denote the universal cover of the group
of orientation-preserving real-linear automorphisms of $\bC$.
By \cite[Lemma~8.2]{bridgeland2007stability}, its right action on
stability conditions is given by
\[
 (Z,\cP)\cdot(M,f)=(M^{-1}\circ Z,\cP\circ f).
\]
Here $f$ is an increasing lift of the action of $M$ on rays, so
$M(e^{i\pi\phi})\in\bR_{>0}e^{i\pi f(\phi)}$ and
$f(\phi+1)=f(\phi)+1$. This replaces the phase $\phi$ by
$f^{-1}(\phi)$ without changing the semistable objects.

\subsubsection{Deformations}\label{sub:deformations}
We denote by $\Stab_\Lambda(\frD)$ the space of stability conditions
satisfying the support property with respect to $v$. For
$\sigma=(Z,\cP)$ we also write $Z$ for the real-linear extension
of the central charge to $\Lambda_\bR$. The support property requires
a quadratic form $Q$ on $\Lambda_\bR$ that is negative definite on
$\ker Z$ and satisfies $Q(v(E))\ge0$ for every semistable $E$.
We call $Q$ a \emph{support form}. This condition is equivalent to the
norm bound in the introduction with $[E]$ replaced by $v(E)$
\cite[Definitions~11.2--11.3 and Lemma~11.4]{BMS2016}. We write
$\Stab(X,\alpha)=\Stab(\scX,1)$ for the space obtained with the
full numerical group.

A slicing is \emph{locally finite} if for some $0<\eta<1/2$ and every
$t\in\bR$ the category $\cP((t-\eta,t+\eta))$ has finite length
for its strict exact sequences, i.e., the exact triangles with terms
in the interval
\cite[Lemma~4.3 and Definition~5.7]{bridgeland2007stability}.
The support property implies local finiteness
\cite[\S1.4.2]{NTTProjectivity}. Thus each slice has finite length.
A direct sum of stable objects of the same phase is called
\emph{polystable}. Taking the direct sum of the factors in a
Jordan--H\"older filtration gives the unique polystable representative
of an $S$-equivalence class up to isomorphism. For an arbitrary object we consider the stable factors of
all its HN factors.

On stability conditions we use Bridgeland's generalized metric
\cite[Proposition~8.1]{bridgeland2007stability}
\[
 d(\sigma,\tau)=\sup_{E\ne0}\max\left\{
   \max_{\pm}|\phi^\pm_\sigma(E)-\phi^\pm_\tau(E)|,\,
   \left|\log\frac{m_\sigma(E)}{m_\tau(E)}\right|\right\}.
\]

\begin{thm}[{\cite[Theorem~11.10 and Proposition~11.5(b)]{BMS2016}}]
\label{thm:deformation}
The map $\Stab_\Lambda(\frD)\to\Hom(\Lambda,\bC)$ sending a stability
condition to its central charge is a local homeomorphism. On each
connected component the distance $d$ is finite. A support form
for a stability condition remains a support form throughout some
neighbourhood of it.
\end{thm}

We recall the following consequence of the support property
\cite[\S1.4.2]{NTTProjectivity}.
\begin{lm}[Uniform control of factors]\label{lemma:uniform-factors}
  Let $\sigma_0\in\Stab_\Lambda(\frD)$.
  \begin{enumerate}
    \item\label{item:phase-gap} For every $M>0$ and $\phi\in\bR$,
    there is a $\delta>0$ such that any nonzero object $F$ with
    $m_{\sigma_0}(F)\le M$ and
    \[
      \phi-\delta<\phi^-_{\sigma_0}(F)\le\phi^+_{\sigma_0}(F)<\phi+\delta
    \]
    is $\sigma_0$-semistable of phase $\phi$.
    \item\label{item:uniform-factors} Let $\{E_u\}$ be a collection of
    $\sigma_0$-semistable objects of the same phase $\phi$ and bounded
    $\sigma_0$-mass. There is a neighbourhood $U$ of $\sigma_0$ such that
    for every $\tau\in U$ and every $u$, each $\tau$-HN factor of
    $E_u$ belongs to $\cP_{\sigma_0}(\phi)$, as do all its
    $\tau$-Jordan--H\"older factors. In particular, if all the $E_u$ are
    $\sigma_0$-stable, they remain stable throughout $U$.
  \end{enumerate}
\end{lm}

\subsubsection{Walls and chambers}\label{sub:abstract-walls}
Fix a component of $\Stab_\Lambda(\frD)$ and a class
$0\ne u\in\Lambda$. For $w\in\Lambda\setminus\bQ u$ we call
\[
  W(u,w)=\{\sigma\mid
  \Im\bigl(Z_\sigma(w)\overline{Z_\sigma(u)}\bigr)=0\}
\]
a \emph{numerical wall} if it is nonempty and proper in the
parameter space under consideration \cite[Definition~5.26]{MS2017}.
In the full component $W(u,w)$ has empty interior, since
$Z_\sigma(u)$ and $Z_\sigma(w)$ vary independently by
\cref{thm:deformation}.

The \emph{actual wall} for the decomposition $u=w+(u-w)$ consists
of those $\sigma$ for which there is an exact sequence
\[
  0\longrightarrow F\longrightarrow E\longrightarrow G\longrightarrow0
  \quad\text{in }\cP_\sigma(\phi)
\]
for some $\phi$, with $v(E)=u$, $v(F)=w$ and $F,G\ne0$. In particular,
$Z_\sigma(F)=\lambda Z_\sigma(E)$ for some $0<\lambda<1$.
We include such loci even when they have higher codimension.
The connected components of the complement of the actual walls are
the \emph{chambers}, and their points are \emph{$u$-generic}.

For primitive $u$, compare \cite[Proposition~5.27(2),(4)]{MS2017}.
For arbitrary $u$, \cite[Remark~5.28]{MS2017} gives a locally finite
choice of numerical walls. With our convention the actual walls
are locally finite. Indeed, by \cref{thm:deformation} we may fix
a support form locally and hence, by compactness of the unit sphere,
a common support constant $C$ after shrinking the neighbourhood.
The bound $\|w\|\le C|Z_\sigma(F)|\le C|Z_\sigma(u)|$ leaves only
finitely many possibilities for $w$.

Semistability of an object $E$ of class $u$ is constant in each
chamber. It is a closed condition by continuity of the extreme
phases. To see openness, suppose $E$ is semistable at a $u$-generic
point. Each nonzero term of a Jordan--H\"older filtration of $E$
has class in $\bQ_{>0}u$, for otherwise we would be on an actual
wall. The successive quotients also have classes in $\bQ_{>0}u$,
since their charges lie on the same ray. By
\cref{lemma:uniform-factors}(ii) they remain stable nearby, and
their phases remain equal by proportionality and continuity.
Thus $E$ remains semistable.

\begin{lm}\label{lemma:uniform-stability}
  Let $(\tau_t)_{|t|<a}$ be a continuous family in $\Stab_\Lambda(\frD)$
  with central charges $Z_t$ depending real-analytically on $t$.
  Let $\{E_u\}$ be objects of the same class in $\cP_{\tau_0}(\phi)$.
  Suppose that each is a nonsplit extension
  $0\to A_u\to E_u\to B_u\to0$ in this slice, where $A_u,B_u$
  are stable and $\Hom(B_u,E_u)=0$. For each $u$, assume that
  the continuous arguments near $\pi\phi$ satisfy
  \[
    \arg Z_t(A_u)<\arg Z_t(E_u)<\arg Z_t(B_u)\qquad(0<t\ll1).
  \]
  Then there is an $a'>0$ such that all the $E_u$ are $\tau_t$-stable
  for $0<t<a'$.
\end{lm}
\begin{proof}
  We adapt \cite[Lemma~3.1]{LiZhao2019}. The common $\tau_0$-mass
  of the $E_u$ bounds the masses of $A_u$ and $B_u$. By the support
  property only finitely many classes of these objects occur, so
  the inequalities hold on a common interval $(0,a')$.

  By \cref{lemma:uniform-factors}(ii), after shrinking $a'$ the
  $\tau_t$-HN filtration of each $E_u$, refined by stable factors,
  is a filtration in $\cP_{\tau_0}(\phi)$. If it were nontrivial,
  its first factor would be $A_u$, since $E_u$ has length two and
  $\Hom(B_u,E_u)=0$. This would give
  $\arg Z_t(A_u)\ge\arg Z_t(E_u)$, a contradiction.
\end{proof}

\begin{lm}[Specialization in a normalized slice]\label{lemma:uniform-specialization}
Fix $\sigma_0\in\Stab_\Lambda(\frD)$ and $v\in\Lambda$ with
$Z_{\sigma_0}(v)=-1$. For all sufficiently close $\sigma$ with
$Z_\sigma(v)=-1$, every object of class $v$ in $\cP_\sigma(1)$
lies in $\cP_{\sigma_0}(1)$. If moreover $Z_\sigma$ is real on
every $\sigma_0$-stable factor of every object of class $v$ in
$\cP_{\sigma_0}(1)$, then the two slices contain the same objects
of class $v$.
\end{lm}
\begin{proof}
An object $E\in\cP_\sigma(1)$ of class $v$ has $m_\sigma(E)=1$.
For $\sigma$ close to $\sigma_0$ we have $m_{\sigma_0}(E)\le2$
and $|\phi^\pm_{\sigma_0}(E)-1|\le d(\sigma,\sigma_0)$. Thus
\cref{lemma:uniform-factors}(i) with $M=2$ gives the first assertion.

Conversely, the $\sigma_0$-stable factors in the statement have
$\sigma_0$-mass at most one, so by \cref{lemma:uniform-factors}(ii)
they remain stable in a common neighbourhood. If their new charges
are real and $d(\sigma,\sigma_0)<1/2$, their phases are still one.
The assertion follows by extension closure.
\end{proof}

\subsection{Families of twisted complexes}\label{ssub:conventions}
\label{sub:BS-embedding}
For a $\bC$-scheme $T$ write $\scX_T=\scX\times T$, and similarly
for other spaces. A family over $T$ is a $T$-perfect complex $E$ of
weight one on $\scX_T$. This means that on smooth charts $E$ is
locally represented by a bounded above complex of finite free
modules and has locally finite Tor-amplitude over $T$. The latter
condition means that all derived tensor products of $E$ with
pullbacks of quasi-coherent sheaves from $T$ have cohomology in a
common finite interval, locally on $\scX_T$. Since $\scX_T$ is smooth
over $T$, this is equivalent to $E$ being perfect, i.e., locally
represented by a bounded complex of vector bundles of finite rank
\cite[Tags~0DI2 and~068X]{stacks-project}.

Write $E_t$ for the derived restriction to a fibre. The family is
\emph{universally gluable} if $\Ext^i(E_{\bar t},E_{\bar t})=0$
for every geometric point $\bar t$ of $T$ and every $i<0$.

To describe the stack $\rmD^{\pug}_\scX$ of such families,
choose a Brauer--Severi variety $P\to X$ of class $\alpha$.
Thus $P$ is \'etale locally a projective space over $X$. The embedding
of $\rmD^b(X,\alpha)$ as a component of $\rmD^b(P)$
\cite[Theorem~6.2]{BerghSchnurer2021} identifies twisted families
with perfect complexes on $P_T$ whose fibres lie in the base
change of this component \cite[Lemma~1.10]{NTTProjectivity}.
This condition is open and the embedding preserves and reflects
universal gluability. Thus $\rmD^{\pug}_\scX$ is an open substack
of the stack of universally gluable perfect complexes on $P$.
In particular, it is algebraic and locally of finite presentation
over $\bC$, with quasi-affine diagonal of finite presentation
\cite[Proposition~1.11]{NTTProjectivity}. See also
\cite[Definition~9.1 and Proposition~9.2]{BLMNPS2021}.
Throughout we follow the numbering of the published version
of \cite{BLMNPS2021}.

We will use the same base change argument for integral transforms.
A representable smooth proper projection is flat and concentrated,
i.e., quasi-compact, quasi-separated and of finite cohomological
dimension after base change by any quasi-compact quasi-separated
algebraic stack. Its derived pushforward therefore commutes with
arbitrary base change
\cite[Definition~2.4, Lemma~2.5(3) and Corollary~4.13]{HallRydh2017}.
\subsection{Moduli spaces and the Bayer--Macr\`i class}
\label{sub:fixed-phase-general}

We recall the results of \cite[\S\S2--3]{NTTProjectivity} that we
will use to study moduli spaces on walls. Let $X$ be a smooth
projective complex surface and $\pi\colon\scX\to X$ a $\bmu_n$-gerbe
representing $\alpha\in\Br(X)$. Put
\[
  \cD=\rmD^b(X,\alpha)=\rmD^b(\scX,1),\qquad
  L=\Kn(X,\alpha)=\Kn(\scX,1).
\]
Let $\sigma=(Z,\cP)$ be a stability condition on $\cD$ satisfying
the support property with respect to $L$. Recall that $G$ is a
\emph{classical generator} of $\cD$ if every object can be obtained
from $G$ by taking shifts, finite direct sums, cones and direct
summands in finitely many steps.

\begin{prop}[{\cite[Proposition~2.1]{NTTProjectivity}}]\label{prop:fixed-phase}
Suppose that for some classical generator $G$ of $\cD$ and some
function $h\colon\bR_{>0}\to\bZ_{\ge0}$ we have
\[
  \dim_\bC\Hom(G,E)\le h(m_\sigma(E))\qquad(0\ne E\in\cD).
\]
For every $0\ne v\in L$ and $\phi\in\bR$, the objects of class $v$
in $\cP(\phi)$ are the complex points of an open substack
$\cM_\sigma(v,\phi)\subset\rmD^{\pug}_\scX$ of finite type over
$\bC$. Its good moduli space $M_\sigma(v,\phi)$ exists and is
proper over $\bC$.
\end{prop}

The following observations are independent of the mass bound.
Since $\rmD^{\pug}_\scX$ is locally of finite type over $\bC$
(\cref{sub:BS-embedding}), each open substack is determined by its
complex points. Whenever the locus of objects of class $v$ and
phase $\phi$ is open we denote it by $\cM_\sigma(v,\phi)$. It is
empty unless $Z(v)\in\bR_{>0}e^{i\pi\phi}$.
A relatively perfect family of weight one over a finite type
$\bC$-scheme belongs to this open substack as soon as its closed
fibres have class $v$ and lie in $\cP(\phi)$. Indeed, negative
self-extensions vanish in $\cP(\phi)$, so the open locus of
universal gluability contains every closed point, and the same
holds for the inverse image of the substack
\cite[\S2.1, after Proposition~2.1]{NTTProjectivity}.

For the construction of the Bayer--Macr\`i class we need only the
conclusion of \cref{prop:fixed-phase} for the given $v$ and $\phi$.
We omit $\phi$ from the notation when it is understood and write
\[
  \pi_v\colon\mathfrak M(v)=\cM_\sigma(v)\longrightarrow
  M(v)=M_\sigma(v)
\]
when $\sigma$ is fixed. Along paths on which $Z(v)\ne0$ we choose
its phase continuously.

\begin{lm}[{\cite[Lemma~2.2]{NTTProjectivity}}]\label{lm:closed-and-lifts}
The closed points of $\mathfrak M(v)$ are the polystable objects.
Two complex points have the same image in $M(v)$ if and only if
they are $S$-equivalent.

For every morphism $g\colon C\to M(v)$ from a smooth projective
connected curve there are a finite surjective morphism
$\nu\colon C'\to C$ from a smooth projective connected curve and a
morphism $f\colon C'\to\mathfrak M(v)$ such that
\begin{equation}\label{eq:finite-lift}
  \pi_v\circ f=g\circ\nu.
\end{equation}
\end{lm}

\subsubsection{Determinants and descent}\label{sub:det-descent}
Write $\rmK(\scX,j)$ for the Grothendieck group of $\rmD^b(\scX,j)$.
For $y\in\rmK(\scX,1)$ and $x\in\rmK(\scX,-1)$ the derived tensor
product $y\cdot x$ has weight zero. By \cref{lemma:euler-geometric},
\begin{equation}\label{eq:mixed-pairing}
  \chi(y\cdot x)\coloneqq\chi(\scX,y\otimes x)
    =\int_X\ch(y)\ch(x)\Td_X.
\end{equation}
Since $\chi(y\cdot x)=\chi(x^\vee,y)$, this pairing factors through
the numerical groups and is perfect over $\bQ$ by \cref{prop:Knum}.

Let $\cE$ be the universal family on $\mathfrak M(v)\times\scX$
and $p,q$ the projections to $\mathfrak M(v)$ and $\scX$,
respectively. The twisted Donaldson morphism of
\cite[\S2.2]{NTTProjectivity} is the homomorphism
\[
  \lambda_\cE\colon\rmK(\scX,-1)\to\Pic(\mathfrak M(v)),\qquad
  x\longmapsto\det\rmR p_*(\cE\otimes q^*x).
\]
For a bundle of weight $-1$ we compute the pushforward after
descent in weight zero to $\mathfrak M(v)\times X$ and extend
to all classes by additivity.

\begin{cor}[{\cite[Corollary~2.4]{NTTProjectivity}}]\label{cor:descent}
If $\chi(S\cdot x)=0$ for every stable factor $S$ of every object
of $\mathfrak M(v)$, then $\lambda_\cE(x)$ descends to a line bundle
$L_x$ on $M(v)$, unique up to isomorphism. For every $k\ge0$,
pullback induces an isomorphism
\[
 \pi_v^*\colon\rmH^0(M(v),L_x^{\otimes k})\xrightarrow{\sim}
 \rmH^0(\mathfrak M(v),\lambda_\cE(x)^{\otimes k}).
\]
\end{cor}

Let $f\colon C\to\mathfrak M(v)$ be a morphism from a smooth
projective connected curve and put $\cE_C=(f\times\id_\scX)^*\cE$.
With $p_C,q_C$ the projections from $C\times\scX$ to $C$ and
$\scX$, respectively, we set
\[
  \Phi_f\colon\rmD^b(C)\to\cD,\qquad
  F\longmapsto\rmR q_{C*}(\cE_C\otimes p_C^*F).
\]

\begin{lm}[{\cite[Lemma~2.5]{NTTProjectivity}}]\label{lemma:donaldson-degree}
For every $x\in\rmK(\scX,-1)$ we have
\[
  \deg f^*\lambda_\cE(x)
  =\chi\bigl(\Phi_f(\cO_C)\cdot x\bigr)-\chi(\cO_C)\,\chi(v\cdot x).
\]
\end{lm}

Suppose $\mathfrak M(v)$ is nonempty. Let $\Gamma\subset L$ be
the set of classes of the stable factors of its objects. Their
masses are bounded by $|Z(v)|$, so $\Gamma$ is finite by the
support property. Put
\[
  A_\sigma(v)=\{\xi\in\Hom(L,\bR)\mid \xi(a)=0
                                      \text{ for every }a\in\Gamma\}.
\]
Since the stable factors all have phase $\phi$, the functional
$d_\sigma(v)(y)=\Im(-Z(y)/Z(v))$ belongs to $A_\sigma(v)$.
We write $\rmN^1(M(v))_\bR$ for $\Pic(M(v))\otimes_\bZ\bR$ modulo
numerical equivalence, tested on smooth projective curves, and
$[L_x]$ for the class of $L_x$.

\begin{prop}[{\cite[Proposition~2.6]{NTTProjectivity}}]\label{prop:general-bm}
There is a unique real linear map
$D\colon A_\sigma(v)\to\rmN^1(M(v))_\bR$ such that for every
$\xi\in A_\sigma(v)$ and every $f$ as above,
\begin{equation}\label{eq:general-degree}
  \deg(\pi_v\circ f)^*D(\xi)=\xi([\Phi_f(\cO_C)]).
\end{equation}
If $\xi(y)=\chi(y\cdot x)$ for $x\in\rmK(\scX,-1)$, then
$D(\xi)=[L_x]$. The \emph{Bayer--Macr\`i class} is
$\ell_\sigma(v)\coloneqq D(d_\sigma(v))$.
\end{prop}

\subsubsection{Li's stability conditions}\label{sub:li-ampleness}
Let $\cU$ be a locally free sheaf of weight one and positive rank on
$\scX$. Under the Morita equivalence of \cref{sub:preBr} with left
$\mathcal A_\cU$-modules, where $[\mathcal A_\cU]=-\alpha$, denote
by $\tau_\cU$ the stability condition on $\cD$ obtained from
Z.~Li's construction \cite[Theorem~1.1 and \S4.2.1]{Li2026twisted}.
Write $\Sigma_{\tau_\cU}$ for its connected component in
$\Stab(\scX,1)$ with respect to $L$.

For each $\sigma\in\Sigma_{\tau_\cU}$ we can choose a classical
generator $G$ and a constant $C_G>0$ such that
$\dim_\bC\Hom(G,E)\le C_G m_\sigma(E)$ for every $E\in\cD$
\cite[Proposition~5.5 and Corollary~5.6]{Li2026twisted}.
Applying \cite[Theorem~3.1 and \S3.5]{NTTProjectivity} gives the following.

\begin{thm}[{\cite[Theorem~A]{NTTProjectivity}}]\label{intro:ample}\label{cor:li-chambers}
For every $\sigma\in\Sigma_{\tau_\cU}$, $0\ne v\in L$ and
$\phi\in\bR$, the stack $\cM_\sigma(v,\phi)$ is open in
$\rmD^{\pug}_\scX$ and of finite type. Its good moduli space
$M_\sigma(v,\phi)$ is a projective scheme, and $\ell_\sigma(v)$
is ample whenever the stack is nonempty.
\end{thm}
\section{Geometric stability conditions on twisted surfaces}
\label{sec:geometric-surfaces}

Let $X$ be a smooth projective surface and $\pi\colon\scX\to X$
a $\bmu_n$-gerbe representing $\alpha\in\Br(X)$. As in
\cite[p.~23, before Proposition~5.2]{Li2026twisted}, we call a
stability condition on $\rmD^b(\scX,1)$ \emph{geometric} if all the
twisted skyscraper sheaves $\cO_x$ are stable of the same phase.

We compare the stability conditions obtained by tilting
$\Coh(\scX,1)$ with those constructed by Z.~Li. The comparison
rests on \cref{lemma:geometric-criterion}, which recovers the heart
from the imaginary part of the central charge once the twisted
skyscraper sheaves are stable of phase one and charge $-1$. We will
use the same criterion in \cref{lemma:point-family-criterion} to
pass to a Fourier--Mukai partner.

\subsection{Slope tilts and point sheaves}\label{sub:slope}

Write $\operatorname{Amp}(X)_\bR\subset\rmN^1(X)_\bR$ for the
ample cone. We identify numerical classes of codimension two with
their degrees. Thus $\ch(\cO_x)=(0,0,1)$ by \cref{sub:normalized-ch}.
Fix $\omega\in\operatorname{Amp}(X)_\bR$ and $B\in\rmN^1(X)_\bR$.
For $\cF\in\Coh(\scX,1)$ of positive rank, put
\[
  \mu_{\omega,B}(\cF)\coloneqq
  \frac{2\omega\cdot\ch_1^B(\cF)}{\omega^2\rk(\cF)},\qquad
  \mu_\omega\coloneqq\mu_{\omega,0}.
\]
Since $\ch^B=e^{-B}\ch$ (\cref{def:normalized-ch}), we have
$\mu_{\omega,B}=\mu_\omega-2\omega\cdot B/\omega^2$.
For sheaves of rank zero we put $\mu_{\omega,B}=+\infty$.
A torsion-free sheaf $\cF$ of positive rank is \emph{slope-semistable}
if $\mu_\omega(\cE)\le\mu_\omega(\cF)$ for every subsheaf
$\cE\subset\cF$ with $0<\rk(\cE)<\rk(\cF)$, and \emph{slope-stable}
if all these inequalities are strict. We also speak of
$\mu_\omega$-(semi)stability or $\mu_{\omega,B}$-(semi)stability.

The \emph{saturation} of a subsheaf $\cE\subset\cF$ is the inverse image of
the torsion subsheaf of $\cF/\cE$. Thus $\cE$ is \emph{saturated}
if and only if $\cF/\cE$ is torsion free. A \emph{saturated slope
Jordan--H\"older filtration} of a torsion-free slope-semistable
sheaf $\cF$ is a filtration by saturated subsheaves with slope-stable
factors of slope $\mu_\omega(\cF)$.

Our slope is twice that of Hotchkiss and Perry
\cite[Definition~10.4]{HP24}. Neither this factor nor the choice of
$B$ affects the ordering of slopes.
Every nonzero sheaf $\cF$ has a slope Harder--Narasimhan filtration
\cite[Remark~10.5 and the following paragraph]{HP24}. If the
torsion subsheaf is nonzero, it is the first factor, of slope
$+\infty$. The factors of finite slope are torsion-free
slope-semistable sheaves with strictly decreasing slopes.
Write $\mu^+_{\omega,B}(\cF)$ and $\mu^-_{\omega,B}(\cF)$ for
the largest and smallest slopes of the factors.
Cutting this filtration at slope zero gives the following
\emph{torsion pair} in $\Coh(\scX,1)$
\[
  \frT_{\omega,B}=\{\cF\mid\mu^-_{\omega,B}(\cF)>0\},\qquad
  \frF_{\omega,B}=\{\cF\mid\mu^+_{\omega,B}(\cF)\le0\},
\]
where both subcategories contain zero. By a torsion pair we mean
that $\Hom(\frT_{\omega,B},\frF_{\omega,B})=0$ and every sheaf
$\cF$ fits into an exact sequence $0\to T\to\cF\to F\to0$ with
$T\in\frT_{\omega,B}$ and $F\in\frF_{\omega,B}$. Since
$\mu_{t\omega,B}=t^{-1}\mu_{\omega,B}$ for $t>0$, rescaling
$\omega$ leaves the pair unchanged. For fixed $\omega$, it depends
on $B$ only through $\omega\cdot B$.

The \emph{tilt} at this torsion pair is the heart consisting of
complexes $E$ with $\bH^{-1}(E)\in\frF_{\omega,B}$,
$\bH^0(E)\in\frT_{\omega,B}$ and no other cohomology sheaves
\cite[Proposition~I.2.1]{HRS1996}. Its short exact sequences are
the exact triangles with all three terms in the heart.
Writing $\langle-,-\rangle$ for extension closure, we obtain the
following heart and central charge \cite[\S\S12.1--12.2]{HP24}
\begin{equation}\label{centralcharge}
 \begin{aligned}
 \Coh^{\omega,B}(\scX,1)&=\langle\frF_{\omega,B}[1],\frT_{\omega,B}\rangle,\\
 Z^\sharp_{\omega,B}(E)&=-\int_X e^{-i\omega}\ch^B(E)\\
 &=\tfrac12\omega^2\rk(E)-\ch_2^B(E)+i\,\omega\cdot\ch_1^B(E).
 \end{aligned}
\end{equation}
By \cite[Theorem~12.2]{HP24},
$\sigma_{\omega,B}=(\Coh^{\omega,B}(\scX,1),Z^\sharp_{\omega,B})$
is a stability condition with respect to the full numerical
lattice $\Kn(\scX,1)$.
To compare conventions, the twisted Chern character in
\cite[Definition~10.2]{HP24} is $\pi^*\ch^B(E)$. Thus by
\cref{def:normalized-ch} the same charge written on the gerbe is
\[
  Z^\sharp_{\omega,B}(E)=-n\int_\scX e^{-i\pi^*\omega}\pi^*\ch^B(E).
\]
The factor $n$ accounts for $\pi_*\pi^*=1/n$.

\begin{lm}\label{lemma:large-volume-shape}\label{lemma:skyscrapers-stable}
For $E\in\Coh^{\omega,B}(\scX,1)$ we have
$\omega\cdot\ch_1^B(E)=0$ if and only if $\bH^0(E)$ is supported
in dimension at most zero and $\bH^{-1}(E)$ is either zero or a
torsion-free slope-semistable sheaf of $\mu_{\omega,B}$-slope zero.
Every twisted skyscraper sheaf $\cO_x$ is $\sigma_{\omega,B}$-stable
of phase one.
\end{lm}
\begin{proof}
We adapt \cite[Lemmas~2.1 and~2.4]{taj}, undoing the shift in
Lemma~2.4. Put $F=\bH^{-1}(E)$ and $T=\bH^0(E)$. In the tilted heart
we have a short exact sequence
\[
  0\to F[1]\to E\to T\to0.
\]
Thus $\Im Z^\sharp_{\omega,B}(E)=0$ if and only if the imaginary
part vanishes on both $F[1]$ and $T$. The HN factors of $F$ have
nonpositive slope, so for $F[1]$ this amounts to all these slopes
being zero.

Let $Q$ be the torsion subsheaf of $T$. If $T/Q\ne0$, then
$\mu_{\omega,B}(T/Q)>0$. To compute the contribution of $Q$, take
a locally free sheaf $\cU$ of weight one and rank $r>0$. The sheaf
$G=\pi_*(\cU^\vee\otimes Q)$ has support $\pi(\operatorname{Supp} Q)$
and $\ch_{X,1}(G)=r\ch_1(Q)$ by \cref{sub:preBr,sub:normalized-ch}.
By \cite[Example~18.3.11]{Fulton1998}, $\ch_{X,1}(G)$ is the sum of the
curve components of its support, counted with their generic lengths.
It follows that $\omega\cdot\ch_1^B(T)=0$ precisely when $T$ is
supported in dimension at most zero.

Now $\cO_x$ lies in the tilt and has charge $-1$. Given a short
exact sequence $0\to A\to\cO_x\to Q\to0$ in the tilt, we have
$\bH^{-1}(A)=0$ and $\Im Z^\sharp_{\omega,B}(A)=0$. By the first
part, $A$ is a sheaf of finite length. Since $\bH^{-1}(Q)$ is a
torsion-free subsheaf of $A$, it vanishes. The sequence is therefore
exact in $\Coh(\scX,1)$, where $\cO_x$ is simple.
\end{proof}

\subsection{Recognition of the heart}

By \cref{lemma:skyscrapers-stable}, $\sigma_{\omega,B}$ is geometric.
We call a geometric stability condition \emph{normalized} if all
$\cO_x$ have phase one and charge $-1$. Since they have the same
numerical class (\cref{sub:normalized-ch,prop:Knum}), a rotation
and positive rescaling suffice to normalize any geometric stability
condition (\cref{sub:slicings}).

\begin{lm}[Recognition of the tilted heart]
\label{lemma:geometric-criterion}\label{lemma:heart-skyscrapers}
Let $\tau\in\Stab(\scX,1)$ be geometric and let $\rho$ be its
normalization. Then there exist $\omega,B\in\rmN^1(X)_\bR$
with $\omega$ ample such that
\[
  \Im Z_\rho=\omega\cdot\ch_1^B,\qquad
  \cP_\rho((0,1])=\Coh^{\omega,B}(\scX,1).
\]
In particular, after normalization the imaginary part of the
central charge determines the heart.
\end{lm}

\begin{proof}
Put $\frA=\cP_\rho((0,1])$. For an interval $I$ of degrees write
$\rmD^{I}$ for the objects of $\rmD^b(\scX,1)$ with cohomology
sheaves concentrated in $I$, and $\rmD_{\frA}^{I}$ for the
analogous subcategory with respect to the heart $\frA$. We write
$\le j$ for the interval of degrees at most $j$.

\emph{The torsion pair.}
We adapt the arguments of \cite[Lemma~10.1(a),(c),(d)]{briK3}
and \cite[Lemma~5.7(1),(3),(4)]{Dell25} to twisted sheaves.
Let $E\in\frA$ be stable and not isomorphic to any $\cO_x$.
Then $\Hom(\cO_x,E)=0$ by stability, and negative Ext groups
between $E$ and $\cO_x$ vanish in both directions. Since
$\cO_x\otimes\pi^*\omega_X\simeq\cO_x$, twisted Serre duality
\cite[Example~4.23]{HP24} gives
\[
  \Ext^i(E,\cO_x)\simeq\Ext^{2-i}(\cO_x,E)^\vee=0
  \qquad (i\ne0,1).
\]
On the fibre $\scX_x$ of \cref{sub:preBr}, write
$\mathbf L i_x^*E=V_x^\bullet\otimes\mathcal L_x$ for a complex
$V_x^\bullet$ of vector spaces. By adjunction,
$\Ext^i(E,\cO_x)=\rmH^{-i}(V_x^\bullet)^\vee$. Hence on any affine
\'etale chart splitting the gerbe, the corresponding untwisted
complex has derived fibres concentrated in degrees $-1,0$.
By \cite[Proposition~5.4]{BM1999} with $s=1$, it is represented
locally by a two-term complex of vector bundles in those degrees.
In particular, $\bH^{-1}(E)$ is torsion free.

Thus each stable object of $\frA$, including the $\cO_x$, lies in
$\rmD^{[-1,0]}$ and has torsion-free $\bH^{-1}$. Both properties
are preserved under extensions, so they hold for all of $\frA$.
By boundedness, $\frA\subset\rmD^{[-1,0]}$ gives
\[
  \rmD^{\le-1}\subseteq\rmD_{\frA}^{\le0}\subseteq\rmD^{\le0}.
\]
Applying \cite[Lemma~1.1.2]{polishchuk-constant-families} to
$\Coh(\scX,1)$ and $\frA[-1]$ gives
\[
  \frA=\langle\frF[1],\frT\rangle,\qquad
  \frT=\Coh(\scX,1)\cap\frA,\qquad
  \frF=\Coh(\scX,1)\cap\frA[-1].
\]
Here $(\frT,\frF)$ is a torsion pair in $\Coh(\scX,1)$. Since every
sheaf in $\frF$ is torsion free, $\frT$ contains all torsion sheaves.

\emph{Ampleness.}
Since $\Im Z_\rho$ vanishes on the point class, \cref{prop:Knum}
and nondegeneracy of the intersection pairing give unique
$\omega\in\rmN^1(X)_\bR$ and $\kappa\in\bR$ such that
\[
                \Im Z_\rho=\omega\cdot\ch_1-\kappa\rk.
\]
To see that $\omega$ is ample we follow
\cite[proof of Theorem~5.5, Step~1]{Dell25}. Fix an ample class
$H$. By \cref{thm:deformation}, the charges
$Z_t=Z_\rho-itH\cdot\ch_1$ lift to a path through $\rho$ for small
$t$. The $\cO_x$ all have mass one at $\rho$, so by
\cref{lemma:uniform-factors}\ref{item:uniform-factors} they remain
stable on a common interval. Their phases remain one since their
charges are constant. By the first part of the proof, all torsion
sheaves still belong to the heart.

Fix $t>0$ in this interval and a locally free sheaf $\cU$ of weight
one and rank $r>0$. For every integral curve $C\subset X$, the
sheaf $\cU\otimes\pi^*\cO_C$ has rank zero and first Chern
character $r[C]$. Hence
\[
   0\le\Im Z_t(\cU\otimes\pi^*\cO_C)=r(\omega-tH)\cdot C.
\]
It follows that $\omega-tH$ is nef, so $\omega$ is ample by
\cite[Corollary~1.4.10]{Lazarsfeld2004I}. Choose $B$ with
$\omega\cdot B=\kappa$. Then $\Im Z_\rho=\omega\cdot\ch_1^B$.

\emph{Identification of the tilt.}
For every nonzero torsion-free $T\in\frT$ we have
$\mu_{\omega,B}(T)\ge0$. Suppose equality holds. Then $T$ has
phase one. Following the proof of \cite[Lemma~6.20]{MS2017},
choose a surjection $T\to\cO_x$ at a point where $T$ is locally
free. As $\cO_x$ is simple in $\cP_\rho(1)$, this map is an
epimorphism in the slice and hence in $\frA$. Taking cohomology
shows that its kernel in $\frA$ is the sheaf kernel, which therefore
belongs to $\frT$. Repeating the construction gives torsion-free
sheaves $T_k\in\frT$ of the same positive rank with
$Z_\rho(T_k)=Z_\rho(T)+k$. This is positive real for $k\gg0$,
a contradiction.

Since $\frT$ is closed under quotients, this proves
$\frT\subseteq\frT_{\omega,B}$. Similarly, every nonzero subsheaf
$F'$ of a sheaf in $\frF$ belongs to $\frF$, so $F'[1]\in\frA$
and $\mu_{\omega,B}(F')\le0$. Thus $\frF\subseteq\frF_{\omega,B}$.
Both inclusions are equalities since the two classes of a torsion
pair are mutual orthogonals. Finally, $\Im Z_\rho$ determines
$\omega$ and $\omega\cdot B$, hence also the tilted heart.
\end{proof}

\begin{cor}\label{cor:real-numerical-components}
The family $\sigma_{\omega,B}$ is continuous on
$\operatorname{Amp}(X)_\bR\times\rmN^1(X)_\bR$. We denote the
connected component of $\Stab(\scX,1)$ containing it by
$\Sigma_{\mathrm{geo}}$.
\end{cor}
\begin{proof}
By \cref{thm:deformation}, the charges \eqref{centralcharge} lift
continuously near any $(\omega,B)$, starting at $\sigma_{\omega,B}$.
As above, \cref{lemma:uniform-factors}\ref{item:uniform-factors}
ensures that the $\cO_x$ remain stable of phase one throughout a
common neighbourhood. By \cref{lemma:geometric-criterion} the lifted
hearts are the prescribed tilts, so the lifts agree with our family.
The parameter space is connected.
\end{proof}

\subsection{Comparison with Li's construction}\label{sub:comparison-Li}

We now identify the orbit of Li's stability condition under
$\widetilde{\GL}^+(2,\bR)$. For the untwisted case, see
\cite[Lemma~3.2 and the preceding display]{ChengFeyzbakhsh2026}.

Fix a closed immersion $\iota\colon X\hookrightarrow\bP^m$ with
normal bundle $N=N_{X/\bP^m}$ and put
\[
  h=c_1(\cO_{\bP^m}(1)),\qquad H=\iota^*h.
\]
Choose a locally free sheaf $\cU$ of weight one and rank $r>0$ on
$\scX$. Denote by $\Phi_\cU$ the Morita equivalence of
\cref{sub:preBr} with left $\mathcal A_\cU$-modules and also its
extension to bounded derived categories. Recall that
$[\mathcal A_\cU]=-\alpha$. Write $\tau_\cU$ for the stability
condition of \cref{sub:li-ampleness} obtained from this equivalence.

Recall how the choices in Li's construction enter the central
charge. Take an integer $M$ sufficiently large for
\cite[Proposition~3.2 and~(3.5)]{Li2026twisted} with
$\varepsilon=1/100$ and the underlying vector bundle of
$\mathcal A_\cU$. Put $a_M=M^2/2$ and $\omega=a_MH$. The untwisted
stability condition induced by $\iota$ at the parameter values
$(a,b)=(a_M,0)$ of \cite[Theorem~6.2, (5.5) and (6.1)]{LLLMPStZ26}
has central charge
\[
  Z_M(F)=-\int_{\bP^m}e^{-ia_Mh}\ch_{\bP^m}(\iota_*F),\qquad F\in\rmD^b(X).
\]
For $E\in\rmD^b(\scX,1)$, forgetting the module structure on
$\Phi_\cU(E)$ gives
$F_E=\pi_*(\cU^\vee\otimes E)$. The charge of $\tau_\cU$ is then
$W_\cU(E)=Z_M(F_E)$
\cite[(3.1) and \S4.2.1, before Lemma~4.2]{Li2026twisted}.

To express this charge on $X$, set
\[
  B=\frac{c_1(N)}2+\frac{\ch_1(\cU)}r,\qquad
  \kappa=\int_X\left(\frac{\ch_{X,2}(N)}{12}
       -\frac{\ch_1(\cU)^2-2r\ch_2(\cU)}{2r^2}\right).
\]

\begin{prop}\label{prop:comparison-Li}
For $M\gg0$, put $s=(1-2\kappa/\omega^2)^{1/2}$. The stability
condition $\tau_\cU$ has heart $\Coh^{\omega,B}(\scX,1)$ and
central charge
\[
  W_\cU=r\left((\tfrac12\omega^2-\kappa)\rk
               -\ch_2^B+i\,\omega\cdot\ch_1^B\right).
\]
Moreover, $\tau_\cU$ belongs to the $\widetilde{\GL}^+(2,\bR)$-orbit
of $\sigma_{s\omega,B}$. In particular, its connected component is
$\Sigma_{\mathrm{geo}}$, independently of the choices of
$\iota$, $M$ and $\cU$.
\end{prop}

\begin{proof}
Since $\cU^\vee\otimes E\simeq\pi^*F_E$, we have
$\ch_X(F_E)=\ch(\cU^\vee)\ch(E)$ by \cref{sub:normalized-ch}.
Grothendieck--Riemann--Roch for $\iota$
\cite[Theorem~15.2]{Fulton1998} and the projection formula give
\[
 W_\cU(E)=-\int_X e^{-i\omega}\Td(N)^{-1}\ch(\cU^\vee)\ch(E).
\]
Expanding through codimension two on $X$, we obtain
\[
 \begin{aligned}
 \Td(N)^{-1}&=e^{-c_1(N)/2}\left(1+\frac{\ch_{X,2}(N)}{12}\right),\\
 \ch(\cU^\vee)&=r e^{-\ch_1(\cU)/r}
 \left(1-\frac{\ch_1(\cU)^2-2r\ch_2(\cU)}{2r^2}\right).
 \end{aligned}
\]
The exponential factors give $e^{-B}$ and the terms of codimension
two contribute $-r\kappa\rk(E)$, proving the formula for $W_\cU$.

For every closed point $x$, $\Phi_\cU(\cO_x)$ is the simple left
$\mathcal A_\cU$-module supported at $x$, with underlying sheaf
$k(x)^{\oplus r}$. By \cite[(5.3) and Proposition~5.2]{Li2026twisted},
$\cO_x$ is $\tau_\cU$-stable of phase one with charge $-r$.
Dividing $W_\cU$ by $r$ leaves the heart unchanged and gives
imaginary part $\omega\cdot\ch_1^B$. Thus the heart is
$\Coh^{\omega,B}(\scX,1)$ by \cref{lemma:geometric-criterion}.

Since $\kappa$ is independent of $M$ and $\omega^2=M^4H^2/4$,
we have $s>0$ for $M\gg0$, and \eqref{centralcharge} gives
\[
   W_\cU=\operatorname{diag}(r,r/s)\circ Z^\sharp_{s\omega,B}.
\]
The lift $g$ of $\operatorname{diag}(r,r/s)$ fixing phase one
preserves the heart and acts on charges by the inverse matrix
(\cref{sub:slicings}). Since $\Coh^{s\omega,B}(\scX,1)=
\Coh^{\omega,B}(\scX,1)$, it follows that
$\tau_\cU\cdot g=\sigma_{s\omega,B}$. The last assertion follows
from \cref{cor:real-numerical-components} and the continuous action
of the connected group $\widetilde{\GL}^+(2,\bR)$
\cite[Lemma~8.2]{bridgeland2007stability}.
\end{proof}

\begin{cor}\label{cor:moduli-real}\label{lemma:generic-component-moduli}
For every $\sigma\in\Sigma_{\mathrm{geo}}$, $0\ne v\in\Kn(\scX,1)$
and $\phi\in\bR$, the stack $\cM_\sigma(v,\phi)$ of semistable
objects of class $v$ and phase $\phi$ is open in $\rmD^{\pug}_\scX$
and of finite type. Its good moduli space $M_\sigma(v,\phi)$ is a
projective scheme, and the Bayer--Macr\`i class $\ell_\sigma(v)$ is
ample whenever the stack is nonempty.
\end{cor}
\begin{proof}
By \cref{prop:comparison-Li}, $\Sigma_{\mathrm{geo}}=\Sigma_{\tau_\cU}$.
The result follows from \cref{prop:fixed-phase,cor:li-chambers}.
\end{proof}

\section{The vertical wall and Uhlenbeck equivalence}\label{sec:vertical-wall}

In \cite[Proposition~2.2(iii) and Theorem~7.1]{taj} the second
author identified the closed points of the Uhlenbeck compactification
with the polystable objects on the vertical wall. We extend this
description to twisted sheaves and real ample classes. For a rational
polarization we also exhibit an ample determinant line bundle and
compute its numerical class in terms of the Bayer--Macr\`i class.

\subsection{Semistable objects on the vertical wall}
\label{sub:vertical-setup}\label{moduli}

We keep the notation of \cref{sec:geometric-surfaces}. Fix a real
ample class $H$ on $X$ and a class $v\in\Kn(\scX,1)$ of positive
rank. Consider the family $\sigma_{aH,B}$ with $a>0$ and
$B\in\rmN^1(X)_\bR$. By \cref{sub:normalized-ch} and
\eqref{centralcharge}, the twisted skyscraper sheaves have charge
$Z^\sharp_{aH,B}(\cO_x)=-1$. Thus the \emph{vertical wall}, i.e.,
the numerical wall $W(v,[\cO_x])=W(-v,[\cO_x])$ of
\cref{sub:abstract-walls}, is given in this family by
\begin{equation}\label{eq:vertical-condition}
  H\cdot\ch_1^B(v)=0.
\end{equation}
For instance, we can take $B=\ch_1(v)/\rk(v)$.

Fix $B$ satisfying \eqref{eq:vertical-condition}. By
\cref{lemma:large-volume-shape}, every object
of $\Coh^{H,B}(\scX,1)$ with real central charge has nonpositive
rank. To study objects of class $v$ we therefore shift by $[-1]$,
as in \cite[Proposition~2.2]{taj}, and put
\[
  \frA\coloneqq\Coh^{H,B}(\scX,1)[-1],\qquad
  Z_a\coloneqq-Z^\sharp_{aH,B},\qquad
  \sigma^{\mathrm v}_a\coloneqq(\frA,Z_a).
\]
The slice of phase one is now $\cP_{\sigma_{aH,B}}(1)[-1]$, and
\begin{equation}\label{eq:vertical-imaginary}
  \Im Z_a(y)=-a\,H\cdot\ch_1^B(y)\qquad(y\in\Kn(\scX,1)).
\end{equation}
Notice that for fixed $H$ the heart $\frA$ depends only on
$H\cdot B=H\cdot\ch_1(v)/\rk(v)$.

For the stable factors on K3 surfaces, see Lo
\cite[proof of Lemma~2.1, (2.1)--(2.3)]{Lo12}. When the rank and
degree are coprime, Lo and Qin give a related description of
$S$-equivalence for polynomial stability \cite[Lemma~5.3(ii)]{LQ14}.

\begin{prop}\label{prop:vertical-classification}
  For every $a>0$ the following hold.
  \begin{enumerate}
    \item\label{item:vc-phase-one}
    An object $E\in\frA$ satisfies $\Im Z_a(E)=0$ if and only if
    it fits into a triangle
    \begin{equation}\label{eq:triangle}
      F\longrightarrow E\longrightarrow T[-1]\longrightarrow F[1],
    \end{equation}
    where $F$ is zero or a torsion-free $\mu_H$-semistable sheaf
    with $H\cdot\ch_1^B(F)=0$, and $T$ is a twisted sheaf supported
    in dimension at most zero. Here $F=\bH^0(E)$ and $T=\bH^1(E)$.
    Every such nonzero $E$ is $\sigma^{\mathrm v}_a$-semistable of phase one.

    \item\label{item:vc-stable}
    The $\sigma^{\mathrm v}_a$-stable objects of phase one are
    precisely the $\mu_H$-stable locally free sheaves $F$ with
    $H\cdot\ch_1^B(F)=0$ and the shifted twisted skyscraper sheaves
    $\cO_x[-1]$ for closed points $x\in X$.

    \item\label{item:vc-polystable}
    Every object $E\in\frA$ of class $v$ is
    $\sigma^{\mathrm v}_a$-semistable of phase one. It is polystable
    if and only if
    \[
      E\simeq\bigoplus_i F_i\oplus\bigoplus_j\cO_{x_j}^{\oplus n_j}[-1],
    \]
    where the $F_i$ are the stable bundles of \ref{item:vc-stable},
    the $x_j$ are distinct closed points of $X$ and $n_j>0$.
  \end{enumerate}
  In particular, the phase-one slice and its stable and polystable
  objects are independent of $a$ and of the choice of $B$ satisfying
  \eqref{eq:vertical-condition}.
\end{prop}

\begin{proof}
  Applying \cref{lemma:large-volume-shape} to $E[1]$ gives the
  equivalence in \ref{item:vc-phase-one}. Since $\Im Z_a$ is
  nonnegative on $\frA$, its vanishing on $E$ implies its vanishing
  on every subobject and quotient of $E$, proving semistability.

  To prove \ref{item:vc-stable}, we follow
  \cite[Lemmas~2.3--2.6]{taj}. Since \eqref{eq:triangle} is exact
  in the slice of phase one, a simple object is either $T[-1]$ or
  $F$. Filtering $T$ by powers of the ideal of its reduced support
  and applying \cref{sub:preBr}, we obtain a filtration with factors
  $\cO_x$. Thus the simple objects of rank zero are precisely the
  $\cO_x[-1]$ by \cref{lemma:skyscrapers-stable}.

  Suppose now that $E=F$. The double dual $F^{\vee\vee}$ is locally
  free and $F^{\vee\vee}/F$ is zero-dimensional, as one sees on an
  \'etale chart splitting the gerbe
  \cite[Tags~0AY2(2), 0AY4 and~0B3N]{stacks-project}.
  Intersecting a subsheaf of $F^{\vee\vee}$ with $F$ changes neither
  its rank nor its first Chern class. Thus $F^{\vee\vee}$ is
  $\mu_H$-semistable of the same slope, and is $\mu_H$-stable if
  $F$ is. In the slice of phase one we have an exact sequence
  \[
    0\longrightarrow(F^{\vee\vee}/F)[-1]\longrightarrow F
      \longrightarrow F^{\vee\vee}\longrightarrow0.
  \]
  Hence a simple $F$ is locally free. If $F$ were strictly
  $\mu_H$-semistable, a subsheaf of smaller positive rank and the
  same slope would retain its slope upon saturation, since saturation
  can only increase the degree (see the proof of
  \cref{lemma:large-volume-shape}). The saturated subsheaf and its
  quotient would both be torsion free and semistable of this slope,
  contradicting simplicity.

  Conversely, let $F$ be locally free and slope-stable of the
  prescribed slope. An exact sequence $0\to A\to F\to D\to0$ in
  the slice gives $\bH^1(D)=0$ and
  \[
    0\longrightarrow\bH^0(A)\longrightarrow F\longrightarrow
    \bH^0(D)\longrightarrow\bH^1(A)\longrightarrow0.
  \]
  By \ref{item:vc-phase-one} and slope stability, $\bH^0(A)$ has
  full rank or is zero. In the first case $D=\bH^0(D)$ is torsion
  free of rank zero, so $D=0$. In the second, $A=T[-1]$ for a
  zero-dimensional sheaf $T$. By Serre duality
  \cite[Example~4.23]{HP24},
  \[
    \Hom(A,F)=\Ext^1(T,F)
      \simeq\Ext^1(F,T\otimes\pi^*\omega_X)^\vee=0,
  \]
  since $F$ is locally free and $F^\vee\otimes T\otimes\pi^*\omega_X$
  descends to a zero-dimensional sheaf on $X$. Thus $A=0$.
  This proves \ref{item:vc-stable}, and \ref{item:vc-polystable}
  follows since $\Im Z_a(v)=0$.
  The last assertion follows since both $\frA$ and the equation
  $H\cdot\ch_1^B=0$ defining the slice depend only on $H$ and $H\cdot B$.
\end{proof}

Since the shift is a rotation, $\sigma^{\mathrm v}_a$ belongs to
$\Sigma_{\mathrm{geo}}$. Thus by \cref{cor:moduli-real} the open
substack $\mathfrak M(v)\coloneqq\cM_{\sigma^{\mathrm v}_a}(v,1)$
of $\rmD^{\pug}_\scX$ admits a good moduli space morphism
\[
  \pi_v\colon\mathfrak M(v)\longrightarrow M(v)
\]
with $M(v)$ projective. For fixed $H$ this open substack is
independent of $a$ and $B$ on the wall, since its complex points
determine it (see the discussion following \cref{prop:fixed-phase}).
We write $\mathfrak M_H(v)$ when we wish to indicate the polarization.
By \cref{lm:closed-and-lifts}, the closed points of $M(v)$
correspond to the polystable objects of
\cref{prop:vertical-classification}\ref{item:vc-polystable}
up to isomorphism, or equivalently to $S$-equivalence classes in
$\mathfrak M(v)$. We denote the universal object on
$\mathfrak M(v)\times\scX$ by $\cE$.

\subsection{Rational approximation and the determinant line bundle}

Although the Bayer--Macr\`i class may vary with $H$, we can
approximate $H$ by rational polarizations without changing the
stack or the stable factors of its objects.

\begin{lm}[Rational approximation on the vertical wall]\label{lemma:vertical-approximation}
There are rational ample classes $H'$ arbitrarily close to $H$ such
that $\mathfrak M_{H'}(v)=\mathfrak M_H(v)$ as open substacks.
Every Jordan--H\"older filtration of an object of this stack in the
phase-one slice for $H$ remains a Jordan--H\"older filtration for $H'$.
\end{lm}

\begin{proof}
By \cref{prop:vertical-classification} we may take
$B=q\coloneqq\ch_1(v)/\rk(v)$ and choose $a$ large enough that
\[
  Z_a(v)=\ch_2^q(v)-\tfrac12 a^2H^2\rk(v)<0.
\]
Let $\Gamma$ be the set of classes of stable factors of objects
of $\mathfrak M_H(v)$. Since their masses are bounded by $|Z_a(v)|$,
the support property implies that $\Gamma$ is finite. By
\eqref{eq:vertical-imaginary}, $H$ belongs to the rational subspace
\[
  \{D\in\rmN^1(X)_\bR\mid D\cdot\ch_1^q(x)=0
                       \text{ for all }x\in\Gamma\}.
\]
Choose a rational ample class $H'$ in this subspace sufficiently
close to $H$. Keeping $a$ and $q$ fixed, we vary $H$ in the
subspace and rescale the charge by a positive scalar so that $v$
has charge $-1$. This leaves the slicing unchanged. The stability
condition varies continuously by \cref{cor:real-numerical-components}
and the charge remains real on $\Gamma$. By
\cref{lemma:uniform-specialization} and its proof, the objects
of class $v$ in the two slices of phase one coincide and all the
original stable factors remain stable of phase one. Thus the two
open substacks agree and the original Jordan--H\"older filtrations
remain Jordan--H\"older filtrations.
\end{proof}

For the rest of this subsection let $H$ be rational. Replacing
$(H,a)$ by $(mH,a/m)$ for $m\gg0$ sufficiently divisible leaves
the stability condition unchanged, so we may take $H$ to be the
class of a very ample divisor, also denoted by $H$.

Choose a bundle $W_0$ of weight $-1$ and rank $r_0>0$ on $\scX$,
for instance $\cU^\vee$ as in \cref{sub:preBr}. We use the same
notation for its class in $\rmK(\scX,-1)$. For $C\in|H|$ put
\[
  h\coloneqq\pi^*[\cO_C]
    =\pi^*\bigl([\cO_X]-[\cO_X(-H)]\bigr)\in\rmK(\scX,0).
\]
Following \cite[Proposition/Definition~5.5]{taj}, we define
\begin{equation}\label{eq:bm-class}
  w\coloneqq-\chi(v\cdot W_0\cdot h^2)\,W_0\cdot h
       +\chi(v\cdot W_0\cdot h)\,W_0\cdot h^2
       \in\rmK(\scX,-1).
\end{equation}
By construction $\chi(v\cdot w)=0$. For descent we need the same
vanishing for the stable factors of each object of class $v$.

\begin{prop}[The determinant on the vertical wall]\label{prop:bm-class}\label{thm:vertical-projective}
The determinant line bundle $\lambda_\cE(w)$ descends to an ample
line bundle $L_w$ on $M(v)$. If $\mathfrak M(v)$ is nonempty, then
\[
 [L_w]=\frac{r_0^2H^2\rk(v)}{a}\bigl(-Z_a(v)\bigr)
       \ell_{\sigma^{\mathrm v}_a}(v).
\]
In particular,
\[
 M(v)\simeq\operatorname{Proj}\bigoplus_{k\ge0}
 \rmH^0(\mathfrak M(v),\lambda_\cE(w)^{\otimes k}).
\]
\end{prop}
\begin{proof}
For $y\in\Kn(\scX,1)$ and $x\in\rmK(\scX,-1)$, the mixed pairing
\eqref{eq:mixed-pairing} takes the form
\[
  \chi(y\cdot x)=\int_X\ch^B(y)\ch^{-B}(x)\Td_X,
  \qquad \ch^{-B}(x)=e^B\ch(x).
\]
Since $\ch(h)=H-\tfrac12H^2$ and $\ch(h^2)=H^2$, we obtain
\[
 \begin{aligned}
   \chi(y\cdot W_0\cdot h^2)&=r_0H^2\rk(y),\\
   \chi(y\cdot W_0\cdot h)&=r_0 H\cdot\ch_1^B(y)+c\,\rk(y),
 \end{aligned}
\]
where $c=H\cdot\ch_1^{-B}(W_0)-\tfrac12r_0H\cdot(H+K_X)$.
The terms involving $c$ cancel in \eqref{eq:bm-class}.
Using \eqref{eq:vertical-condition} and \eqref{eq:vertical-imaginary}
we conclude that
\begin{equation}\label{eq:chiyw}
  \chi(y\cdot w)=-r_0^2 H^2\rk(v)\,H\cdot\ch_1^B(y)
           =\frac{r_0^2H^2\rk(v)}a\,\Im Z_a(y).
\end{equation}
This vanishes for every stable object of phase one. Hence
$\lambda_\cE(w)$ descends to a line bundle $L_w$ on $M(v)$
by \cref{cor:descent}.

Suppose $\mathfrak M(v)$ is nonempty, so $Z_a(v)<0$.
By \cref{lemma:donaldson-degree,prop:general-bm}, $[L_w]=D(\xi_w)$
for the linear form
\[
  \xi_w(y)=\chi(y\cdot w)
   =\frac{r_0^2H^2\rk(v)}{a}\bigl(-Z_a(v)\bigr)
          d_{\sigma^{\mathrm v}_a}(v)(y),
\]
where the second equality follows from \eqref{eq:chiyw}.
Thus $[L_w]$ is the asserted positive multiple of
$\ell_{\sigma^{\mathrm v}_a}(v)$, which is ample by
\cref{cor:moduli-real}. Finally, \cref{cor:descent} identifies
the section ring on the stack with that of $L_w$, so the assertion
about $\operatorname{Proj}$ follows from
\cite[Tag~0C6J]{stacks-project}.
\end{proof}

\subsection{Closed points and Uhlenbeck equivalence}

Let $H$ again be an arbitrary real ample class and denote by
$\mathfrak M^\mu(v)\subset\mathfrak M(v)$ the substack of
torsion-free $\mu_H$-semistable twisted sheaves. By
\cref{prop:vertical-classification}\ref{item:vc-phase-one}, this
is the locus of points $t$ where the derived fibre $\cE_t$ satisfies
$\bH^1(\cE_t)=0$. To see that it is open, pull
$\cE$ back to a finite type atlas. Since the derived fibres have
cohomology only in degrees zero and one, the complex has no
cohomology above degree one by \cite[Tag~0DJH]{stacks-project}
on affine charts. Hence $\bH^1$ commutes with restriction to fibres
and the image of its support is closed by properness.

For a zero-dimensional twisted sheaf $T$ and a closed point $x\in X$,
write $l_x(T)$ for the multiplicity of $\cO_x$ in a composition
series of $T$. Given $F\in\mathfrak M^\mu(v)(\bC)$, let
$\mathrm{gr}(F)$ be the direct sum of the successive quotients
of a saturated $\mu_H$-Jordan--H\"older filtration of $F$. Such
filtrations exist even for real $H$, by induction on the rank and
the saturation argument in the proof of
\cref{prop:vertical-classification}. We associate to $F$ the
bundle and effective zero-cycle
\[
  P(F)\coloneqq\mathrm{gr}(F)^{\vee\vee},\qquad
  z(F)\coloneqq\sum_{x\in X}l_x\bigl(P(F)/\mathrm{gr}(F)\bigr)[x].
\]
We say that $F_1,F_2\in\mathfrak M^\mu(v)(\bC)$ are
\emph{Uhlenbeck equivalent}, or
\emph{U-equivalent}, if $P(F_1)\simeq P(F_2)$ and $z(F_1)=z(F_2)$.
The proof of \cref{prop:uhlenbeck-points} below shows that these
invariants are independent of the filtration.

For comparison, suppose $H$ is very ample and the twisting is
trivial. In rank two with trivial determinant and $c_2>0$, Jun Li
gave the Uhlenbeck compactification a reduced projective scheme
structure \cite[Theorem~0.1]{Li1993}. In arbitrary positive rank,
take $n=1$ and $W_0=\cO_X$ in \eqref{eq:bm-class}. The
Uhlenbeck compactification is then
\[
 M^{\operatorname{Uhl}}(v)\coloneqq\operatorname{Proj}\bigoplus_{k\ge0}
 \rmH^0\bigl(\mathfrak M^\mu(v),\lambda_\cE(w)^{\otimes k}\bigr),
\]
and its closed points parametrize U-equivalence classes
\cite[discussion preceding Theorem~7.1]{taj}. By
\cite[Theorem~7.1 and its proof]{taj}, restriction of sections
to $\mathfrak M^\mu(v)$ induces a morphism
$M^{\operatorname{Uhl}}(v)\to M(v)$ bijective on points.

For twisted sheaves and real ample $H$ we have the following
description of the closed points.

\begin{prop}\label{prop:uhlenbeck-points}
The restriction of $\pi_v$ to $\mathfrak M^\mu(v)$ is surjective
on $\bC$-points. Two sheaves $F_1,F_2\in\mathfrak M^\mu(v)(\bC)$
have the same image if and only if they are U-equivalent.
\end{prop}

\begin{proof}
We adapt the proof of \cite[Theorem~7.1]{taj}. Let
$F\in\mathfrak M^\mu(v)(\bC)$. Its slope filtration is a filtration
in the slice of phase one. By the proof of
\cref{prop:vertical-classification}, each slope-stable factor $G$
has stable double dual, and $G\to G^{\vee\vee}$ is an epimorphism
in this slice with kernel $(G^{\vee\vee}/G)[-1]$. Refining by
composition series of the zero-dimensional quotients, we obtain
the polystable representative
\[
  P(F)\oplus\bigoplus_x\cO_x^{\oplus m_x}[-1],
  \qquad z(F)=\sum_x m_x[x].
\]
Uniqueness of the Jordan--H\"older factors in the slice proves
that $P(F)$ and $z(F)$ are independent of the slope filtration.
By \cref{lm:closed-and-lifts}, two sheaves therefore have the
same image under $\pi_v$ precisely when they are U-equivalent.

Conversely, let $P\oplus\bigoplus_j\cO_{x_j}^{\oplus n_j}[-1]$
be a polystable object of class $v$ as in
\cref{prop:vertical-classification}\ref{item:vc-polystable}.
Since $n_j$ may exceed $\rk(P)$, we take a quotient of $P$ on a
thickening of each $x_j$. Choose regular parameters $u,t$ at $x_j$
and let $Z_j$ be defined by $(u,t^{n_j})$. As $\Br(Z_j)=0$ by
\cite[Lemma~3.1.1.1]{Lie2007}, there is a line bundle
$L_j$ of weight one on $\scX\times_X Z_j$
\cite[Lemma~2.7]{HP24}.

Write $i_j\colon\scX\times_X Z_j\hookrightarrow\scX$ for the
inclusion. The sheaf $i_j^*P\otimes L_j^\vee$ descends to a free
module of positive rank on $Z_j$. Projecting onto one summand
gives a surjection $P\twoheadrightarrow i_{j*}L_j$. The filtration
by powers of $t$ has $n_j$ factors isomorphic to $\cO_{x_j}$.
Since the supports are disjoint, these maps give a surjection
\[
  P\twoheadrightarrow Q\coloneqq\bigoplus_j i_{j*}L_j.
\]
Its kernel $K$ has class $v$ and is $\mu_H$-semistable, since
$K\subset P$ has the same rank and first Chern class as $P$.
The exact sequence $0\to Q[-1]\to K\to P\to0$ in the phase-one
slice now gives the prescribed polystable representative.
\end{proof}

\section{Vertical-wall realizations on Fourier--Mukai partners}\label{sec:isotropic}

Let $\sigma=(Z,\cP)$ be a numerical stability condition on
$\rmD^b(X,\alpha)$. Suppose a surface $Y$ parametrizes
$\sigma$-stable objects of class $w_0$ and the universal family
induces a Fourier--Mukai equivalence from a twist of $Y$ to
$(X,\alpha)$. Its inverse takes $w_0$ to the class of a twisted
skyscraper sheaf. Thus, after normalizing the charge of the point
sheaves on $Y$ to be $-1$, the transform of a class $v\in\Kn(X,\alpha)$
has real charge precisely when $Z(v)$ and $Z(w_0)$ are collinear.
If the transform has nonzero rank, we can then apply the results
of \cref{sec:vertical-wall}.

We first make this observation precise for arbitrary smooth
projective surfaces. For minimal surfaces of Kodaira dimension
zero we will see how to achieve collinearity by moving along
the wall without changing the moduli stack.

\subsection{Recognizing a vertical wall}\label{sub:transfer}

We use the notation of \cref{sub:fixed-phase-general}. Let
$\mathscr Y\to Y$ be a $\bmu_{n'}$-gerbe of Brauer class $\beta$
over a smooth projective surface, and let
\[
  \Phi\colon\rmD^b(\scX,1)\xrightarrow{\sim}\rmD^b(\mathscr Y,1)
\]
be a Fourier--Mukai equivalence. Write $p_X,p_Y$ for the projections
of $X\times Y$ and $p_{\scX},p_{\mathscr Y}$ for those of
$\scX\times\mathscr Y$. With the source as first factor, the kernel
has weights $(-1,1)$ on $\scX\times\mathscr Y$, i.e., twist
$p_Y^*\beta-p_X^*\alpha$. For a scheme $T$ we denote by $\Phi_T$
the relative transform with kernel pulled back to
$T\times\scX\times\mathscr Y$.

We write $\Phi_*$ for the induced isomorphism of numerical
Grothendieck groups and for the transport of stability conditions.
Thus for $\sigma=(Z,\cP)$ we have
\[
  Z_{\Phi_*\sigma}=Z\circ\Phi_*^{-1},\qquad
  \cP_{\Phi_*\sigma}(\phi)=\Phi\bigl(\cP(\phi)\bigr).
\]

Suppose now that $Y$ is a moduli space of stable objects on
$(X,\alpha)$. Let $\mathfrak G\to Y$ be the corresponding
$\bG_m$-gerbe, banded by scalar automorphisms, and $[\mathfrak G]$
its class in $\rmH^2_{\text{\'et}}(Y,\bG_m)$.
The universal family on $\mathfrak G\times\scX$
has weights $(1,1)$, so its transform takes objects of weight $-1$
on $\mathfrak G$ to objects of weight one on $\scX$. Thus for the
transform from $Y$ to $X$ we take
\[
  \beta=-[\mathfrak G],\qquad
  \rmD^b(Y,\beta)\simeq\rmD^b(\mathfrak G,-1)
\]
by \cite[Corollary~5.8]{BerghSchnurer2021}. For the same convention
on abelian surfaces, see \cite[proof of Theorem~3.5.3, p.~1203]{LiZou2026}.

\begin{lm}\label{lemma:fm-moduli}
  Let $\sigma$ be a numerical stability condition on $\rmD^b(\scX,1)$,
  $0\ne v\in\Kn(\scX,1)$ and $\phi\in\bR$. If either of the loci
  \[
    \cM_\sigma(v,\phi),\qquad
    \cM_{\Phi_*\sigma}(\Phi_*v,\phi)
  \]
  is open, so is the other, and $\Phi$ induces an isomorphism
  between them. For $g=(M,f)\in\widetilde{\GL}^+(2,\bR)$ we have
  $\cM_{\sigma\cdot g}(v,f^{-1}(\phi))=\cM_\sigma(v,\phi)$.

  These identifications induce isomorphisms of good moduli spaces
  whenever they exist. For nonempty stacks with proper good moduli
  spaces as in \cref{sub:fixed-phase-general}, $\Phi$ preserves
  the Bayer--Macr\`i class and $g$ multiplies it by a positive scalar.
\end{lm}

\begin{proof}
The perfect kernels of $\Phi$ and its inverse convolve to the
identity kernels by \cite[Theorem~1.1]{CanonacoStellari2007}.
These identities persist after base change to any scheme $T$.
Indeed, after descent in weight zero on the middle factor, the
projection in the convolution is representable, smooth and proper.
As in \cref{sub:BS-embedding}, this projection is concentrated
and flat, so its pushforward commutes with arbitrary base change
in $T$ \cite[Lemma~2.5(3) and Corollary~4.13]{HallRydh2017}.
It preserves perfect complexes, as one checks on \'etale charts
of the outer gerbes \cite[Tag~0B91(1)]{stacks-project}.

By \cref{sub:BS-embedding}, perfection here is equivalent to
$T$-perfection. The relative transforms are quasi-inverse and
preserve the vanishing of negative self-extensions on geometric
fibres. They therefore identify the ambient stacks of universally
gluable complexes and, on complex points, the two semistable loci.
Now apply the discussion following \cref{prop:fixed-phase}.
The assertion for $g$ follows from \cref{sub:slicings}, and the
one for good moduli spaces from their universal property
\cite[Theorem~6.6]{Alper2013Good}.

To compare the divisor classes, let $\cE_C$ be a family in
$\cM_\sigma(v,\phi)$ over a smooth projective connected curve $C$.
Write $q_C$ and $q'_C$ for the projections from the products with
$C$ to $\scX$ and $\mathscr Y$, respectively. Base change and the
projection formula give
\[
  \rmR q'_{C*}\Phi_C(\cE_C)\simeq\Phi(\rmR q_{C*}\cE_C)
\]
by \cite[Lemma~2.5(3) and Corollaries~4.12--4.13]{HallRydh2017}.
Since $Z_{\Phi_*\sigma}\circ\Phi_*=Z_\sigma$, the two classes have
the same degree on $C$ by \cref{prop:general-bm}. This determines
the numerical class by \cref{lm:closed-and-lifts}.

Finally, put $T=M^{-1}$ and $z=Z_\sigma(v)\ne0$. Since
$\Im(\overline z\,u)=\det(z,u)$ for $z,u\in\bC\simeq\bR^2$,
\[
  \Im\!\left(-\frac{Tu}{Tz}\right)
  =\frac{\det(T)|z|^2}{|Tz|^2}\,\Im\!\left(-\frac{u}{z}\right).
\]
Taking $u=Z_\sigma(y)$ gives the desired positive multiple by
\cref{prop:general-bm}, since $Z_{\sigma\cdot g}=T\circ Z_\sigma$.
\end{proof}

The next lemma allows us to recover both the moduli space and its
gerbe from the images of the skyscraper sheaves. As in
\cref{sub:fixed-phase-general}, we often omit the phase from the
notation for the stack and its good moduli space when it is fixed.

\begin{lm}[Point-family criterion]\label{lemma:point-family-criterion}
Let $\Phi\colon\rmD^b(\mathscr Y,1)\xrightarrow{\sim}\rmD^b(\scX,1)$
be a Fourier--Mukai equivalence. For each closed point $y\in Y$,
set $E_y=\Phi(\cO_y)$ and let $w=\Phi_*[\cO_y]$ be their common
numerical class. Suppose the $E_y$ are stable of the same phase
$\phi$ for a numerical stability condition $\tau$ on $\rmD^b(\scX,1)$.
Then every $\tau$-semistable object of class $w$ and phase $\phi$
is isomorphic to $E_y$ for a unique $y$. The stack $\cM_\tau(w,\phi)$
is the $\bG_m$-gerbe of twisted skyscraper sheaves over $Y$, of
class $-\beta$, and $M_\tau(w,\phi)\simeq Y$.
\end{lm}

\begin{proof}
Normalize $(\Phi^{-1})_*\tau$ so that the $\cO_y$ have phase one
and charge $-1$. By \cref{lemma:geometric-criterion}, the heart
and imaginary part agree with those of some $\sigma_{\omega,B}$
on $\mathscr Y$. Hence the slices of phase one agree as well,
since they are cut out in the heart by the vanishing of the
imaginary part. The corresponding stack is open and of finite
type by \cref{cor:moduli-real,lemma:fm-moduli}.

By \cref{lemma:large-volume-shape} the rank-zero objects of this
slice are zero-dimensional sheaves of weight one. Those of class
$(\Phi^{-1})_*w=[\cO_y]$ have length one by
\cref{sub:normalized-ch,prop:Knum}. Their supports determine $y$,
so the first assertion follows upon applying $\Phi$.

To describe families, pull the universal complex back to
$\mathscr Y\times T$ for a smooth atlas $T$ of finite type of the
stack of twisted skyscraper sheaves. The resulting complex
$\mathcal F$ is a sheaf flat over $T$. Indeed, on \'etale charts
at closed points we may split off the positive degrees of a finite
free representative by Nakayama's lemma. Since the derived fibres
are sheaves, exactness in negative degrees and flatness of the
cokernel follow from \cite[Tags~00DV(2) and~00MI]{stacks-project}.

On a splitting chart the corresponding sheaf is locally cyclic
by Nakayama's lemma, hence of the form $\cO/I$ with $I$ its
zeroth Fitting ideal \cite[Tags~00DV(8) and~07ZA(8)]{stacks-project}.
Formation of $I$ commutes with base change
\cite[Tag~07ZA(3)]{stacks-project} and is unaffected by tensoring
with a line bundle. Thus the ideals cut out a closed subscheme
$Z\subset Y\times T$, and $\mathcal F$ is the pushforward of a
weight-one line bundle on $\mathscr Y\times_Y Z$.

The projection $p\colon Z\to T$ is proper and flat with each
closed fibre a reduced point. By upper semicontinuity of fibre
dimension it is quasi-finite, hence finite locally free of degree
one \cite[Tags~0D4I, 02LS and~02KB]{stacks-project}. The unit
$\cO_T\to p_*\cO_Z$ is an isomorphism on closed fibres, hence an
isomorphism. Thus $Z$ is the graph of a unique $f\colon T\to Y$.
Conversely, pushing forward a weight-one line bundle on
$f^*\mathscr Y$ along the graph gives such a family. These
constructions commute with base change and descend from the atlas.

Choose a quasi-compact \'etale cover $U\to Y$ trivializing
$\mathscr Y$. Over $U$ the stack of these line bundles is
$U\times\mathrm B\bG_m$, so $\cM_\tau(w)$ is a $\bG_m$-gerbe over $Y$.
The universal line bundle on $\cM_\tau(w)\times_Y\mathscr Y$ has
weights $(1,1)$. Its classifying map to $\mathrm B\bG_m$ over $Y$
therefore induces $(g,\zeta)\mapsto g\zeta$ on the bands.
The pushout along this character is thus neutral and represents
$[\cM_\tau(w)]+\beta$ \cite[Proposition~3.9, Theorem~3.11(b) and
Corollary~4.11]{BerghSchnurer2021}. Hence $[\cM_\tau(w)]=-\beta$.
Finally, $Y$ is the good moduli space by linear reductivity of
$\bG_m$ and \'etale descent
\cite[Remark~12.2 and Proposition~4.7(ii)]{Alper2013Good}.
\end{proof}

We can now give the promised criterion.

\begin{prop}[Reduction to the vertical wall]\label{prop:transfer}\label{cor:transfer-generic-wall}
Let $\Phi\colon\rmD^b(\scX,1)\xrightarrow{\sim}\rmD^b(\mathscr Y,1)$
be a Fourier--Mukai equivalence. Suppose that the objects
$\Phi^{-1}(\cO_y)$ are stable of the same phase for a numerical
stability condition $\sigma=(Z,\cP)$, and let $w_0$ be their common
class. Fix a phase $\phi$ and a class $v\in\Kn(\scX,1)$ such that
\[
        Z(v)\in\bR Z(w_0),\qquad \rk(\Phi_*v)\ne0.
\]
If $\cM_\sigma(v,\phi)$ is nonempty, then $\Phi$ followed by a
shift identifies it with a vertical-wall moduli stack on
$\mathscr Y$ for a rational polarization and a class of rank
$|\rk(\Phi_*v)|$. The closed points of its good moduli space
therefore correspond to Uhlenbeck equivalence classes as in
\cref{prop:uhlenbeck-points}.
\end{prop}

\begin{proof}
By hypothesis $\Phi_*\sigma$ is geometric. Write
$\Phi_*\sigma=\rho\cdot g$, with $g=(M,f)$ and $\rho$ normalized
as in \cref{lemma:geometric-criterion}. As in the proof of
\cref{lemma:point-family-criterion}, the slice of phase one for
$\rho$ coincides with that for some $\sigma_{\omega,B}$.
Writing $Z(v)=sZ(w_0)$ with $s\in\bR$, we have
\[
  Z_\rho(\Phi_*v)=MZ(v)=sMZ(w_0)=-s.
\]
Since this charge is nonzero, the transformed objects have
integral phase $k=f(\phi)$ for $\rho$. Shifting by $[1-k]$
brings them to phase one and class $-u$, where $u=(-1)^k\Phi_*v$.
Thus $\omega\cdot\ch_1^B(u)=0$, and
\cref{lemma:large-volume-shape} gives $\rk(-u)\le0$, whence
$\rk(u)=|\rk(\Phi_*v)|>0$.

Shifting once more by $[-1]$, we see that $[-k]\circ\Phi$
identifies $\cM_\sigma(v,\phi)$ with $\mathfrak M_\omega(u)$
by \cref{cor:moduli-real,lemma:fm-moduli}. The result now follows
from \cref{lemma:vertical-approximation,prop:uhlenbeck-points}.
\end{proof}

\subsection{Deformation along a wall in Kodaira dimension zero}\label{sub:arbitrary-surface-walls}

Let $S$ be a projective K3, abelian, Enriques or bielliptic surface
and let $\alpha\in\Br(S)$. Put $L=\Kn(S,\alpha)$ and $r=\rho(S)$.
For a lattice $A$ we write $A_F=A\otimes_\bZ F$ for extension of
scalars to a field $F$ of characteristic zero. By
\cref{lemma:euler-pairing,prop:Knum}, the Mukai vector gives an
isomorphism
\[
  L_\bQ\xrightarrow{\sim}\bQ\oplus\rmN^1(S)_\bQ\oplus\bQ,\qquad
  x\longmapsto\ch(x)\sqrt{\Td_S}=(R,D,s),
\]
where the last coordinate is the coefficient of the class
$[\mathrm{pt}]$ of a closed point. Since $K_S$ is numerically
trivial, the pairing $(x,y)=-\chi(x,y)$ takes the form
\[
  \bigl((R,D,s),(R',D',s')\bigr)=D\cdot D'-Rs'-R's.
\]
Write $x^2=(x,x)$ and $x^\perp$ for the orthogonal complement
of $x$ with respect to this pairing, and similarly for a subspace.
Our convention for the signature is to give the positive index
first. We denote the line spanned by $x\ne0$ by $[x]$ in the
corresponding projective space. The \emph{charge vector} of
$Z\colon L\to\bC$ is the unique $\Omega\in L_\bC$ such that
$Z(x)=(\Omega,x)$ for all $x\in L$.

Fix a class $v\in L$ with $v^2>0$. To a $v$-wall $\mathcal W$ we
associate the lattice
\[
 H=\cH_{\mathcal W}\coloneqq
 \{x\in L\mid Z_\sigma(x)\in\bR Z_\sigma(v)
                 \text{ for every }\sigma\in\mathcal W\}.
\]
We call a line \emph{isotropic} if it is spanned by a vector of
square zero. We call $H_\bQ$ and $\mathcal W$ \emph{isotropic} if
$H_\bQ$ contains such a line, and \emph{anisotropic} otherwise.
A point of $\mathcal W$ is \emph{generic on $\mathcal W$} if it
lies on no other actual $v$-wall. Here we count distinct numerical
walls, as several decompositions may define the same wall. The connected components
of the generic locus are the \emph{open wall strata}.

We write $\Stab^\dagger(S,\alpha)$ for the distinguished component
$\Sigma_{\mathrm{geo}}$ of \cref{cor:real-numerical-components}.
We compare our convention with that of Huybrechts, Macr\`i and
Stellari for K3 and abelian surfaces
\cite[Definitions~3.1 and~3.7]{HMS2008}. They consider all
locally finite numerical stability conditions in the sense recalled
in \cref{sub:deformations}. A component has
\emph{maximal dimension} if its central charge map to
$\Hom(L,\bC)$ is a local homeomorphism.
A component $\Sigma$ has maximal dimension if and only if its
elements satisfy the support property. Indeed, for $\sigma\in\Sigma$
maximality amounts to finiteness of the norm
\[
  \|U\|_\sigma=\sup_{0\ne E\ \sigma\text{-semistable}}
                      \frac{|U([E])|}{|Z_\sigma(E)|}
\]
for every $U\in\Hom(L,\bC)$ by \cite[Corollary~1.3, Lemma~6.2
and the definition of $V(\Sigma)$ before
Proposition~6.3]{bridgeland2007stability}. Applying this to each
coordinate form gives the support property, and the converse
is immediate. For abelian surfaces the two conventions thus agree
by uniqueness of the maximal component \cite[Theorem~3.15]{HMS2008}.

For a twisted K3 surface take a large volume stability condition as
in \cite[Remark~3.3(ii), (3.1), Remark~3.5(i) and Proposition~3.6]{HMS2008}.
Its component has maximal dimension
\cite[paragraph following Definition~3.7]{HMS2008} and the twisted
skyscraper sheaves are stable of phase one by the proof of
\cref{lemma:skyscrapers-stable}. Passing to our Mukai coordinates
$\ch(-)\sqrt{\Td_S}$ preserves $-\chi$ and the point class
$(0,0,1)$. Hence the charge vector is still isotropic of rank one.
Writing its middle coordinate as $B+i\omega$ with
$B,\omega\in\rmN^1(S)_\bR$, we obtain the vector
$e^{B+i\omega}=(1,B+i\omega,(B+i\omega)^2/2)$. By
\cref{lemma:geometric-criterion}, $\omega$ is ample. Moreover,
$\omega^2$ is the square of the imaginary part of the charge
vector and can therefore be taken arbitrarily large.

Writing $\sqrt{\Td_S}=1+c[\mathrm{pt}]$ and
$s=\sqrt{1-2c/\omega^2}>0$, we obtain
\[
  (e^{B+i\omega},\ch(-)\sqrt{\Td_S})
  =\operatorname{diag}(1,1/s)\circ Z^\sharp_{s\omega,B}.
\]
Since scaling $\omega$ by $s$ leaves the tilt unchanged, the
hearts agree by \cref{lemma:geometric-criterion}. The lift of
$\operatorname{diag}(1,s)$ along the positive diagonal path from
the identity preserves this heart and acts on charges by its inverse.
Thus the two stability conditions belong to the same component.
The same computation applies to untwisted Enriques surfaces with
$c=1/2$ \cite[Definition~3.1(1)]{NuerYoshiokaMMP},
\cite[\S4, (6) and the construction preceding Theorem~4.1]{Nuer2014Enriques}.

Recall that a \emph{$v$-generic} stability condition lies in a $v$-chamber
(\cref{sub:abstract-walls}).

We turn to the proof of \cref{intro:wall}. Let $\sigma_0$ be a
generic point of an actual $v$-wall $\mathcal W$ in
$\Stab^\dagger(S,\alpha)$. Fix a phase $\phi$ for which
$\cM_{\sigma_0}(v)=\cM_{\sigma_0}(v,\phi)$ is nonempty.
For K3 and abelian surfaces of Picard number one we assume that
$\mathcal W$ is isotropic.

In view of \cref{prop:transfer}, we seek a nearby stability condition
with charge $Z$ and a family of stable objects corresponding to the
skyscraper sheaves on a Fourier--Mukai partner, of common class $w$
satisfying
\[
  w^2=0,\qquad Z(w)\in\bR Z(v),\qquad (v,w)\ne0.
\]
Such a class need not exist at $\sigma_0$. We will show that the
stack of objects of class $v$ is locally constant along the open
wall stratum as we follow the phase of $v$. This allows us to move
along the wall to arrange collinearity. In \cref{sub:null} we
choose $w$ so as to exclude stable factors of negative square.
We construct the families for the individual surfaces in
\cref{sec:generic-kodaira-zero}.

In Picard number one the isotropy hypothesis is necessary for this
realization (\cref{rmk:k3-rank-one-walls}). The Bayer--Macr\`i class
is ample for every nonempty stack under consideration, independently
of this hypothesis, by \cref{cor:moduli-real}.

Let us first normalize the central charge of $v$.

\begin{lm}[Normalization and the positive cone]\label{lemma:charge-positive-cone}
Let $0\ne v\in L$ with $v^2\ge0$ and $\sigma\in\Stab^\dagger(S,\alpha)$.
Fix $\phi_0$ such that $Z_\sigma(v)\in\bR_{>0}e^{i\pi\phi_0}$. There
is a $\widetilde{\GL}^+(2,\bR)$-translate $\sigma_0$ of $\sigma$ with
\[
  Z_{\sigma_0}(v)=-1,\qquad Z_{\sigma_0}(x)=-(m,x)+i(b_0,x),
\]
where $m,b_0\in L_\bR$ span a positive definite plane. The phase-one
stack of class $v$ for $\sigma_0$ is the prescribed fixed-phase stack
for $\sigma$, with the same Bayer--Macr\`i class whenever defined.

The space $b_0^\perp\subset L_\bR$ has signature $(1,r)$. Write
$\cC^+_{b_0}$ for the component of $\{x\in b_0^\perp\mid x^2>0\}$
whose closure contains $v$. For $0\ne x\in b_0^\perp$ with
$x^2\ge0$ we have
\[
  x\in\overline{\cC^+_{b_0}}
  \quad\Longleftrightarrow\quad (m,x)>0
  \quad\Longleftrightarrow\quad Z_{\sigma_0}(x)\in\bR_{>0}Z_{\sigma_0}(v).
\]
\end{lm}

\begin{proof}
In the notation of \cref{sub:slicings}, set $M(z)=-Z_\sigma(v)z$
and $f(t)=t+\phi_0-1$. Then $(M,f)\in\widetilde{\GL}^+(2,\bR)$
and $\sigma_0=\sigma\cdot(M,f)$ satisfies
\[
  Z_{\sigma_0}(x)=-\frac{Z_\sigma(x)}{Z_\sigma(v)},\qquad
  \cP_{\sigma_0}(1)=\cP_\sigma(\phi_0).
\]
This identifies the stacks and preserves the Bayer--Macr\`i class
by \cref{lemma:fm-moduli}, since the ratios of charges are unchanged.

In the Mukai coordinates above the quadratic form on $L_\bR$ is
$D^2-2Rs$. It has signature $(2,r)$
by the Hodge index theorem \cite[Example~19.3.1(a)]{Fulton1998}.
Hence $Z_{\sigma_0}=(-m+ib_0,-)$ for unique $m,b_0\in L_\bR$,
with $(m,v)=1$ and $(b_0,v)=0$.

We claim that $\ker Z_{\sigma_0}$ is negative definite. For K3
surfaces the real and imaginary parts of the charge vector span
a positive definite plane by \cite[Theorem~1.1]{briK3} in the
untwisted case and \cite[Definition~3.2 and Proposition~3.10]{HMS2008}
in the twisted case. For abelian surfaces we use
\cite[Theorem~3.15]{HMS2008} with Mukai vector $\ch(-)$, since
$\sqrt{\Td_S}=1$ (cf.\ \cite[\S15]{briK3}). For untwisted Enriques
surfaces the assertion follows from \cite[Theorem~3.5]{NuerYoshiokaMMP}.

In the remaining cases take the canonical \'etale double cover by a
K3 surface in the twisted Enriques case as in
\cref{lemma:twisted-enriques-lattice,lemma:twisted-enriques-induced-stability}
or the finite \'etale cover by a product of elliptic curves in the
bielliptic case as in
\cref{lem:twisted-bielliptic-cover,lem:twisted-bielliptic-induced-stability}.
Writing $\pi$ for the cover and $d$ for its degree, the lift
$\widetilde\sigma_0$ to the distinguished component satisfies
\[
  (\pi^*x,\pi^*y)=d(x,y),\qquad
  Z_{\widetilde\sigma_0}(\pi^*x)=dZ_{\sigma_0}(x).
\]
Thus $\pi^*$ embeds $\ker Z_{\sigma_0}$ into the negative definite
kernel upstairs. Since $L_\bR$ has positive index two, the kernel
of $Z_{\sigma_0}$ has codimension two and its orthogonal complement
$\langle m,b_0\rangle$ is positive definite.

Now $b_0^\perp$ has signature $(1,r)$ and
$m^\perp\cap b_0^\perp=\ker Z_{\sigma_0}$ is negative definite.
Hence $(m,-)$ has constant nonzero sign on each closed positive
cone away from the origin. Since $(m,v)=1$, it is positive on
the cone containing $v$ and negative on the opposite cone.
The assertion follows as $Z_{\sigma_0}(x)=-(m,x)$ on $b_0^\perp$.
\end{proof}

Returning to \cref{intro:wall}, we may assume that
$\sigma_0$ is normalized as in \cref{lemma:charge-positive-cone}.
Indeed, $\widetilde{\GL}^+(2,\bR)$ is connected and its action
preserves stability and collinearity, hence also the open wall
strata. Put $P=H_\bQ$. We keep $m$ fixed and vary $b$ near $b_0$
in $P_\bR^\perp$, so that
\[
  Z_b(x)=-(m,x)+i(b,x)
\]
remains real on $P$.

The following lemma identifies the wall lattice from any one
destabilizing sequence at $\sigma_0$. Recall that a sublattice of
$L$ is \emph{primitive} if the quotient is torsion free. Compare
\cite[Proposition~5.1(a)]{BMmmp} for primitive classes on twisted
K3 surfaces.

\begin{lm}[The lattice associated to a wall]\label{lemma:wall-lattice}
Let $v\in L$ with $v^2>0$ and let $\sigma_0$ be a generic point of an
actual $v$-wall $\mathcal W$, normalized as in
\cref{lemma:charge-positive-cone}. Let $a\notin\bQ v$ be the class
of a destabilizing subobject defining $\mathcal W$ at $\sigma_0$.
\begin{enumerate}[label=\textup{(\arabic*)}]
\item In the normalized slice $Z(v)=-1$, the wall $\mathcal W$ is
given near $\sigma_0$ by $(b,a)=0$, where $\Im Z=(b,-)$.
\item The wall lattice $H=\cH_{\mathcal W}$ is a primitive rank-two
sublattice of $L$ with $H_\bQ=\bQ v+\bQ a$.
\item The pairing on $H$ has signature $(1,1)$.
\end{enumerate}
\end{lm}

\begin{proof}
(1) After an even shift the sequence defining the wall is
\[
  0\longrightarrow A\longrightarrow E\longrightarrow B\longrightarrow0
  \qquad\text{in }\cP_{\sigma_0}(1),
\]
with $[A]=a$, $[E]=v$ and $A,B\ne0$. Write $Z_{\sigma_0}(a)=-\lambda$,
where $0<\lambda<1$. In the slice $Z(v)=-1$ the numerical wall is
given by $(b,a)=0$. Indeed, by \cref{thm:deformation} we may vary
$b$ freely near $b_0$ in $v^\perp$ while fixing the real part,
and $a\notin\bQ v$ ensures that the equation cuts out a hyperplane.

Put $D=\bQ v+\bQ a$. We claim that every stable factor of an object
of class $v$ in $\cP_{\sigma_0}(1)$ has class in $D$. Otherwise,
let $F$ be such a factor of class $c\notin D$ and let $G$ be the
direct sum of the remaining factors, counted with multiplicities.
Then $G\ne0$ and $F\oplus G$ makes $W(v,c)$ actual at $\sigma_0$.
By genericity $v^\perp\cap c^\perp=v^\perp\cap a^\perp$.
Taking orthogonal complements gives $c\in D_\bR\cap L_\bQ=D$,
a contradiction.

In particular, the stable factors of $A$ and $B$ have classes in
$D$. They remain stable nearby by \cref{lemma:uniform-factors}(ii),
and along $(b,a)=0$ their charges remain real, hence their phases
remain one. By extension closure the sequence above is still exact
in the new slice of phase one. Thus the wall is actual near
$\sigma_0$ throughout this hyperplane.

(2) By (1), for $x\in H$ we have $(b,x)=0$ on a neighbourhood of
$b_0$ in $D_\bR^\perp$, hence on all of $D_\bR^\perp$. Thus
$x\in D_\bR\cap L_\bQ=D$. Conversely, $L\cap D\subseteq H$ since
$Z(a)$ is collinear with $Z(v)$ everywhere on $\mathcal W$.
Hence $H=L\cap D$ is primitive of rank two.

(3) The nonzero vector $a-\lambda v$ belongs to
$H_\bR\cap\ker Z_{\sigma_0}$, so its square is negative by
\cref{lemma:charge-positive-cone}. Since $v^2>0$, the plane
$H_\bR$ has signature $(1,1)$.
\end{proof}

The intersection $\overline{\cC^+_{b_0}}\cap H_\bR$ is the closure
of the positive cone of \cite[Definition~5.4]{BMmmp}. Indeed, the
positive rational rays are dense in this cone.

For a Fourier--Mukai equivalence
$\Phi\colon\rmD^b(S,\alpha)\xrightarrow{\sim}\rmD^b(Y,\beta)$,
put $w_0=(\Phi^{-1})_*[\cO_y]$. Pairing with a twisted skyscraper
sheaf computes rank by \cref{sub:normalized-ch,lemma:euler-pairing}.
Since $\Phi$ preserves the Euler pairing,
\begin{equation}\label{eq:rk}
  \rk(\Phi_*v)=\chi(\Phi_*v,\cO_y)=\chi(v,w_0)=-(v,w_0).
\end{equation}
Thus the rank hypothesis in \cref{prop:transfer} is equivalent
to $(v,w_0)\ne0$. It holds automatically if $w_0\in P$. Indeed,
$w_0^2=0$ and $w_0^\perp\cap P=\bQ w_0$ by
\cref{lemma:wall-lattice}, whereas $v^2>0$.

We now allow $b$ to vary in a sufficiently small open ball
$U\subset P_\bR^\perp$ about $b_0$. By
\cref{thm:deformation,lemma:wall-lattice} the central charges $Z_b$
lift to a continuous family of stability conditions $\tau_b$ on
$\mathcal W$ with $\tau_{b_0}=\sigma_0$. For $U$ small enough,
any decomposition actual at $\tau_b$ is already actual at
$\sigma_0$. Indeed, after an even shift the direct sum of its two
factors belongs to $\cP_{\tau_b}(1)$, hence to $\cP_{\sigma_0}(1)$
by \cref{lemma:uniform-specialization}, uniformly in the decomposition.
The same holds for each summand. Thus the split sequence gives the
assertion, and by genericity and connectedness all the $\tau_b$
lie in the same open wall stratum.

In fact, the stack of class $v$ and phase one is constant on $U$
after shrinking $U$ if necessary. By the proof of
\cref{lemma:wall-lattice}(1), every stable factor of an object of
class $v$ in $\cP_{\sigma_0}(1)$ has class in $P$, hence real
charge throughout $U$. Thus \cref{lemma:uniform-specialization}
gives equality on complex points and therefore equality of the
open substacks by the discussion after \cref{prop:fixed-phase}.
The argument works for every nearby normalized charge on the wall,
even if the real part varies. Undoing the normalization gives local
constancy along the open wall stratum as we follow the phase of $v$.

It remains to arrange that the charge of an isotropic class be real.
For $b\in U$ we write $\cC_b^+$ for the component of
$\{x\in b^\perp\mid x^2>0\}$ containing $v$, as in
\cref{lemma:charge-positive-cone}. We denote the line spanned by
a nonzero vector $x$ by $[x]$ and view rational lines as points of
$\bP(L_\bR)$ when discussing approximation.

\begin{lm}[Aligning a point class along a wall]\label{lemma:wall-auxiliary-alignment}
\begin{enumerate}[label=\textup{(\arabic*)}]
\item Let $b\in U$ and let $\bR d\subset b^\perp$ be an isotropic
line outside $P_\bR$ with $(v,d)\ne0$. For every neighbourhood
$V$ of $b$ in $U$ and every rational isotropic line $\bQ u_0$
sufficiently close to $\bR d$, there exists $b'\in V$ such that
\[
  \ker\Im Z_{b'}\cap L_\bQ=P+\bQ u_0,\qquad (v,u_0)\ne0.
\]
\item Suppose that for some $b\in U$ a Fourier--Mukai equivalence
from a twisted partner to $(S,\alpha)$ takes the twisted skyscraper
sheaves to $\tau_b$-stable objects of the same phase and class $w$,
with $(b,w)=0$ and $(v,w)\ne0$. Then the common stack of class $v$
is isomorphic to a moduli stack on the vertical wall for a rational
polarization on the partner. The closed points of its good moduli
space correspond to Uhlenbeck equivalence classes as in
\cref{prop:uhlenbeck-points}.
\end{enumerate}
\end{lm}
\begin{proof}
(1) Since $d\notin P_\bR$, we can choose $e\in P_\bR^\perp$ with
$(e,d)\ne0$. For $[u_0]$ sufficiently close to $[d]$ in $\bP(L_\bR)$,
both $(e,u_0)$ and $(v,u_0)$ are nonzero. Put
\[
  K=P+\bQ u_0,\qquad b_1=b-\frac{(b,u_0)}{(e,u_0)}e.
\]
Then $b_1\in K_\bR^\perp$ and $b_1\to b$ as $[u_0]\to[d]$.
For each $x\in L_\bQ\setminus K$, the hyperplane $x^\perp$ cuts
out a proper hyperplane in $K_\bR^\perp$ since
$K_\bR\cap L_\bQ=K$. Their union has measure zero in $K_\bR^\perp$,
so we may choose $b'\in V\cap K_\bR^\perp$ arbitrarily close to
$b_1$ and outside this union.

(2) The charges $Z_b(w)$ and $Z_b(v)=-1$ are collinear, and the
inverse equivalence takes $v$ to a class of rank $-(v,w)\ne0$ by
\eqref{eq:rk}. Thus \cref{prop:transfer} applies. We conclude by
undoing the normalization of $\sigma_0$ as in \cref{lemma:fm-moduli}.
\end{proof}

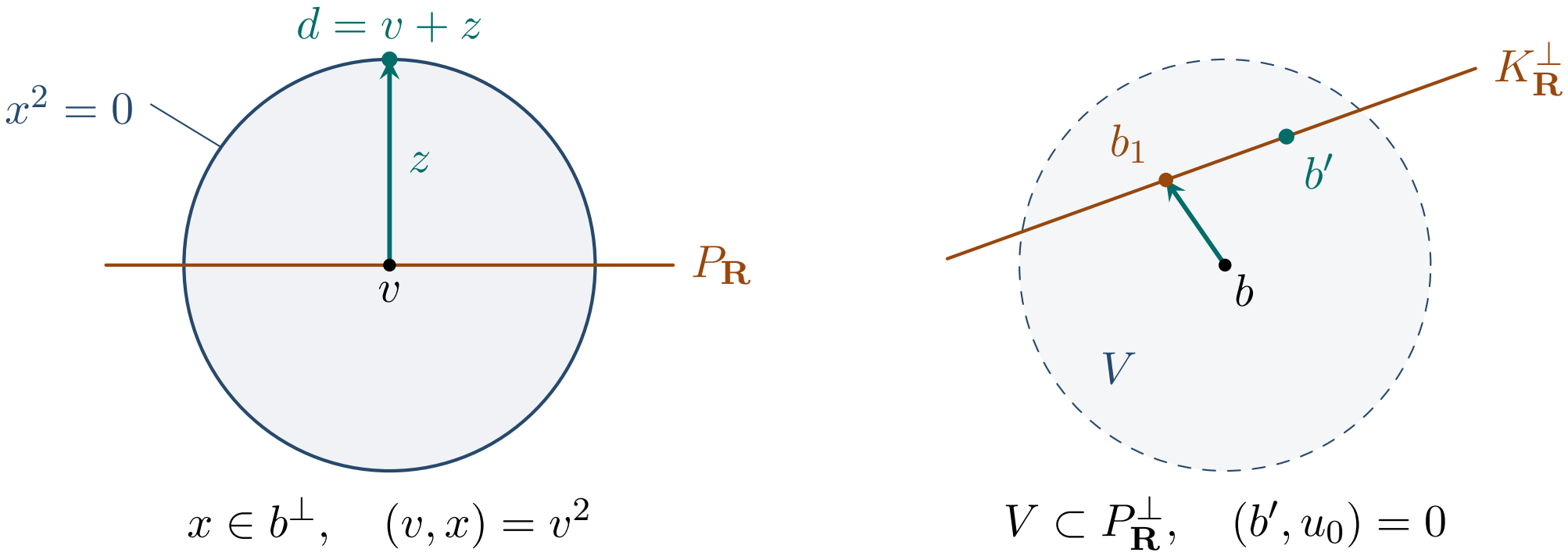
\begin{figure}[htbp]
\centering
\definecolor{cone}{HTML}{26496C}
\definecolor{move}{HTML}{006D68}
\definecolor{wall}{HTML}{98470D}
\begin{tikzpicture}[>=stealth,font=\small,line cap=round]
  \filldraw[fill=cone!7,draw=cone,thick] (0,0) circle (1.74);
  \draw[wall,thick] (-2.40,0) -- (2.40,0) node[right] {$P_\bR$};
  \draw[move,->,line width=1.1pt] (0,0) -- (0,1.74) node[midway,right] {$z$};
  \fill (0,0) circle (1.55pt) node[below] {$v$};
  \fill[move] (0,1.74) circle (1.9pt) node[above] {$d=v+z$};
  \draw[cone,thin] (145:1.74) -- (-2.02,1.36) node[left] {$x^2=0$};
  \node at (0,-2.18) {$x\in b^\perp,\quad (v,x)=v^2$};

  \begin{scope}[xshift=7.07cm]
    \filldraw[draw=cone,dashed,fill=cone!5] (0,0) circle (1.74);
    \node[cone] at (-.9,-.87) {$V$};
    \draw[wall,thick] (-2.35,.054) -- (2.12,1.6632)
      node[right] {$K_\bR^\perp$};
    \draw[move,->,line width=1.1pt] (0,0) -- (-.5,.72);
    \fill (0,0) circle (1.55pt) node[below right,inner sep=2pt] {$b$};
    \fill[wall] (-.5,.72) circle (1.75pt) node[above left] {$b_1$};
    \fill[move] (.52,1.0872) circle (1.9pt) node[below right] {$b'$};
    \node at (0,-2.18) {$V\subset P_\bR^\perp,\quad (b',u_0)=0$};
  \end{scope}
\end{tikzpicture}
\caption{Alignment for $r=2$. The wall plane cuts the disk $x^2\ge0$
along a diameter, leaving isotropic directions such as $[d]$ outside
$P_\bR$. For $[u_0]$ close to $[d]$, moving parallel to $e$ brings
$b$ to $b_1$. Choosing $b'$ nearby on $K_\bR^\perp=P_\bR^\perp\cap
u_0^\perp$ makes $Z_{b'}(u_0)$ real without changing the wall stack.}
\label{fig:align-isotropic}
\end{figure}

Since $b^\perp$ has signature $(1,r)$ and $v^2>0$, every isotropic
line in $b^\perp$ pairs nontrivially with $v$. For $r=1$ we have
$b^\perp=P_\bR$, which contains a rational isotropic line precisely
when the wall is isotropic. For $r\ge2$ the orthogonal complement
of $P_\bR$ in $b^\perp$ is negative definite of dimension $r-1$.
Taking $z$ in this complement with $z^2=-v^2$, we obtain the
isotropic line spanned by $d=v+z$ as in
\cref{lemma:wall-auxiliary-alignment}(1).
\Cref{fig:align-isotropic} illustrates the choice of $d$ and the
subsequent variation of $b$ when $r=2$.

The isotropic line we eventually use in \cref{sub:null} may differ
from $\bQ u_0$. We therefore want to exclude orthogonality to a
class of square $-2$ for \emph{every} rational isotropic line in
$K=P+\bQ u_0$. Write $\det K$ for the Gram determinant in a
rational basis, up to a nonzero rational square. Suppose $K$ is
nondegenerate of dimension three. If $0\ne u\in K$ is isotropic
and $a\in u^\perp\cap K$ has square $-2$, then in any basis $u,a,y$
\[
  \det\operatorname{Gram}(u,a,y)=2(u,y)^2\in2(\bQ^\times)^2.
\]
Thus it suffices to avoid this square class. On Enriques surfaces
we must also consider classes $a$ of square $-1$. To ensure that
$(u,a)$ is odd we will take $u\in L$ \emph{characteristic}, i.e.,
$(u,x)\equiv x^2\pmod2$ for all $x\in L$.

\begin{lm}[Approximation by rational isotropic lines]\label{lemma:approx-isotropic-lines}
Let $L$ be an integral lattice of signature $(2,r)$ with $r\ge2$
containing a rational isotropic line. Let $P\subset L_\bQ$ be a plane
of signature $(1,1)$. For every real isotropic line $[d]$ outside
$P_\bR$, there are rational isotropic lines $[u_0]$ arbitrarily close
to $[d]$ for which $K=P+\bQ u_0$ satisfies
\[
  \dim K=3,\qquad \det K\ne0,\qquad \det K\notin2(\bQ^\times)^2.
\]
If $e\in L$ is a primitive characteristic isotropic vector, we may
also require a primitive integral generator $u_0$ to satisfy
$u_0\equiv e\pmod{2L}$.
\end{lm}
\begin{proof}
Let $X\subset\bP(L_\bQ)$ be the smooth, geometrically integral
quadric of isotropic lines. Projection from a rational point,
which exists by hypothesis, shows that $X$ is $\bQ$-rational.
Thus $X$ satisfies weak approximation, i.e., its rational points
are dense in the product of its local points at any finite set
of places of $\bQ$, by
\cite[Lemma~3.5.5 and the sentence following its proof]{SerreGalois}.

Fix a basis $e_1,e_2$ of $P$ with Gram determinant $\Delta$.
Writing $x=h+n$ in $P\oplus P^\perp$, we have
\[
  D(x)\coloneqq\det\operatorname{Gram}(e_1,e_2,x)=\Delta n^2.
\]
The lines failing one of the three conditions on $K$ are precisely
those for which $D(x)/2$ is a rational square, including zero.
They form the image $E$ of
$Y(\bQ)$ under the projection from the reduced variety
\[
  Y=\{[x:t]\in\bP(L_\bQ\oplus\bQ)\mid x^2=0,\ 2t^2=D(x)\}
  \longrightarrow X,\qquad [x:t]\longmapsto[x].
\]
This map is finite, as $t$ satisfies a monic quadratic equation on
each chart $x_i=1$. We claim that the generic fibre has no rational
point even after extending the constants to $\overline{\bQ}$.
Indeed, choose coordinates $a,b$ on $P_{\overline{\bQ}}$ such that
$h^2=ab$. On the chart $a=1$ of $X$ we have $b=-n^2$, so the
coordinates of $n$ are free. If $\Delta n^2/2$ were a square in
$\overline{\bQ}(n)$, unique factorization would make it the square
of a linear form, whereas the form on $P^\perp$ has rank $r\ge2$.
Thus $E$ is \emph{thin}, i.e., it is contained in the image of the
rational points of a reduced variety under a morphism to $X$ with
finite generic fibre and no rational section
\cite[definition preceding Lemma~2.1]{ColliotThelene2020}.

By \cite[Theorem~2.3(i)]{ColliotThelene2020}, $X(\bQ)\setminus E$
is dense in $X(\bR)\times X(\bQ_2)$. We may therefore choose
$[u_0]$ arbitrarily close to $[d]$ over $\bR$ and, if required,
to $[e]$ over $\bQ_2$. Since reduction to $\bP(L/2L)$ is locally
constant on primitive $2$-adic coordinates and
$\mathbb F_2^\times=\{1\}$, either primitive integral generator
then satisfies $u_0\equiv e\pmod{2L}$.
\end{proof}

\subsection{Isotropic classes and stable factors}\label{sub:null}

To apply \cref{lemma:wall-auxiliary-alignment}(2) we need a family
of stable objects of the chosen isotropic class. On K3 and Enriques
surfaces we will obtain stability by excluding stable factors of
negative square. Let us first see which negative squares can occur.

Let $\mathscr S\to S$ be a $\bmu_n$-gerbe representing $\alpha$.
We use $K_S$ also for the pullback of the canonical bundle to
$\mathscr S$. Since $K_S$ is numerically trivial, tensoring by $K_S$ acts
trivially on $L$ by \cref{prop:Knum} and preserves the slope
$\mu_{\omega,B}$. Hence it fixes the tilted heart
$\Coh^{\omega,B}(\mathscr S,1)$ and the charge $Z^\sharp_{\omega,B}$.
Its fixed locus in $\Stab^\dagger(S,\alpha)$ is closed by continuity
and open by local injectivity of the central charge map
(\cref{thm:deformation}). Thus it fixes the whole component.

In particular, if $F$ is stable, then $F\otimes K_S$ is stable
of the same phase. The slicing and twisted Serre duality
\cite[Example~4.23]{HP24} give
\[
 [F]^2=\dim\Ext^1(F,F)-1-\dim\Hom(F,F\otimes K_S)\ge-2.
\]
On an Enriques surface we must therefore allow both $-1$ and $-2$.
For the rank parity distinction in the untwisted case, see
\cite[Lemma~4.3(i), (4.1)]{Yoshioka2016Remarks}.

On a K3 or abelian surface the formula becomes
$[F]^2=\dim\Ext^1(F,F)-2$, as in \cite[Lemma~5.1]{briK3}.
The Serre pairing on $\Ext^1(F,F)$ is symplectic
\cite[discussion following Definition~2.1]{HMS2008}. Thus a stable
object $F$ of negative square has square $-2$ and is \emph{spherical},
i.e., $\Ext^i(F,F)$ is one-dimensional for $i=0,2$ and zero otherwise.
There are no spherical objects on a twisted abelian surface
\cite[Remark~3.13(ii) and the following paragraph]{HMS2008}.
Moreover, for nonisomorphic stable objects $F,G$ of the same
phase, Serre duality gives $([F],[G])=\dim\Ext^1(F,G)\ge0$.
Summing over stable factors shows that every semistable object
on a twisted abelian surface has nonnegative square.

The same conclusion holds on a bielliptic surface. Indeed, pullback
to the abelian cover $q\colon B\to S$ preserves semistability by
\cref{lem:twisted-bielliptic-cover,lem:twisted-bielliptic-induced-stability}.
Thus $\deg(q)[E]^2=[q^*E]^2\ge0$ for every semistable $E$.

\begin{lm}[Pairing with classes of square $-1$ or $-2$]
\label{lemma:wall-isotropic-root-test}
Suppose $L$ contains a rational isotropic line and $r\ge2$.
For a dense set of $b\in U$ there is a primitive isotropic vector
$u\in L\cap\overline{\cC^+_b}$ such that
\[
  (u,a)>0\quad\text{for all }a\in L\text{ with }a^2=-2
             \text{ and }Z_b(a)\in\bR_{>0}Z_b(u).
\]
If $L$ contains a primitive characteristic isotropic vector, we
may take $u$ characteristic and impose the same inequality for
$a^2=-1$ as well.

If $r=1$ and $P$ is isotropic, the assertion for $a^2=-2$ holds
at every $b\in U$.
\end{lm}
\begin{proof}
Fix $b\in U$ and a neighbourhood $V$ of $b$ in $U$. For $r\ge2$
take $d=v+z$ as in the discussion following
\cref{lemma:wall-auxiliary-alignment}. By
\cref{lemma:approx-isotropic-lines} we can approximate $[d]$ by
a rational isotropic line $[u_0]$ such that $K=P+\bQ u_0$ is
nondegenerate of dimension three and $\det K\notin2(\bQ^\times)^2$.
When required, we take the primitive generator $u_0$ congruent to
the given characteristic vector modulo $2L$.
By \cref{lemma:wall-auxiliary-alignment}(1) we can find $b'\in V$
with $K=\ker\Im Z_{b'}\cap L_\bQ$. Thus $K$ has signature $(1,2)$,
since $P_\bR\subset K_\bR\subset(b')^\perp$.
For $r=1$ take $b'=b$. Then $b^\perp=P_\bR$ and $K=P$ is split,
i.e., it contains a rational isotropic line, by hypothesis.

In either case choose a primitive isotropic vector $u\in L\cap K$
in $\overline{\cC^+_{b'}}$ minimizing $(m,u)$, restricting to
characteristic vectors when required. There is at least one
candidate since changing sign preserves the characteristic condition.
Moreover, by \cref{lemma:charge-positive-cone}, $(m,-)$ has a
positive minimum on the intersection of the closed cone with a
Euclidean unit sphere. Thus its sublevel sets in the cone are
compact and the minimum is attained.

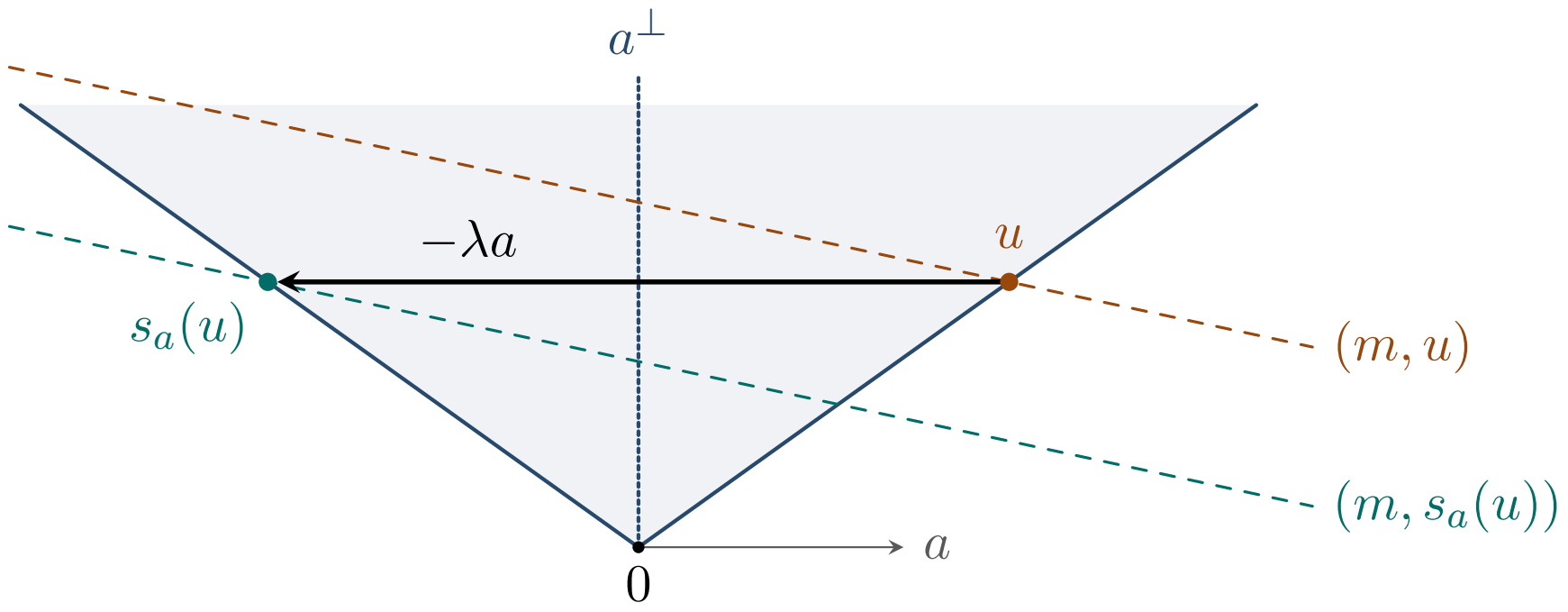
\begin{figure}[htbp]
\centering
\definecolor{cone}{HTML}{26496C}
\definecolor{lower}{HTML}{006D68}
\definecolor{upper}{HTML}{98470D}
\begin{tikzpicture}[x=1.65cm,y=1.18cm,>=stealth,font=\small,line cap=round]
  \fill[cone!7] (-2.75,2.75) -- (0,0) -- (2.75,2.75);
  \draw[cone,thick] (-2.75,2.75) -- (0,0) -- (2.75,2.75);
  \draw[cone,densely dotted,thick] (0,0) -- (0,2.94) node[above] {$a^\perp$};
  \draw[->,black!65] (0,0) -- (1.18,0) node[right] {$a$};
  \fill (0,0) circle (1.25pt) node[below] {$0$};
  \draw[upper,dashed,semithick] (-2.8,2.985) -- (3,1.245)
    node[right] {$(m,u)$};
  \draw[lower,dashed,semithick] (-2.8,1.995) -- (3,.255)
    node[right] {$(m,s_a(u))$};
  \draw[->,line width=1.05pt,shorten >=2pt] (1.65,1.65) -- (-1.65,1.65)
    node[pos=.73,above] {$-\lambda a$};
  \fill[upper] (1.65,1.65) circle (1.9pt) node[above=3pt] {$u$};
  \fill[lower] (-1.65,1.65) circle (1.9pt) node[below left] {$s_a(u)$};
\end{tikzpicture}
\caption{The dashed lines are level sets of $(m,-)$.
If $(u,a)<0$, reflection exchanges the two isotropic rays of the
same closed positive cone and sends $u$ to $u-\lambda a$ with
$\lambda=2(u,a)/a^2>0$. Since $(m,a)>0$, this lowers $(m,u)$.}
\label{fig:reflection-height}
\end{figure}

We use a reflection argument as in the rank-two case
\cite[proof of Proposition and Definition~6.6]{BMmmp},
\cite[Proposition and Definition~6.3]{NuerYoshiokaMMP}.
Let $a\in L$ have square $-2$, or square $-1$ in the characteristic
case, with $Z_{b'}(a)\in\bR_{>0}Z_{b'}(u)$. Then $a\in K$ and
$(m,a)>0$. The reflection
\[
  s_a(x)=x-\frac{2(x,a)}{a^2}a
\]
is an integral isometry of $L$ preserving $K$, since $a^2=-2$
or $-1$. It preserves primitivity and the characteristic condition,
as $(s_a(u),x)=(u,s_a(x))$ and $s_a(x)^2=x^2$. It also preserves
both components of the positive cone in $(b')^\perp$, since it
fixes $b'$ and the positive vector
\[
  h=v-\frac{(v,a)}{a^2}a\in (b')^\perp,\qquad
  h^2=v^2-\frac{(v,a)^2}{a^2}>0.
\]
Thus $s_a(u)$ is another candidate for the minimum. If $(u,a)<0$,
then
\[
  (m,s_a(u))=(m,u)-\frac{2(u,a)(m,a)}{a^2}<(m,u),
\]
a contradiction.
\Cref{fig:reflection-height} shows the two levels of $(m,-)$
in the plane spanned by $u$ and $a$.

It remains to exclude equality. In the split plane
$u^\perp\cap K=\bQ u$ contains no class of negative square.
In dimension three, orthogonality to a class of square $-2$
would give $\det K\in2(\bQ^\times)^2$ by the computation preceding
\cref{lemma:approx-isotropic-lines}. Finally, for $a^2=-1$ we have
$(u,a)\equiv1\pmod2$ by the characteristic condition. Thus $(u,a)>0$.
Also $(v,u)>0$, as $v^2>0$ and $u$ lies in the same closed positive
cone as $v$.
\end{proof}

We now explain why strict positivity suffices for stability.

\begin{lm}\label{lemma:primitive-null-stable}
Let $S$ be a K3 or Enriques surface and let $\alpha\in\Br(S)$ be arbitrary.
Let $\tau\in\Stab^\dagger(S,\alpha)$ and let $u$ be a primitive isotropic class
with $Z_\tau(u)\ne0$. Suppose $(u,a)>0$ for each class $a$ of square $-1$
or $-2$ with $Z_\tau(a)\in\bR_{>0} Z_\tau(u)$. Then every
$\tau$-semistable object of class $u$ is stable.
\end{lm}
\begin{proof}
Let $a_1,\ldots,a_k$ be the classes of the Jordan--H\"older
factors of a $\tau$-semistable object of class $u$, and put
$\lambda_i=Z_\tau(a_i)/Z_\tau(u)>0$. If $a_i^2<0$, then
$a_i^2\in\{-1,-2\}$ by the bound at the beginning of
\cref{sub:null}, so $(u,a_i)>0$ by hypothesis.

For $a_i^2\ge0$, put $x_i=a_i-\lambda_i u\in\ker Z_\tau$.
This kernel is negative definite by \cref{lemma:charge-positive-cone},
since normalization does not change it. Hence
\[
  2\lambda_i(u,a_i)=a_i^2-x_i^2\ge0,
\]
with equality only if $x_i=0$. Since $\sum_i(u,a_i)=u^2=0$,
we have $a_i=\lambda_i u$ for every $i$. Primitivity makes all
the $\lambda_i$ positive integers, and their sum is one. Thus
$k=1$, as desired.
\end{proof}

\section{Construction of the partners in Kodaira dimension zero}\label{sec:generic-kodaira-zero}

We finish the proof of \cref{thm:general-surface-wall}. We keep the
notation of \cref{sub:arbitrary-surface-walls}. In particular,
$L=\Kn(S,\alpha)$, $v^2>0$ and $\sigma_0$ is a generic point of the
wall $\mathcal W$. By \cref{lemma:wall-auxiliary-alignment}(2), it
suffices to find a Fourier--Mukai equivalence
$\rmD^b(Y,\beta)\xrightarrow{\sim}\rmD^b(S,\alpha)$ taking the
twisted skyscraper sheaves to stable objects of the same phase and
class $w$ at a point $\tau$ arbitrarily close to $\sigma_0$ on
$\mathcal W$, with
\[
    Z_\tau(w)\in\bR Z_\tau(v),\qquad (v,w)\ne0.
\]

On abelian and bielliptic surfaces the families we construct will
be stable throughout the distinguished component. If $\rho(S)\ge2$,
it therefore suffices that the lines $\bR w$ so obtained be dense
in the real quadric of isotropic lines. Indeed, we can then
approximate the line $\bR(v+z)\subset b_0^\perp$ constructed after
\cref{lemma:wall-auxiliary-alignment} and apply part~(1) of that
lemma.

\subsection{Twisted K3 surfaces}\label{sub:chamber-wall-k3}

We call $L$ with the Mukai pairing the \emph{algebraic Mukai lattice}
of $(S,\alpha)$. It is even, i.e., $x^2\in2\bZ$ for all $x\in L$,
by the symplectic Serre pairing on $\Ext^1$ recalled in \cref{sub:null}.
We call a class of square $-2$ a \emph{spherical class}.

\begin{proof}[Proof of \cref{thm:general-surface-wall} for twisted K3 surfaces]
We recall the construction of the partner, which we will also use
on the K3 cover of an Enriques surface. Let $u\in L$ be primitive
isotropic and let $\tau\in\Stab^\dagger(S,\alpha)$ be $u$-generic,
so that every $\tau$-semistable object of class $u$ is stable
\cite[Proposition~2.3 and Definition~2.4]{BMprojectivity},
\cite[Definition~2.13 and the preceding paragraph]{BMmmp}.
For any choice of phase of $Z_\tau(u)$, the moduli space
$Y=M_\tau(u)$ is a nonempty smooth projective K3 surface
\cite[Theorems~2.15(a),(b) and 3.6(a)]{BMmmp}. As stable objects
are simple, $\cM_\tau(u)\to Y$ is a $\bG_m$-gerbe banded by scalars
\cite[Lemma~9.8]{BLMNPS2021} (see \cref{sub:BS-embedding,cor:moduli-real}).
With the sign convention of \cref{sub:transfer}, put
$\beta=-[\cM_\tau(u)]\in\Br(Y)$. With $p_Y,p_S$ the projections
from $Y\times S$, the universal family has twist
$p_S^*\alpha-p_Y^*\beta$ and induces an equivalence
$\Phi\colon\rmD^b(Y,\beta)\xrightarrow{\sim}\rmD^b(S,\alpha)$
taking twisted skyscraper sheaves to the stable objects of class $u$
in the chosen phase \cite[Lemma~7.2(a)]{BMprojectivity},
\cite[paragraph following the proof of Lemma~8.1]{BMmmp}.

To choose $u$ and $\tau$, apply \cref{lemma:wall-isotropic-root-test}
using the twisted point class if $\rho(S)\ge2$ and the isotropy
of $P$ if $\rho(S)=1$. For $\tau$ arbitrarily close to $\sigma_0$
on the wall, we obtain a primitive isotropic vector $u$ in the
closed positive cone of $\ker\Im Z_\tau$ containing $v$. Thus
$(v,u)>0$. Moreover, $(u,a)>0$ for every $a$ of square $-2$ with
$Z_\tau(a)\in\bR_{>0}Z_\tau(u)$. Since $L$ is even,
\cref{lemma:primitive-null-stable} gives $u$-genericity.
We conclude with $w=u$.
\end{proof}

\begin{rmk}[Picard number one]\label{rmk:k3-rank-one-walls}\label{rmk:abelian}
Suppose $S$ is a K3 or an abelian surface with $\rho(S)=1$. On a
wall with lattice $H$, normalize the charge by $Z(v)=-1$. Since
$L$ has rank three, the inclusion $H_\bR\subseteq\ker\Im Z$ is an
equality. Since $H$ is saturated, i.e., $H=L\cap H_\bQ$, we have
$L\cap\ker\Im Z=H$. The image of
a twisted point class under any Fourier--Mukai equivalence is
isotropic. Thus on an anisotropic wall no such class can have
central charge collinear with $Z(v)$.

For example, take a K3 surface $X$ with $\Pic(X)=\bZ h$, where
$h$ is ample and $h^2=2$. The classes $v=(1,0,-2)$ and
$s=[\cO_X(h)]=(1,h,2)$ span a saturated lattice with Gram matrix
$\operatorname{diag}(4,-2)$, which is anisotropic over $\bQ$.
For $z=2+i\sqrt2$, the charge $Z=(e^{zh},-)$ defines
a geometric stability condition since $(\Im z\,h)^2=4>2$
\cite[Lemma~6.2 and Proposition~11.2]{briK3}. We have
$Z(v)=2Z(s)=-4i\sqrt2$. The component of the numerical wall
$W(v,s)$ through this point is a potential wall in the sense of
\cite[Definition~5.2]{BMmmp}. The spherical class $s$ is orthogonal
to $v$, so this is an actual wall giving a divisorial contraction
of Brill--Noether type \cite[Theorem~5.7(a)]{BMmmp}.
\end{rmk}

\begin{ex}[A wall of the Hilbert scheme of four points]\label{ex:four-pts}
Let $X\subset\bP^5$ be a very general complete intersection of three
quadrics. For the hyperplane class $H$ we have $\Pic(X)=\bZ H$ and
$H^2=8$. We exhibit a wall for $X^{[4]}$ which becomes vertical only
on a twisted partner. The quadrics containing $X$ form a net, i.e.,
a projective plane. Let $Y$ be its double cover branched along the
sextic of singular quadrics. It parametrizes $H$-Gieseker-stable
bundles $E_y$ on $X$ of Mukai vector $w=(2,H,2)$
\cite[Example~5.1.7]{caldararuthesis}. The obstruction
$\beta\in\Br(Y)$ to a universal bundle on $X\times Y$ has order two
\cite[Lemmas~12, 14 and 15]{McKinnieSawonTanimotoVarilly}.

Let $I_\xi$ be the ideal sheaf of a subscheme $\xi\subset X$ of
length four. Then $I_\xi(H)$ has Mukai vector
$v=(1,H,1)=w+[\cO_X[1]]$. We consider the wall on which $E_y$
and $\cO_X[1]$ have the same phase. For $z=b+it$ with $b,t\in\bR$
and $t>0$, the charge $Z_z=(e^{zH},-)$ satisfies
\[
 Z_z(w)=8z-2-8z^2,\qquad Z_z(\cO_X[1])=1+4z^2.
\]
These values are collinear on the semicircle $b^2+t^2=1/4$.

Take $z=\frac13+i\frac{\sqrt5}{6}$ on this semicircle. A class of
square $-2$ and positive rank with real central charge would have the form
$(3k,kH,s)$ with $3ks=4k^2+1$, which is impossible modulo three.
Thus $Z_z$ gives a geometric stability condition $\sigma_z$ with
tilted heart $\Coh^{tH,bH}(X)$, where we take the trivial gerbe
\cite[Lemma~6.2 and Proposition~11.2]{briK3}. Each $E_y$ is
slope-stable, since a rank-one subsheaf cannot have the same slope.
Both $E_y$ and $\cO_X[1]$ lie in the tilted heart and have the same
charge, with imaginary part $8t/3$, the smallest positive value on
the lattice. To prove stability it suffices to exclude nonzero
subobjects with imaginary part zero. By \cref{lemma:large-volume-shape}
such a subobject is an extension of a zero-dimensional sheaf by
$F[1]$, where $F$, if nonzero, is torsion-free and slope-semistable
with $\mu_{H,bH}(F)=0$, i.e., $\mu_H(F)=2b$. By local freeness
and the slope inequalities neither term admits a nonzero map to
$E_y$ or $\cO_X[1]$.

By \cite[claim in the proof of Lemma~12]{McKinnieSawonTanimotoVarilly},
$\dim H^0(X,E_y)=4$. Since $\Pic(X)=\bZ H$, slope stability precludes a
divisorial zero locus for any nonzero section. The cokernel is
therefore $I_\xi(H)$ for a subscheme $\xi$ of
length $c_2(E_y)=4$. In the tilted heart this gives an exact sequence
\[
  0\longrightarrow E_y\longrightarrow I_\xi(H)
    \longrightarrow\cO_X[1]\longrightarrow0.
\]
It is nonsplit since $\Hom(\cO_X[1],I_\xi(H))=0$. Moreover,
$\Hom(E_y,I_\xi(H))=\bC$ since the two stable factors are
nonisomorphic. Hence $\xi$ determines the quotient $E_y\to I_\xi(H)$
up to scalar and thus determines the section up to scalar. For fixed
$y$ we obtain a $\bP^3$ of distinct points of $X^{[4]}$, all with
polystable representative $E_y\oplus\cO_X[1]$ on the wall.
Keeping $b$ fixed and increasing $t$ makes the phase of $E_y$
smaller than that of $\cO_X[1]$, since
\[
 \Im\bigl(Z_z(w)\overline{Z_z(\cO_X[1])}\bigr)
   =8t\bigl(1-4(b^2+t^2)\bigr).
\]
By \cref{lemma:uniform-stability} all these extensions are stable
just across the wall on this side.
\Cref{fig:four-point-wall} shows how the charges separate as $t$ increases.
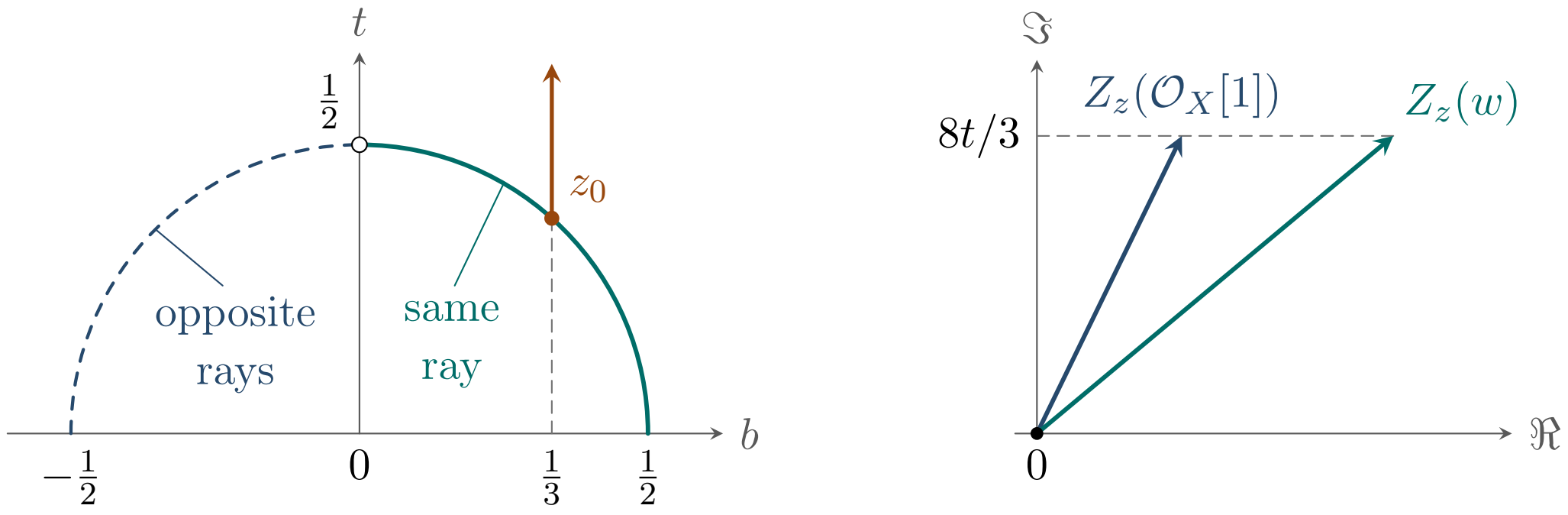
\begin{figure}[htbp]
\centering
\definecolor{shiftedSheaf}{HTML}{26496C}
\definecolor{bundle}{HTML}{006D68}
\definecolor{point}{HTML}{98470D}
\begin{tikzpicture}[>=stealth,font=\small,line cap=round,
    axis/.style={->,black!65,thin}]
  \begin{scope}[scale=5]
    \draw[axis] (-.61,0) -- (.63,0) node[right] {$b$};
    \draw[axis] (0,0) -- (0,.66) node[above] {$t$};
    \draw[shiftedSheaf,dashed,thick] (-.5,0) arc (180:90:.5);
    \draw[bundle,line width=1.1pt] (0,.5) arc (90:0:.5);
    \draw[fill=white] (0,.5) circle (.013);
    \node[above left] at (0,.5) {$\frac12$};
    \draw[shiftedSheaf,thin] (135:.5) -- (-.237,.256);
    \node[shiftedSheaf,align=center] at (-.215,.154) {opposite\\rays};
    \draw[bundle,thin] (60:.5) -- (.165,.256);
    \node[bundle,align=center] at (.16,.154) {same\\ray};
    \coordinate (W) at ({1/3},{sqrt(5)/6});
    \draw[densely dashed,black!55] (W) -- ({1/3},0)
      node[below,black] {$\frac13$};
    \draw[point,->,line width=1pt] (W) -- ({1/3},.64);
    \fill[point] (W) circle (.013) node[above right] {$z_0$};
    \node[below] at (-.5,0) {$-\frac12$};
    \node[below] at (0,0) {$0$};
    \node[below] at (.5,0) {$\frac12$};
  \end{scope}

  \begin{scope}[xshift=5.87cm,scale=2.1]
    \def\heightparam{.46}
    \coordinate (S) at ({13/9-4*\heightparam^2},{8*\heightparam/3});
    \coordinate (B) at ({8*\heightparam^2-2/9},{8*\heightparam/3});
    \draw[axis] (-.09,0) -- (1.96,0) node[right] {$\Re$};
    \draw[axis] (0,0) -- (0,1.54) node[above] {$\Im$};
    \draw[black!55,densely dashed] (0,{8*\heightparam/3})
      node[left,black] {$8t/3$} -- (B);
    \draw[shiftedSheaf,->,line width=1.1pt] (0,0) -- (S)
      node[above] {$Z_z(\cO_X[1])$};
    \draw[bundle,->,line width=1.1pt] (0,0) -- (B)
      node[above right,inner sep=2pt] {$Z_z(w)$};
    \fill (0,0) circle (.75pt) node[below] {$0$};
  \end{scope}
\end{tikzpicture}
\caption{The semicircle of collinearity in \cref{ex:four-pts}.
At the open circle $Z_z(\cO_X[1])=0$. Moving vertically up from
$z_0=\frac13+i\frac{\sqrt5}{6}$, the two charges retain equal
imaginary parts while $Z_z(w)$ moves to the right of $Z_z(\cO_X[1])$.
Thus $E_y$ has smaller phase just above the wall.}
\label{fig:four-point-wall}
\end{figure}

On the semicircle $1+4z^2=8bz$, so
\[
 Z_z(r,cH,s)=8(c-br)z+r-s,\qquad Z_z(v)=8(1-b)z.
\]
As $\Im z>0$ and $b\ne1$, collinearity with $Z_z(v)$ is equivalent
to $r=s$. Thus our point is generic on the wall, whose saturated
lattice $\{(r,cH,r)\mid r,c\in\bZ\}$ is spanned by $w$ and
$[\cO_X[1]]$. Its two isotropic lines have primitive generators
$(2,\pm H,2)$, both of divisibility two in the algebraic Mukai
lattice of $X$. An ordinary point class pairs to $-1$ with the
structure sheaf. Neither line can therefore contain the image of
a point class from an untwisted partner.

For the line generated by $w$, take $(Y,\beta)$ as above.
The twisted universal bundle induces an
equivalence $\rmD^b(Y,\beta)\xrightarrow{\sim}\rmD^b(X)$
\cite[Theorem~5.5.1 and its proof]{caldararuthesis}.
Since its fibres $E_y$ are $\sigma_z$-stable of the same phase,
\cref{lemma:point-family-criterion} identifies $M_{\sigma_z}(w)$
with $Y$. Applying \cref{prop:transfer} to the inverse equivalence
gives the vertical wall on $(Y,\beta)$, with rank $(v,w)=4$
after the shift, as in \eqref{eq:rk}.
\end{ex}

\subsection{Twisted abelian surfaces}\label{sub:chamber-wall-abelian}

\begin{proof}[Proof of \cref{thm:general-surface-wall} for twisted abelian surfaces]
In normalized Chern character coordinates the isotropic lines of
nonzero rank form the affine chart in $\bP(L_\bR)$ given by
\[
  [1,D,D^2/2],\qquad D\in\rmN^1(S)_\bR.
\]
The rational points of this chart are dense in the real quadric.

Let $w$ be the primitive generator of positive rank of such a
rational line. We use the geometric Euler characteristic of
\cref{sub:Knum} to form the Hilbert polynomial of a twisted sheaf,
dividing by the leading coefficient to obtain its reduced Hilbert
polynomial. Choose a $w$-generic polarization, so that
Gieseker-semistable twisted sheaves of class $w$ are stable.
The moduli stack $\mathfrak G$ of these sheaves
is a $\bG_m$-gerbe over an abelian surface $Y$. With
$\beta=-[\mathfrak G]$, the universal family induces an equivalence
$\rmD^b(Y,\beta)\xrightarrow{\sim}\rmD^b(S,\alpha)$ taking the
twisted point class to $w$
\cite[Definition~3.5.1(1), Proposition~3.5.2 and proof of Theorem~3.5.3]{LiZou2026}.
As we saw in \cref{sub:arbitrary-surface-walls}, the distinguished
component on a twisted abelian surface is the unique component of
maximal dimension \cite[Theorem~3.15]{HMS2008}. Thus the equivalence
identifies the distinguished components. The images of all twisted
skyscraper sheaves on $Y$ are stable of a common phase throughout
$\Stab^\dagger(S,\alpha)$ by \cite[Corollary~3.14 and proof of
Theorem~3.15]{HMS2008}. This proves the theorem for $\rho(S)\ge2$.

If $\rho(S)=1$, the two rational isotropic lines in the wall
lattice span $H_\bQ$ by hypothesis. At least one has nonzero
rank, since the square $D^2$ of a rank-zero class is nonnegative
whereas $H_\bQ$ has signature $(1,1)$. Its primitive generator $w$ of
positive rank satisfies $(v,w)\ne0$ and $Z(w)\in\bR Z(v)$
everywhere on the wall. We may therefore apply \cref{prop:transfer}
at $\sigma_0$ itself.
\end{proof}

\subsection{Enriques surfaces}\label{sub:twisted-enriques-wall}

\label{sub:twisted-enriques-projective}

We will use the following observation both for the canonical cover of
an Enriques surface and for an abelian cover of a bielliptic surface.
The deck group acts by pullback on the twisted derived category of
the cover. A stability condition is invariant if this action preserves
its central charge and every slice.

\begin{lm}\label{lemma:stable-orbit}
Let $\pi\colon\widetilde S\to S$ be a finite \'etale Galois cover
with group $G$. Suppose $\sigma\in\Stab(S,\alpha)$ and a
$G$-invariant $\widetilde\sigma\in\Stab(\widetilde S,\pi^*\alpha)$
satisfy $A\in\cP_\sigma(\phi)$ if and only if
$\pi^*A\in\cP_{\widetilde\sigma}(\phi)$ for every $A$ and $\phi$.
Let $E\in\rmD^b(S,\alpha)$ and suppose that for some $\phi\in\bR$
\[
  \pi^*E\simeq\bigoplus_{i\in I}F_i,\qquad
  F_i\in\cP_{\widetilde\sigma}(\phi),\qquad
  F_i\not\simeq F_j\quad(i\ne j),
\]
where $I$ is finite and nonempty and each $F_i$ is
$\widetilde\sigma$-stable. If $G$ acts transitively on the
isomorphism classes of the $F_i$, then $E$ is $\sigma$-stable
of phase $\phi$.
\end{lm}
\begin{proof}
By hypothesis $E\in\cP_\sigma(\phi)$. Pullback is exact on the
slices since it preserves triangles, and faithful since the trace
divided by $\deg\pi$ splits the unit $\id\to\pi_*\pi^*$. If
$A\subseteq E$ in $\cP_\sigma(\phi)$, the pairwise nonisomorphic
simple summands of $\pi^*E$ give
\[
 \pi^*A=\bigoplus_{i\in J}F_i\subseteq\bigoplus_{i\in I}F_i
 \qquad\text{for a unique } J\subseteq I.
\]
By equivariance $J$ is $G$-invariant. Transitivity gives
$J=\varnothing$ or $J=I$, whence $A=0$ or $A=E$.
\end{proof}

Let $p\colon\widetilde S\to S$ be the canonical K3 cover of the
Enriques surface $S$, i.e., the \'etale double cover associated to
$K_S$, and let $\iota$ be its covering involution. We first take
$\alpha$ to be the nonzero class in $\Br(S)\simeq\bZ/2$
\cite[\S3.3]{Beauville2009Enriques}. The following lemma explains
why the point class we seek is twice the primitive vector supplied
by \cref{lemma:wall-isotropic-root-test}.

Write $A(c)$ for the lattice $A$ with its pairing multiplied by $c$.
We call an integral lattice \emph{unimodular} if its Gram determinant
is $\pm1$, and \emph{odd} if it contains a vector of odd square.
Let $\delta_\alpha=[\cO_x]\in L$ be the twisted point class.
We denote by $T$ the pullback functor on
$\rmD^b(\widetilde S,p^*\alpha)$ induced by $\iota$ and also its
action on the integral twisted Mukai lattice
$\widetilde H(\widetilde S,p^*\alpha,\bZ)$. In the convention of
\cite[\S2.2 and Proposition~2.3]{AddingtonWray2020}, this is
$H^0\oplus H^2\oplus H^4$ of $\widetilde S$ with integral
coefficients, the Mukai pairing and the weight-two Hodge structure
with $(2,0)$-line $e^{B_{\rm AW}}H^{2,0}(\widetilde S)$. Here
$B_{\rm AW}\in H^2(\widetilde S,\bQ)$ is the rational $B$-field
lift chosen there, so $\exp(B_{\rm AW}^{0,2})=p^*\alpha$.

\begin{lm}\label{lemma:twisted-enriques-lattice}
The lattice $L$ is odd unimodular of signature $(2,10)$ and
$e=\delta_\alpha/2$ is a primitive characteristic isotropic vector
in $L$. Pullback identifies
$L(2)$ with the invariant lattice
$N=\widetilde H(\widetilde S,p^*\alpha,\bZ)^T$ and sends $e$ to the
twisted point class $(0,0,1)$.
\end{lm}

\begin{proof}
Identify $\bmu_2$ with $\bZ/2$ and write a bar for reduction
modulo two. Choose the lift $\xi\in H^2(S,\bZ/2)$ of $\alpha$ used in the
proof of \cite[Proposition~2.3]{AddingtonWray2020}, and let
$\mathscr S\to S$ be the corresponding $\bmu_2$-gerbe. We have
$\int_S\xi^2=1$ \cite[\S\S3.2--3.3]{Beauville2009Enriques}.
This value is independent of the lift, since two lifts differ by
a divisor class modulo two and every divisor has even square.
By the Wu formula, $\int_S\xi\,\overline{c_1(K_S)}=\int_S\xi^2=1$
\cite[\S3.2]{Beauville2009Enriques}.

Let $H$ be a sufficiently ample divisor and choose smooth curves
$C_0\in|H|$ and $C_1\in|H+K_S|$. Denote by
\[
 \pi_i\colon\mathscr C_i\coloneqq\mathscr S\times_S C_i\longrightarrow C_i
\]
the restricted gerbe. By Tsen's theorem and the Kummer sequence,
$\mathscr C_i$ is the gerbe of square roots of a line bundle
$L_i\in\Pic(C_i)$. It carries a tautological line bundle $A_i$
of weight one with $A_i^{\otimes2}\simeq\pi_i^*L_i$
\cite[Lemma~3.1.1.1 and Proposition~2.3.4.4]{Lie2007}.
In particular, $\deg L_i\equiv\int_S\xi\,[C_i]\pmod2$, so
$k=\deg L_1-\deg L_0$ is odd. Write
$i_j\colon\mathscr C_j\hookrightarrow\mathscr S$ for the inclusions.
Choose a locally free sheaf $F$ of rank two and weight one on
$\mathscr S$ by the period--index theorem
\cite[Corollary~4.2.2.4 and Proposition~3.1.2.1(iv)]{LieblichPeriodIndex2008}.
In numerical cohomology we have
\[
 \ch(i_{j*}A_j)=\bigl(0,[C_j],(\deg L_j-C_j^2)/2\bigr).
\]
Indeed, tensor by $F^\vee$ and descend in weight zero. The
projection formula reduces the calculation to
Grothendieck--Riemann--Roch for $C_j\hookrightarrow S$
\cite[Theorem~15.2]{Fulton1998}. Cancelling $\ch(F^\vee)$ gives
the formula since $\ch_1(A_j)=c_1(L_j)/2$ by
\cref{def:normalized-ch}.
As $C_0$ and $C_1$ are numerically equivalent, the difference
has Chern character $(0,0,k/2)$.
Thus the class
\[
e=[i_{1*}A_1]-[i_{0*}A_0]-\frac{k-1}{2}\delta_\alpha
\]
satisfies $\ch(e)=(0,0,1/2)$.
By \cref{prop:Knum} we obtain $2e=\delta_\alpha$ in $L$ and
$p^*e=(0,0,1)$ on the K3 cover. Moreover, $(F,e)=-1$ by
\cref{lemma:euler-pairing}, so $e$ is primitive.

We now complete $F,e$ to a basis of $L$. Let $U$ be the hyperbolic
plane with Gram matrix $\left(\begin{smallmatrix}0&1\\1&0\end{smallmatrix}\right)$
and $E_8$ the positive definite root lattice of type $E_8$.
Choose a basis of the numerical divisor lattice
$\operatorname{Num}(S)=\rmN^1(S)\simeq U\oplus E_8(-1)$
\cite[\S\S3.3 and 5.1]{Beauville2009Enriques}. Write each basis
element as a difference of smooth very ample curves. Taking the
difference of the pushforwards of weight-one line bundles as above
gives rank-zero classes $D_1,\ldots,D_{10}$ with the prescribed
first Chern classes. Replacing $D_i$ by $D_i+(F,D_i)e$ makes it
orthogonal to $F$. Since $(D_i,D_j)=c_1(D_i)c_1(D_j)$ and
$(D_i,e)=0$, the twelve classes span a sublattice with Gram matrix
\[
\begin{pmatrix}F^2&-1\\-1&0\end{pmatrix}
\oplus\bigl(U\oplus E_8(-1)\bigr).
\]
The rank is twelve by \cref{prop:Knum}. Since the pairing on
$L$ is integral, this unimodular sublattice is all of $L$.
The displayed matrix gives the signature $(2,10)$.

Finally, $-2B_{\rm AW}$ reduces to $p^*\xi$ modulo two by
\cite[proof of Proposition~2.3]{AddingtonWray2020}. Thus the pullback
gerbe is topologically the gerbe of square roots of a line bundle
of first Chern class $-2B_{\rm AW}$. Its tautological line bundle
has weight one and normalized first Chern class $-B_{\rm AW}$
\cite[Definition~4.5(2), Lemma~4.6 and Remark~4.13]{Hotchkiss2022Hodge}.
Tensoring by its dual gives the integral coordinates in which
$T=e^{B_{\rm AW}}\iota^*e^{-B_{\rm AW}}$
\cite[(1)--(2) and proof of Claim~2 in Proposition~2.6]{AddingtonWray2020}.
For the halved pairing, $N$ is odd unimodular of signature $(2,10)$
and the point vector is characteristic
\cite[Claim~2 and footnote~3 in the proof of Proposition~2.6]{AddingtonWray2020}.
Now $p^*L\subseteq N$, and pullback doubles the pairing. Both
lattices thus have discriminant (absolute Gram determinant)
$2^{12}$, so $p^*L=N$. It follows
that $L$ is odd and $e$ is characteristic.
\end{proof}

The following parity constraint will rule out spherical factors
on the K3 cover.

\begin{lm}\label{lemma:enriques-cover-parity}
Let $t\in N$ be characteristic with respect to the halved pairing.
If $t=b+Tb$ for some integral Mukai vector $b$ on $\widetilde S$,
then $b^2\equiv0\pmod4$. In particular, $b$ is not spherical.
\end{lm}

\begin{proof}
In the coordinates of \cite[(1)--(2) and proof of Claim~2 in
Proposition~2.6]{AddingtonWray2020}, write
$b=(r;x,y,z_1,z_2,Ae_0+Bf_0;s)$, where $x,y\in E_8(-1)$,
$z_1,z_2\in U$, and $e_0,f_0$ form a basis of the last $U$ with
$e_0^2=f_0^2=0$ and $(e_0,f_0)=1$. The action is
\[
Tb=(r;y,x,z_2,z_1,(r-A)e_0+(r-B)f_0;s-A-B+r).
\]
By \cref{lemma:twisted-enriques-lattice}, both $t$ and
$\widetilde\delta=p^*e=(0,0,1)$ are characteristic in the
unimodular lattice $N(1/2)$. Hence $(t-\widetilde\delta)/2$
pairs integrally with this lattice and belongs to $N$.
In $b+Tb$ the component in the
last copy of $U$ is $r(e_0+f_0)$ and the last coordinate is
$2s-A-B+r$. Comparing coordinates in
$b+Tb=t\equiv\widetilde\delta\pmod{2N}$ gives
\[
r\equiv0,\qquad x+y\equiv0,\qquad z_1+z_2\equiv0,\qquad
A+B\equiv1\pmod2.
\]
In an even lattice, $x+y\equiv0\pmod2$ implies
$x^2+y^2\equiv2x^2\equiv0\pmod4$, and similarly for $z_1,z_2$.
Also $AB$ and $r$ are even. Therefore
\[
b^2=x^2+y^2+z_1^2+z_2^2+2AB-2rs\equiv0\pmod4.\qedhere
\]
\end{proof}

\begin{lm}\label{lemma:twisted-enriques-induced-stability}
Let $p\colon\widetilde S\to S$ be a finite \'etale Galois cover
with abelian group $G$ of order $d$, where $S$ is a K3, abelian,
Enriques or bielliptic surface and $\widetilde S$ is a K3 or abelian
surface. For $\alpha\in\Br(S)$ and $\sigma\in\Stab^\dagger(S,\alpha)$,
the formulae
\[
 \widetilde Z=Z_\sigma\circ p_*,
 \qquad \widetilde{\cP}(\phi)=
 \{F\in\rmD^b(\widetilde S,p^*\alpha)\mid p_*F\in\cP_\sigma(\phi)\}
\]
define a $G$-invariant stability condition
$\widetilde\sigma=(\widetilde Z,\widetilde{\cP})\in
\Stab^\dagger(\widetilde S,p^*\alpha)$.
For every $E\in\rmD^b(S,\alpha)$ and $\phi\in\bR$ we have
\[
 p^*E\in\widetilde{\cP}(\phi)\iff E\in\cP_\sigma(\phi),
 \qquad \widetilde Z(p^*E)=dZ_\sigma(E).
\]
\end{lm}

\begin{proof}
Write $\rmD^b(\widetilde S,p^*\alpha)^G$ for the category of
$G$-equivariant objects, i.e., objects equipped with isomorphisms
to their pullbacks compatible with multiplication in $G$.
By \'etale descent for twisted sheaves and
\cite[Theorem~7.1]{Elagin2014Equivariant}, we have
$\rmD^b(S,\alpha)\simeq\rmD^b(\widetilde S,p^*\alpha)^G$,
with forgetful functor $p^*$ and induction functor $p_*$. The
character group $\widehat G=\Hom(G,\bC^*)$ acts downstairs by
tensoring with the torsion eigenline bundles of $p_*\cO_{\widetilde S}$. Each such tensor
product fixes $\sigma$ by the argument for $K_S$ in \cref{sub:null}.

We apply Dell's induction theorem \cite[Theorem~2.26]{Dell25}.
The twisted derived category upstairs has its usual differential
graded enhancement, finite-dimensional total Ext groups and split
idempotents
\cite[Corollary~2.10]{BalmerSchlichting2001}, and has a Serre
functor \cite[Example~4.23]{HP24}. Thus the displayed formulae
give a continuous lift to $G$-invariant locally finite stability
conditions. The lift is numerical by adjunction. Since
$p_*p^*E\simeq E\otimes p_*\cO_{\widetilde S}$ is a direct sum
of $d$ character twists of $E$, we obtain both the assertion
about the slices and the factor $d$ in the charge.

The lift of $\sigma_{\omega,B}$ is
$\widetilde\sigma_0=\sigma_{p^*\omega,p^*B}$. Indeed, pullback
preserves the sign of the twisted slope, and the slope HN filtration
of a pullback descends by uniqueness. Thus the inverse image under
$p^*$ of the tilted heart upstairs is the tilted heart downstairs.
Moreover, $Z^\sharp_{p^*\omega,p^*B}\circ p^*=dZ^\sharp_{\omega,B}$
by \cref{lemma:euler-pairing,prop:Knum}. The assertion follows
from the inverse correspondence in \cite[Theorem~2.26]{Dell25}.

It remains to check the full numerical support property upstairs.
Since the lift is continuous and the locus at finite distance from
$\widetilde\sigma_0$ is open and closed, we have
$D=d(\widetilde\sigma_0,\widetilde\sigma)<\infty$.
For a support constant $C$ of $\widetilde\sigma_0$ and a
$\widetilde\sigma$-semistable object $F$, we have
\[
 \|[F]\|\le C m_{\widetilde\sigma_0}(F)
 \le C e^D m_{\widetilde\sigma}(F)=C e^D|\widetilde Z(F)|.
\]
The first inequality follows by summing over the
$\widetilde\sigma_0$-HN factors and the second from the stability
metric \cite[Proposition~8.1]{bridgeland2007stability}.
Hence the lift lies in the distinguished component.
\end{proof}

We return to the canonical K3 cover $p\colon\widetilde S\to S$ of
an Enriques surface with $\alpha\ne0$. To obtain a family of stable
objects on $S$ of twice a primitive characteristic isotropic
class, we construct a moduli K3 surface on
$\widetilde S$ and show that the induced involution acts freely.

\begin{lm}[An aligned Enriques point class]\label{lemma:enriques-aligned-partner}
Let $\tau\in\Stab^\dagger(S,\alpha)$ and let $u\in L$ be a primitive
characteristic isotropic vector. Suppose that $Z_\tau(u)\ne0$ and
\[
  (u,a)>0 \qquad\text{whenever } a\in L,\quad a^2\in\{-1,-2\},\quad
       Z_\tau(a)\in\bR_{>0} Z_\tau(u).
\]
Set $w=2u$ and fix a phase of $Z_\tau(w)$. Every $\tau$-semistable
object of class $w$ in this phase is stable, and the moduli stack
is a $\bG_m$-gerbe over an Enriques surface $Y\simeq S$.
Writing $\beta$ for the negative of its class, the tautological
family induces an equivalence
$\Phi\colon\rmD^b(Y,\beta)\xrightarrow{\sim}\rmD^b(S,\alpha)$
taking the twisted skyscraper sheaves to the stable objects of
class $w$ in the chosen phase.
\end{lm}

\begin{proof}
Normalize $\tau$ so that $Z_\tau(u)=-1$ and the chosen phase is
one. Put $t=p^*u$. By \cref{lemma:twisted-enriques-lattice},
$t$ is primitive in $N$. Since the invariant sublattice of a
torsion-free lattice is primitive, $t$ is primitive in the full
twisted Mukai lattice of $\widetilde S$. Let $\widetilde\tau$ be
the $T$-invariant lift given by
\cref{lemma:twisted-enriques-induced-stability}.

We have $Z_{\widetilde\tau}(t)=-2$. We claim that every
$\widetilde\tau$-semistable object of class $t$ is stable.

Let $F$ be such an object. The involution $T$ permutes the
Jordan--H\"older factors of $F\oplus T(F)$. For each orbit, sum
the classes of its distinct members, counting each once. This sum
belongs to $N=p^*L$, so it equals $p^*a$ for some $a\in L$.
Since $Z_{\widetilde\tau}\circ p^*=2Z_\tau$, we have
$Z_\tau(a)\in\bR_{>0}Z_\tau(u)$.

Let $G$ be a factor in the orbit and $b$ its class. We have
$b^2\ge-2$ by \cref{sub:null}. For a singleton orbit,
$a^2=b^2/2\ge-1$. Otherwise $G$ and $T(G)$ are nonisomorphic stable
objects of the same phase, so stability and Serre duality give
\[
  (b,Tb)=\dim\Ext^1(G,T(G))\ge0,\qquad
  a^2=b^2+(b,Tb)\ge-2.
\]
Thus if $a^2<0$, the hypothesis gives $(u,a)>0$. If $a^2\ge0$,
then $a$ and $u$ lie in the same closed positive cone of
$\ker\Im Z_\tau$ by \cref{lemma:charge-positive-cone}.
Consequently $(u,a)\ge0$, with equality only on the ray of $u$.
Summing the orbit classes with their multiplicities gives $2u$,
which is orthogonal to $u$. Thus every $a$ is a positive integral
multiple $ku$ of the primitive vector $u$.

Suppose $G$ is a proper factor of $F$. Its charge has smaller
absolute value than $Z_{\widetilde\tau}(t)$, so the orbit cannot
be a singleton. For a two-element orbit we have
\[
  b+Tb=kt,\qquad
  k|Z_{\widetilde\tau}(t)|=2|Z_{\widetilde\tau}(b)|
                       <2|Z_{\widetilde\tau}(t)|.
\]
Hence $k=1$. By \cref{lemma:enriques-cover-parity}, $b^2$ is
divisible by four, so $b^2\ge0$. Yet the invariant projection of
$b$ is $t/2$. The $(-1)$-eigenspace of $T$ in the real algebraic
Mukai lattice is negative definite, being orthogonal to the
positive plane spanned by the real and imaginary parts of the
charge vector of $\widetilde\tau$. Thus $b=t/2$, contradicting the primitivity of
$t$. Thus $\widetilde\tau$ is $t$-generic. By
\cref{sub:chamber-wall-k3}, $\widetilde Y=M_{\widetilde\tau}(t)$
is a smooth projective K3 surface, and the universal family gives
an equivalence
\[
 \widetilde\Phi\colon\rmD^b(\widetilde Y,\widetilde\beta)
     \xrightarrow{\sim}\rmD^b(\widetilde S,p^*\alpha),
 \qquad \widetilde\beta=-[\cM_{\widetilde\tau}(t)].
\]
Let $g$ be the involution induced by $T$ on $\widetilde Y$.
Taking $t^\perp$ in the full integral twisted Mukai lattice of
$\widetilde S$, we obtain the Mukai map
\[
 \theta_t\colon t^\perp/\bZ t\xrightarrow{\sim}H^2(\widetilde Y,\bZ)
\]
induced by the cohomological transform of $\widetilde\Phi^{-1}$.
It is an integral Hodge isometry
\cite[Theorem~3.6(b) and the following paragraph]{BMmmp},
\cite[Theorem~0.4(i)]{HuSteTwisted}. Indeed, this transform
takes $t$ to the point class, whose
orthogonal quotient is $H^2(\widetilde Y,\bZ)$. The universal
family is equivariant for the simultaneous actions on the moduli
stack and on $\widetilde S$. The ambiguity of tensoring by a line
bundle on the parameter space disappears on the orthogonal
quotient, so $g^*\theta_t(x)=\theta_t(Tx)$. In particular, $g$
is anti-symplectic, i.e., it acts by $-1$ on $H^{2,0}(\widetilde Y)$,
since an invariant holomorphic two-form on $\widetilde S$ would
descend to $S$.

If $Tx-x=kt$, applying $T$ gives $x-Tx=kt$, whence $k=0$.
It follows that
\[
 H^2(\widetilde Y,\bZ)^g\simeq(N\cap t^\perp)/\bZ t.
\]
For the halved pairing, this quotient is even unimodular of
signature $(1,9)$.
Indeed, since $t$ is primitive in $N(1/2)$, there is a vector
pairing to one with $t$. The two vectors span a unimodular plane,
and its orthogonal complement is even since $t$ is characteristic.
With the original pairing, the invariant lattice
$A=H^2(\widetilde Y,\bZ)^g$ has rank $r=10$. Writing $A^\vee$
for its dual lattice, we find that the discriminant group
$A^\vee/A\simeq(\bZ/2)^{10}$ has dimension $a=10$ over $\bZ/2$.
The parity invariant is $\delta=0$ since every vector of $A^\vee$
has integral square.
By the fixed locus theorem for non-symplectic involutions
\cite[Theorem~3.1]{ArtebaniSartiTaki2011}, $g$ acts freely.
Hence $Y=\widetilde Y/\langle g\rangle$ is an Enriques surface.
Write $h\colon\widetilde Y\to Y$ for the quotient map.

Let $F_{\tilde y}$ be the stable object corresponding to
$\tilde y\in\widetilde Y$. Since $p_*T\simeq p_*$, the isomorphism
class of $E_y=p_*F_{\tilde y}$ depends only on $y=h(\tilde y)$.
It has class $p_*t=2u=w$, and
\[
 p^*E_y\simeq F_{\tilde y}\oplus F_{g(\tilde y)}.
\]
The summands are nonisomorphic since $g$ acts freely. Thus $E_y$
is stable by \cref{lemma:stable-orbit}.
The action of $T$ on families defines an involution of the moduli
gerbe $\widetilde{\mathfrak G}=\cM_{\widetilde\tau}(t)$ over $g$
preserving scalars. Since $h$ is a finite \'etale double cover,
this is a descent datum for a banded $\bG_m$-gerbe $\mathfrak G$
over $Y$. Put $\beta=-[\mathfrak G]$.
Then $h^*\beta=\widetilde\beta$. Choose $n>0$ with
$n\widetilde\beta=0$. On the \'etale site $h_*$ is exact, and the
composite $\bG_m\to h_*\bG_m\to\bG_m$ of pullback and norm is
squaring, as is clear after splitting the cover. On $H^2$ this gives
$2n\beta=\operatorname{Nm}_h(n\widetilde\beta)=0$.
Thus $\beta\in\Br(Y)$ as in \cref{sub:preBr}.

Push the tautological family on $\widetilde{\mathfrak G}$ forward
along $p$. The canonical isomorphism $p_*T\simeq p_*$ satisfies
the cocycle condition since $\iota^2=\id$. The family therefore
descends to $\mathfrak G$ with weight one. By \cref{sub:transfer}
it defines a complex $\mathcal E$ on $Y\times S$
of twist $p_S^*\alpha-p_Y^*\beta$ with fibres $E_y$.

The fibres are pairwise nonisomorphic. Indeed, pulling an isomorphism
$E_y\simeq E_z$ back to $\widetilde S$ identifies the two unordered
pairs of stable factors, so the lifts of $y$ and $z$ belong to the
same $g$-orbit. Moreover, $E_y\otimes K_S\simeq E_y$ by the
projection formula since $p^*K_S\simeq\cO_{\widetilde S}$.
As the $E_y$ lie in one slice, negative Ext groups vanish.
Twisted Serre duality \cite[Example~4.23]{HP24} gives vanishing
in degrees greater than two. Stability now gives
\[
 \dim\Hom(E_y,E_z)=\dim\Ext^2(E_y,E_z)=
 \begin{cases}1&y=z,\\0&y\ne z.\end{cases}
\]
Since $\chi(E_y,E_z)=-w^2=0$, the corresponding dimensions of
$\Ext^1(E_y,E_z)$ are two and zero, respectively.
Since $\dim Y=\dim S=2$, the twisted Fourier--Mukai criterion
\cite[Theorem~3.2.1]{caldararuthesis} now shows that the transform
$\Phi$ with kernel $\mathcal E$ is an equivalence.

As $\Phi(\cO_y)=E_y$, \cref{lemma:point-family-criterion} identifies
$\cM_\tau(w)$ in the chosen phase with the gerbe of twisted
skyscraper sheaves on $Y$. In particular $M_\tau(w)\simeq Y$.
The theorem of Addington and Wray
\cite[Theorem in the introduction]{AddingtonWray2020} gives an
isomorphism $Y\simeq S$ identifying $\beta$ with $\alpha$.
\end{proof}

\begin{proof}[Proof of \cref{thm:general-surface-wall} for Enriques surfaces]
We now allow either Brauer class on $S$. In both cases
$L=\Kn(S,\alpha)$ is unimodular of signature $(2,10)$ and
contains a primitive characteristic isotropic vector $e$.
For $\alpha\ne0$, take $e=\delta_\alpha/2$ by
\cref{lemma:twisted-enriques-lattice}. For $\alpha=0$, take the
point class $e=\delta=(0,0,1)$. Indeed, the classes of $\cO_S$
and of a point span a unimodular plane with orthogonal complement
$\operatorname{Num}(S)\simeq U\oplus E_8(-1)$
\cite[Definition~3.1(1)]{NuerYoshiokaMMP},
\cite[\S\S3.3 and 5.1]{Beauville2009Enriques}. In Mukai coordinates
$x=(r,D,s/2)$ with $s\equiv r\pmod2$, we have
\[
  x^2=D^2-rs\equiv-r=(\delta,x)\pmod2 .
\]

By \cref{lemma:wall-isotropic-root-test}, for $\tau$ arbitrarily
close to $\sigma_0$ on the wall we may choose a primitive
characteristic isotropic vector $u$ with $(v,u)>0$ and
$Z_\tau(u)\in\bR_{>0}Z_\tau(v)$ such that $(u,a)>0$ for every
class $a$ of square $-1$ or $-2$ with charge on the same ray.
If $\alpha\ne0$, \cref{lemma:enriques-aligned-partner} supplies
the required family with $w=2u$.

Suppose $\alpha=0$. By \cref{lemma:primitive-null-stable},
$\tau$ is $u$-generic. Since $u$ and $\delta$ are characteristic
and $L$ is unimodular, $u\equiv\delta\pmod{2L}$. Writing
$u=(r,D,s/2)$, we see that $r,D,s$ are all divisible by two.
Writing $\gcd(r,D,s)$ for the greatest common divisor of $r,s$
and the coordinates of $D$ in an integral basis of $\operatorname{Num}(S)$,
we obtain $\gcd(r,D,s)=2$ by primitivity and
\cite[Lemma~3.2]{NuerYoshiokaMMP}. By \cite[Theorem~3.2(1) and its proof]{Yoshioka2016Remarks},
$M_\tau(u)$ is isomorphic to $S$ and is fine, i.e., it carries a
universal family. More precisely,
Yoshioka takes $u$ to $\delta$ by a Fourier--Mukai autoequivalence.
By \cite[(3.2)]{Yoshioka2016Remarks} a further autoequivalence
fixing $\delta$ takes the resulting chamber to the geometric
chamber, where the skyscraper sheaves are stable of a common
phase. Up to an even shift, the inverse composition takes
skyscraper sheaves on $S$ to the $\tau$-stable objects of class
$w=u$ in the chosen phase.

In either case $(v,w)>0$ and the assertion follows from
\cref{lemma:wall-auxiliary-alignment}(2).
\end{proof}

\subsection{Twisted bielliptic surfaces}
\label{sub:twisted-bielliptic-projectivity}

We now show that for a bielliptic surface we may take $(S,\alpha)$
itself as the partner. We will use a single cover by a product
of elliptic curves both to construct the autoequivalences and
to prove stability of the images of the twisted skyscraper sheaves.
Put $N_\alpha=\Kn(S,\alpha)$ and denote the twisted point class by
$\delta_\alpha=[\cO_s]$, independent of $s\in S$. For an abelian
variety $B$ write $\widehat B=\Pic^0(B)$ for its dual,
$[n]\colon B\to B$ for multiplication by $n$ and $B[n]$ for its kernel.

For an action of a finite group $\Gamma$ on a category $\cC$ by
functors $T_\gamma$, we write $\cC^\Gamma$ for the category of
equivariant objects. Such an object is an $F\in\cC$ with a
linearization, i.e., isomorphisms $\lambda_\gamma\colon T_\gamma F\to F$
satisfying $\lambda_{\gamma\eta}=\lambda_\gamma\circ T_\gamma(\lambda_\eta)$
under the given identifications $T_\gamma T_\eta\simeq T_{\gamma\eta}$.
Morphisms respect these isomorphisms. For a vector space $V$ with
a $\Gamma$-action, $V^\Gamma$ denotes the invariant subspace.

\begin{lm}\label{lem:twisted-bielliptic-cover}
Fix a $\bmu_n$-gerbe $\mathscr S\to S$ representing $\alpha$.
There are elliptic curves $E_1,E_2$ and a finite \'etale Galois
cover $q\colon B=E_1\times E_2\to S$ with group $\Gamma$ such
that the pulled-back gerbe is neutral, i.e., isomorphic to
$B\times\rmB\bmu_n$ as a banded gerbe. In particular, $q^*\alpha=0$.
We write the deck action on the right, so that
$\gamma^*\eta^*\simeq(\gamma\eta)^*$. After choosing a
neutralization respecting the band, pullback identifies
$\rmD^b(S,\alpha)$ with $\rmD^b(B)^\Gamma$ for the action
\[
 T_\gamma(F)=\gamma^*F\otimes P_\gamma,
 \qquad P_\gamma\in\Pic^0(B)[n],
\]
with coherent multiplication isomorphisms. Writing
$H^{\mathrm{even}}(E_i,\bQ)=H^0(E_i,\bQ)\oplus H^2(E_i,\bQ)$,
we have
\begin{equation}\label{eq:twisted-bielliptic-rational-lattice}
 N_\alpha\otimes\bQ\xrightarrow[ q^*\ ]{\sim}
 \bigl(\Kn(B)\otimes\bQ\bigr)^\Gamma
 \simeq H^{\mathrm{even}}(E_1,\bQ)
       \otimes H^{\mathrm{even}}(E_2,\bQ).
\end{equation}
The space on the right has signature $(2,2)$ and its nonzero
isotropic vectors are precisely the tensors of rank one.
\end{lm}
\begin{proof}
Use the Bagnera--de Franchis presentation
$q_0\colon B_0=E_1\times E_2\to S=B_0/G_0$
\cite[\S2.1, Table~2]{Nuer2021bielliptic}. The group $G_0$ acts
faithfully by translations on $E_1$, and its linear parts on $E_2$
form a nontrivial finite group. Put $m=|G_0|$. We can choose the
origins so that every $g\in G_0$ has the form $g(x)=L_g(x)+a_g$
with $L_g$ a group automorphism and $a_g\in B_0[m]$. Indeed, take
$c\in B_0$ with $mc=\sum_{g\in G_0}g(0)$. Each $h\in G_0$ is affine,
so $m\,h(c)=\sum_{g\in G_0}(h\circ g)(0)=mc$.
Taking $c$ as origin gives $a_h=h(c)-c$.

Choose a positive multiple $t$ of $n$ and put
\[
   q\colon B=E_1\times E_2\xrightarrow{[t]} B_0
                            \xrightarrow{q_0} S.
\]
The lifts of $g$ through $[t]$ are precisely the maps
$x\mapsto L_g(x)+\widetilde a_g$ with $t\widetilde a_g=a_g$.
Indeed, any two lifts differ by a morphism $B\to B[t]$, necessarily
constant. Taking all lifts gives a group $\Gamma$ fitting into
\[
   1\longrightarrow B[t]\longrightarrow\Gamma
    \longrightarrow G_0\longrightarrow 1.
\]
A lift fixing $x$ lies over an element of $G_0$ fixing $tx$,
hence belongs to $B[t]$ and is the identity. Thus $\Gamma$ acts
freely with quotient $(B/B[t])/G_0\simeq S$. Notice that every
translation part belongs to $B[mt]$.

Let $\xi\in H^2_{\text{\'et}}(S,\bmu_n)$ be the class of
$\mathscr S$. On identifying $\bmu_n$ with $\bZ/n$, the comparison
theorem \cite[Theorem~21.1]{MilneEtaleLectures} and the cohomology
of the real torus $B_0(\bC)$ give
\[
 H^2_{\text{\'et}}(B_0,\bmu_n)
   \simeq H^2_{\mathrm{sing}}(B_0,\bZ/n)
   \simeq \bigwedge\nolimits^2 H^1_{\mathrm{sing}}(B_0,\bZ/n).
\]
Since $[t]^*$ acts by $t$ on $H^1$, it acts by $t^2$ on $H^2$.
Thus $q^*\xi=[t]^*q_0^*\xi=0$ since $n\mid t$.

We may therefore choose a band-preserving neutralization
$\mathscr B=B\times_S\mathscr S\simeq B\times\rmB\bmu_n$
\cite[Proposition~2.2.1.4]{LieblichPeriodIndex2008},
\cite[Tag~06QG]{stacks-project}.
Write $\pi_B\colon\mathscr B\to B$ for the projection. The standard
character of $\bmu_n$ gives a weight-one line bundle $L$ on
$\mathscr B$ with $L^{\otimes n}\simeq\cO_{\mathscr B}$. For
$\gamma\in\Gamma$ let $\widetilde\gamma=\gamma\times_S\id_{\mathscr S}$.
Since $\widetilde\gamma$ preserves the band,
$L^\vee\otimes\widetilde\gamma^*L$ has weight zero, so by
\cref{sub:preBr} it descends to a line bundle $P_\gamma$ on $B$ with
\[
   \pi_B^*P_\gamma\simeq L^\vee\otimes\widetilde\gamma^*L.
\]
In particular, $P_\gamma^{\otimes n}\simeq\cO_B$, and
$P_\gamma\in\Pic^0(B)[n]$ since the N\'eron--Severi group
$\operatorname{NS}(B)=\Pic(B)/\Pic^0(B)$ is torsion-free.
Under the equivalence $\Theta\colon\Coh(B)\to\Coh(\mathscr B,1)$
given by $\Theta(F)=\pi_B^*F\otimes L$, we have
\[
 \widetilde\gamma^*\Theta(F)
     \simeq\pi_B^*(\gamma^*F\otimes P_\gamma)\otimes L
     =\Theta(T_\gamma F).
\]
The multiplication maps for the $T_\gamma$ are transported from
those for pullback, so they satisfy the cocycle condition.

Finite \'etale descent identifies $\Coh(\mathscr S,1)$ with
$\Coh(B)^\Gamma$ for this action. Since $|\Gamma|$ is invertible,
\cite[Theorem~7.1]{Elagin2014Equivariant} gives
$\rmD^b(S,\alpha)\simeq\rmD^b(B)^\Gamma$. Put $Q=q_*\cO_B$ for
the ordinary direct image on $S$. On twisted complexes write $q^*$
for pullback followed by neutralization and $q_*$ for its right adjoint.
The projection formula and the decomposition of $B\times_S B$
into graphs give, on rational numerical groups,
\[
q_*q^*E=E\otimes Q,
\qquad
q^*q_*F=\sum_{\gamma\in\Gamma}T_\gamma F.
\]
The bundle $Q$ becomes trivial of rank $\deg(q)$ on pullback,
so $\ch_S(Q)=\deg(q)$. Thus $q_*q^*$
is multiplication by $\deg(q)$ by \cref{prop:Knum}, whereas
$q^*q_*/\deg(q)$ is the projector onto the invariants. This gives
the first isomorphism in \eqref{eq:twisted-bielliptic-rational-lattice}.
By adjunction, $q^*$ multiplies the pairing by $\deg(q)$.

Under the Chern character, the $P_\gamma$ and translations act
trivially. Some deck transformation has linear part $1\times\zeta$
with $\zeta\ne1$. Since $\zeta^*$ has no fixed vector in
$H^1(E_2,\bQ)$, there are no invariants in the mixed summand
$H^1(E_1,\bQ)\otimes H^1(E_2,\bQ)$. The four basis classes of
$H^{\mathrm{even}}(E_1,\bQ)\otimes H^{\mathrm{even}}(E_2,\bQ)$
are algebraic and invariant. This proves
\eqref{eq:twisted-bielliptic-rational-lattice}.
In the basis $(1,[\mathrm{pt}])$ on each elliptic curve, a tensor
with coefficient matrix
$M=\left(\begin{smallmatrix}r&b\\c&s\end{smallmatrix}\right)$
has Mukai square $2bc-2rs=-2\det M$. This form has signature
$(2,2)$, and its nonzero isotropic vectors are exactly the
rank-one matrices $M=v_1v_2^{\mathsf t}$.
\end{proof}
\begin{lm}\label{lem:twisted-bielliptic-equivariant-fm}
There is a subgroup $\mathcal G\subset\operatorname{Aut}(\rmD^b(S,\alpha))$
whose numerical image under \eqref{eq:twisted-bielliptic-rational-lattice}
has finite index in the image of the tensor product representation
of $\SL_2(\bZ)\times\SL_2(\bZ)$ on $\bQ^2\otimes\bQ^2$.
In particular, the lines generated by the classes
\begin{equation}\label{eq:twisted-bielliptic-point-orbit}
 w=\Phi_*(\delta_\alpha),\qquad\Phi\in\mathcal G,
\end{equation}
are dense in the real projective isotropic quadric of
$N_\alpha\otimes\bR$.
\end{lm}
\begin{proof}
On an elliptic curve $C$ with origin $0$, identify $C$ with its
dual by $x\mapsto\cO_C(x-0)$. Writing $\Delta$ for the diagonal,
the normalized Poincar\'e bundle is
\[
 \mathcal P=\cO_{C\times C}(\Delta-\{0\}\times C-C\times\{0\}).
\]
The Fourier--Mukai transform with kernel $\mathcal P$ acts
on rank and degree by $(r,d)\mapsto(d,-r)$
\cite[Theorem~3.2 and the calculation following it]{Bridgeland1998elliptic}.
Tensoring by $\cO(0)$ acts by $(r,d)\mapsto(r,d+r)$. These
matrices generate $\SL_2(\bZ)$ by the Euclidean algorithm.
Exterior products of the corresponding autoequivalences on $E_1$
and $E_2$ therefore induce the full tensor product action on the
space in \eqref{eq:twisted-bielliptic-rational-lattice}.

In order to descend these equivalences we first find a subgroup
of finite index commuting with each $T_\gamma$ up to isomorphism.
The linear part $1\times\zeta$ of a deck transformation commutes
with both generators on the second factor, since
$(\zeta\times\zeta)^*$ preserves the normalized Poincar\'e bundle
and $\zeta^*\cO(0)\simeq\cO(0)$. Put $N=t|G_0|$. By the proof of
\cref{lem:twisted-bielliptic-cover}, the translation parts lie in
$B[N]$ and $P_\gamma\in\widehat B[n]\subseteq\widehat B[N]$.
By Orlov's conjugation formula
\cite[Theorem~2.10 and Corollary~2.13]{OrlovAbelian2002},
our exterior products act by conjugation on translations and
degree-zero twists through automorphisms of the group
$B\times\widehat B$. They therefore permute the finite subgroup
$B[N]\times\widehat B[N]$. The kernel of this permutation action
is the desired subgroup.

Write $\Phi_P$ for the transform with kernel $P$ and $*$ for
convolution, so that $P*Q$ represents $\Phi_P\circ\Phi_Q$.
With the source as first factor, the kernel of $T_\gamma$ is
$K_\gamma=(\gamma,\id_B)_*P_\gamma$ on $B\times B$.
We must choose the commutation isomorphisms compatibly with
multiplication. We adapt the obstruction calculation of
\cite[Lemmas~9.1--9.2 and Proposition~9.3]{ChenChenRuan2017} to
kernels, as in the proof of \cite[Lemma~2.4]{BeckmannOberdieck2023}.
For an equivalence kernel $P$ in the subgroup just constructed,
uniqueness of kernels
\cite[Theorem~1.1]{CanonacoStellari2007} gives isomorphisms
\[
  u_\gamma\colon P*K_\gamma\xrightarrow{\sim}K_\gamma*P.
\]
Convolving with an inverse identifies the endomorphism ring of
any equivalence kernel with $\operatorname{End}(\cO_\Delta)=\bC$.
Thus, after identifying $K_\gamma*K_\eta$ with $K_{\gamma\eta}$,
commuting $P$ past the two factors successively differs from
$u_{\gamma\eta}$ by a scalar $c_P(\gamma,\eta)$. Associativity
makes $c_P$ a $2$-cocycle. Rescaling the $u_\gamma$ changes it
by a coboundary, and commuting a convolution $P*Q$ past $K_\gamma$
multiplies the two cocycles. We obtain a homomorphism
$P\mapsto[c_P]$ to the group cohomology $H^2(\Gamma,\bC^*)$ with
trivial coefficients, whose kernel consists
precisely of the equivalences admitting compatible isomorphisms.
Since $\Gamma$ is finite, so is its Schur multiplier
$H^2(\Gamma,\bC^*)$ \cite[Theorem~11.15]{Isaacs1976}.
Thus the numerical image of the kernel still has finite index
in the tensor product action.

For each equivalence $\Psi$ in this kernel, a compatible choice
of the $u_\gamma$ gives an autoequivalence $\Phi$ of
$\rmD^b(B)^\Gamma\simeq\rmD^b(S,\alpha)$ with
$q^*\Phi\simeq\Psi q^*$. By \cite[Theorem~1.1]{CanonacoStellari2007},
$\Phi$ is of Fourier--Mukai type. Its numerical action is the
restriction of that of $\Psi$ to the invariant subspace.
We take for $\mathcal G$
the group generated by the autoequivalences so obtained and the shift
$[1]$, which commutes with the descent action and changes the sign of
every numerical class.

To prove the density assertion, observe that $q^*\delta_\alpha$ is
$\deg(q)$ times the class of a point of $B$, hence is the rank-one
tensor $\deg(q)\,[\mathrm{pt}]_{E_1}\otimes[\mathrm{pt}]_{E_2}$.
Let $D$ be the inverse image of the numerical image of $\mathcal G$
in $\SL_2(\bZ)^2$. Since $D$ has finite index, it contains
$D_1\times D_2$, where $D_i$ is its intersection with the $i$th
factor and has finite index in that factor. Every rational line
$\ell\subset\bR^2$ is fixed by a nontrivial integral unipotent,
some positive power of which belongs to $D_i$. Iterates of this
power carry any other line arbitrarily close to $\ell$. Thus the
closure of each factor orbit contains all rational lines. The
product orbit is dense in $\bP^1(\bR)\times\bP^1(\bR)$, which
parametrizes the rank-one lines.

Although \eqref{eq:twisted-bielliptic-rational-lattice} is a
rational identification, all the classes in
\eqref{eq:twisted-bielliptic-point-orbit} are integral since
$\Phi_*$ preserves $N_\alpha$.
The shift $[1]$ allows us to choose either ray on each such line.
\end{proof}

\begin{lm}\label{lem:twisted-bielliptic-induced-stability}
For each $\sigma\in\Stab^\dagger(S,\alpha)$ there is a stability
condition $\widetilde\sigma=(\widetilde Z,\widetilde{\cP})\in\Stab^\dagger(B)$
fixed by every $T_\gamma$ and satisfying, for all $E\in\rmD^b(S,\alpha)$
and $\phi\in\bR$,
\[
 q^*E\in\widetilde{\cP}(\phi)\iff E\in\cP_\sigma(\phi),
 \qquad \widetilde Z(q^*E)=\deg(q)Z_\sigma(E).
\]
\end{lm}
\begin{proof}
Although $\Gamma$ need not be abelian, both maps in the
factorization $B\xrightarrow{[t]}B_0\xrightarrow{q_0}S$ are
abelian covers, with groups $B[t]$ and $G_0$, respectively.
Apply \cref{lemma:twisted-enriques-induced-stability} first to
$q_0$ and then to $[t]$. The torsion line bundle used to neutralize
the gerbe has trivial rational Chern character, so neutralization
preserves the geometric hearts and charges. We obtain the stated
formulae, with $F\in\widetilde{\cP}(\phi)$ if and only if
$q_*F\in\cP_\sigma(\phi)$ and $\widetilde Z=Z_\sigma\circ q_*$.
Since $q_*T_\gamma\simeq q_*$, the lift is $\Gamma$-invariant.
\end{proof}

\begin{prop}\label{prop:twisted-bielliptic-point-moduli}
Let $\Phi\in\mathcal G$ and
$\sigma\in\Stab^\dagger(S,\alpha)$. The objects $\Phi(\cO_s)$,
$s\in S$, are $\sigma$-stable of a common phase.
\end{prop}
\begin{proof}
By construction $\Phi$ lifts to a $\Gamma$-equivariant
autoequivalence $\Psi$ of $\rmD^b(B)$ and
\[
   q^*\Phi(\cO_s)\simeq\bigoplus_{b\in q^{-1}(s)}\Psi(\cO_b).
\]
Let $\widetilde\sigma$ be the lift of $\sigma$ given by
\cref{lem:twisted-bielliptic-induced-stability}. As we saw in
\cref{sub:chamber-wall-abelian}, all the $\Psi(\cO_b)$ are
$\widetilde\sigma$-stable of the same phase. For each $s$ the
summands are pairwise nonisomorphic and form a single $\Gamma$-orbit
by equivariance. The assertion follows from \cref{lemma:stable-orbit}.
\end{proof}

\begin{proof}[Proof of \cref{thm:general-surface-wall} for twisted bielliptic surfaces]
By \cref{lem:twisted-bielliptic-cover}, $\rho(S)=2$. The lines
generated by the $\Phi_*(\delta_\alpha)$ are dense in the isotropic
quadric by \cref{lem:twisted-bielliptic-equivariant-fm}. Since
\cref{prop:twisted-bielliptic-point-moduli} gives stability
throughout the component, we conclude by the argument at the
beginning of \cref{sec:generic-kodaira-zero}.
\end{proof}

\noindent\emph{Albanese fibres and twisted Jacobians.}
We can sometimes specify the partner without moving along the wall.
Let $S$ be an untwisted bielliptic surface of non-cyclic
type $2$, $4$ or $6$. Taking $n=t=1$ in the proof of
\cref{lem:twisted-bielliptic-cover} gives the quotient
$q_0\colon E_1\times E_2\to S$ by $G_0$. The Albanese fibration
$p\colon S\to C=E_1/G_0$ has fibre class $f=\lambda_S f_0$,
where $f_0$ is primitive and $\lambda_S=2,2,3$, respectively
\cite[Theorem~2.2 and Table~3]{Nuer2021bielliptic}.
In the Mukai coordinates of \cref{sub:arbitrary-surface-walls}
put $u_0=(0,f_0,0)$. On $S$ the Mukai vector is the Chern character.

Let $J=\operatorname{Pic}^0(S/C)$ be the relative Jacobian and
$\mathfrak P\to J$ the gerbe of degree-zero line bundles on the
fibres of $p$, banded by scalar automorphisms. After the finite
\'etale base change $E_1\to C$,
the fibration is a product and the normalized Poincar\'e bundle
gives a section of the gerbe. Applying the norm for
$J\times_C E_1\to J$ to this trivialization gives
$|G_0|[\mathfrak P]=0$. Set $\beta=-[\mathfrak P]\in\Br(J)$.

Write $p_J\colon J\times S\to J$ for the projection. The tautological
line bundle on $\mathfrak P\times_C S$ gives a twisted Poincar\'e
sheaf $\mathcal P$ on $J\times S$ supported on $J\times_C S$, of
twist $-p_J^*\beta$. For $x\in C$ let $i_x\colon S_x=p^{-1}(x)\hookrightarrow S$
be the fibre inclusion. For $y=(x,L)\in J$ with $L\in\Pic^0(S_x)$,
the transform $\Phi_{\mathcal P}$ sends the twisted point sheaf at $y$ to
\[
   P_y=i_{x*}L,\qquad w_0=[P_y]=(0,f,0)=\lambda_S u_0.
\]
Each $P_y$ is simple and $P_y\otimes K_S\simeq P_y$ by
adjunction on the smooth elliptic fibre. For $y\ne z$ we have
$\Hom(P_y,P_z)=0$ since the supports are disjoint or the line
bundles are distinct of degree zero on the same fibre. By Serre
duality and $\chi(P_y,P_z)=-w_0^2=0$ we get
$\Ext^i(P_y,P_z)=0$ for all $i$. Hence
\cite[Theorem~3.2.1]{caldararuthesis} gives an equivalence
$\Phi_{\mathcal P}\colon\rmD^b(J,\beta)\xrightarrow{\sim}\rmD^b(S)$
(cf.~\cite[Chapter~3, \S4]{DonagiPantev2008} and \cite[Corollary~6.2 and \S6.2]{BenB}). In particular,
$\beta\ne0$, since an ordinary point class is primitive whereas
$w_0$ is divisible.

\begin{thm}[Albanese-fibre alignments]\label{thm:bielliptic-twisted}
Let $S$ be as above, $v\in\Kn(S)$ and
$\sigma_0=(Z_0,\cP_0)\in\Stab^\dagger(S)$. Suppose
\[
    c_1(v)\cdot f\ne0,\qquad Z_0(u_0)\in\bR Z_0(v).
\]
For every phase in which $\cM_{\sigma_0}(v)$ is nonempty,
$\Phi_{\mathcal P}^{-1}$ followed by a shift identifies this
stack with a vertical-wall stack on $(J,\beta)$ for a rational
polarization. The closed points of $M_{\sigma_0}(v)$ correspond
to Uhlenbeck equivalence classes of slope-semistable
$\beta$-twisted sheaves of rank $|c_1(v)\cdot f|$ on $J$ as in
\cref{prop:uhlenbeck-points}.

In particular, if $v^2>0$ and $u_0\in\cH_{\mathcal W}$, these
conclusions hold everywhere on the $v$-wall $\mathcal W$, including
its intersections with other $v$-walls.
\end{thm}

\begin{proof}
Lift $\sigma_0$ along $q_0$ by
\cref{lem:twisted-bielliptic-induced-stability}. For $y=(x,L)$,
\[
 q_0^*P_y\simeq\bigoplus_{e\mapsto x}\cO_e\boxtimes L_e,
\]
where $L_e$ is the pullback of $L$ under
$\{e\}\times E_2\simeq S_x$. The Poincar\'e transform on $E_2$
takes skyscraper sheaves to the $L_e$. Thus, as in the proof of
\cref{prop:twisted-bielliptic-point-moduli}, the summands are
stable of one phase as $y$ varies. For fixed $y$ their supports
are distinct and $G_0$ permutes them transitively. Hence all
$P_y$ are stable of this phase by \cref{lemma:stable-orbit}.

Now $Z_0(w_0)=\lambda_S Z_0(u_0)$ and $(v,w_0)=c_1(v)\cdot f$.
The first assertion follows from \cref{eq:rk,prop:transfer}.

Finally, if $v^2>0$ and $u_0\in\cH_{\mathcal W}$, then
$Z_0(u_0)\in\bR Z_0(v)$ at every $\sigma_0\in\mathcal W$ by
definition. Normalize $Z_0(v)=-1$ as in
\cref{lemma:charge-positive-cone}. In the Lorentzian space
$\ker\Im Z_0$, the orthogonal complement of $v$ is negative
definite and hence cannot contain the nonzero isotropic vector
$u_0$. Thus $c_1(v)\cdot f=\lambda_S(v,u_0)\ne0$ everywhere
on $\mathcal W$.
\end{proof}

\setlength{\bibitemsep}{0pt plus 0.5pt}
\AtNextBibliography{\linespread{1.04}\small}
\printbibliography
\end{document}